\documentclass[11pt]{amsart}
\usepackage{graphicx}
\usepackage[all]{xy}
\usepackage{latexsym}
\usepackage{color}
\usepackage{xcolor}
\usepackage{amsmath,amssymb,amsthm,mathtools}
\xyoption{arc}

\usepackage{tikz, tikz-cd}
 \tikzstyle{int}=[circle, draw,fill=black,outer sep=0,minimum size=3pt, inner 
  \tikzstyle{ext}=[circle, draw=black,outer sep=0,inner sep=1pt]

\usepackage{fullpage}

\newcommand{\Cyc}{\mathrm{Cyc}}
\newcommand{\Comp}{\mathrm{Comp}}
 \newcommand{\cyc}{\mathrm{cyc}}

\newcommand{\hA}{{\widehat{A}}}

\newcommand{\Br}{\mathrm{Br}}
\newcommand{\SBr}{\mathrm{SBr}}
 \newcommand{\bbu}{\mbox{\resizebox{2.8mm}{!}{$\bullet$}}}
\newcommand{\GL}{\mathrm{GL}}

\newcommand{\SD}{{D}}
\newcommand{\EA}{{E_A}}

\newcommand{\hE}{{E_{\hA}}}

\newcommand{\Lie}{\mathcal{L} \mathit{ie}}
\newcommand{\DP}{\mathcal{DP}\mathit{ois}}
\newcommand{\DPois}{\mathcal{DP}\mathit{ois}}
\newcommand{\DLie}{\mathcal{DL}\mathit{ie}}
\newcommand{\PDLie}{\mathcal{P}{\mathcal{DL}}\mathit{ie}}

\newcommand{\id}{\mathrm{id}}

 \newcommand{\lon}{\longrightarrow}
 \newcommand{\bu}{\bullet}
 \newcommand{\ad}{{\mathrm a\mathrm d}}
 \newcommand{\rar}{\rightarrow}
 \newcommand{\hook}{\hookrightarrow}
 
\newcommand{\p}{{\partial}}
  \newcommand{\ot}{\otimes}
 \newcommand{\wh}{\widehat}

\newcommand{\Id}{{\mathrm{Id}}}
\newcommand{\Der}{\mathrm{Der}}

 \newcommand{\Hom}{{\mathrm{Hom}}}

 \newcommand{\sip}{\smallskip}
 \newcommand{\bip}{\bigskip}
 \newcommand{\mip}{\vspace{2.5mm}}
 
\newcommand{\A}{{\mathbb A}}

 \newcommand{\Z}{{\mathbb Z}}
 \newcommand{\bS}{{\mathbb S}}

 \newcommand{\K}{{\mathbb K}}

\newcommand{\bfX}{{\mathbf X}}
\newcommand{\bfY}{{\mathbf Y}}

\newcommand{\sD}{{\mathsf D}}
\newcommand{\sE}{{\mathsf E}}

\newcommand{\sS}{{\mathsf S}}

\newcommand{\sX}{{\mathsf X}}

\newcommand{\sa}{{\mathsf a}}

\newcommand{\se}{{\mathsf e}}

 \newcommand{\Beq}{\begin{equation}}
 \newcommand{\Eeq}{\end{equation}}
 \newcommand{\Beqr}{\begin{eqnarray}}
 \newcommand{\Eeqr}{\end{eqnarray}}
 \newcommand{\Beqrn}{\begin{eqnarray*}}
 \newcommand{\Eeqrn}{\end{eqnarray*}}
 \newcommand{\Ba}{\begin{array}}
 \newcommand{\Ea}{\end{array}}
 \newcommand{\Bi}{\begin{itemize}}
 \newcommand{\Ei}{\end{itemize}}
 \newcommand{\Bc}{\begin{center}}
 \newcommand{\Ec}{\end{center}}

 \newcommand{\fg}{{\mathfrak g}}

 \newcommand{\fl}{{\mathfrak l}}

 \newcommand{\cA}{{\mathcal A}}
 
 \newcommand{\cC}{{\mathcal C}}
 
 \newcommand{\cE}{{\mathcal E}}
 \newcommand{\cF}{{\mathcal F}}

 \newcommand{\caL}{{\mathcal L}}
 \newcommand{\cM}{{\mathcal M}}

 \newcommand{\al}{\alpha}
 \newcommand{\be}{\beta}
 \newcommand{\ga}{\gamma}
 
 \newcommand{\Ga}{\Gamma}

 \newcommand{\var}{\varepsilon}
 \newcommand{\la}{\lambda}

\theoremstyle{plain}
\swapnumbers
\newtheorem{theorem}{Theorem}[subsection]

\newtheorem{proposition}[theorem]{Proposition}

\newtheorem{prop-def}[theorem]{Proposition-definition}

\newtheorem{f-theorem}{Formality Theorem}[section]
\newtheorem{main-theorem}{Main~Theorem}[section]
\newtheorem{section-theorem}{Theorem}[section]

\theoremstyle{definition}

\begin{document}

\title{
Double quasi-Poisson algebras as homotopy \\ double Poisson algebras
}

\author{Sergei~A.\ Merkulov}
\address{Sergei~A.\ Merkulov,  Faculty of Mathematics, National Research University Higher School of Economics, Moscow }
\email{smerkulov25@gmail.com}

\begin{abstract}

We show that every unital double quasi-Poisson algebra $A$ concentrated in degree zero admits a natural homotopy double Poisson enhancement on the differential graded algebra $\widehat A=A*\mathbb K\langle\eta\rangle$ obtained by adjoining a single generator of degree one. This homotopy structure is of a special type --- the multiplication remains strict, so all higher homotopy operations are encoded by 
polyderivational double ${\Lie}_\infty$-structure on $\widehat A$ given by universal Bernoulli formulae. We prove that the properad governing
such polyderivational double ${\Lie}_\infty$-structures is quasi-isomorphic to the minimal
resolution of the double Poisson properad.

\sip

 On representation spaces, our construction induces explicit Bernoulli  homotopy Poisson structures on the associated Chevalley–Eilenberg extensions of arbitrary (ordinary) quasi-Poisson $\mathfrak{gl}_N$-algebras.
\sip

 For the completed fundamental group algebras of two topological  surfaces --
the pair of pants and the once-bordered torus -- we prove that the
Bernoulli  homotopy double Poisson structures on ghost extensions are gauge equivalent to strict dg double Poisson
structures, with linear Kirillov--Kostant--Souriau  constant
symplectic double brackets, respectively. The two strict brackets define linearly independent classes in the cohomology of binary brackets.

\sip

\noindent {\sc Mathematics Subject Classification} (2020).
Primary 17B63, 16E45; Secondary 14A22, 18N40, 53D17.

\noindent {\sc Key words}.
Double quasi-Poisson algebras, double $\Lie_\infty$-algebras,
homotopy Poisson structures, 
Bernoulli numbers.


\end{abstract}

 \maketitle
 \markboth{}{}

{\Large
\section{\bf Introduction} 
}

\sip

\subsection{From quasi-Poisson geometry to homotopy double Poisson structures}
Quasi-Poisson geometry arose from the theory of group-valued moment maps
\cite{AMM} and Manin pairs \cite{AK}. In the formulation of
Alekseev, Kosmann-Schwarzbach and Meinrenken \cite{AKSM}, a quasi-Poisson
manifold carries an action of a quadratic Lie algebra $\fg$ and an invariant
bivector whose Schouten square is prescribed by the image of the Cartan
trivector of $\fg$. 
Fusion and reduction make this framework particularly useful in constructing
Poisson structures on moduli spaces of flat connections, where fusion
reflects the gluing of surfaces.

\sip

Van den Bergh \cite{VdB} introduced the noncommutative counterpart of
this theory: a double bracket on an associative algebra $A$ takes values
in $A\otimes A$, with skew-symmetry involving the tensor flip and with
Leibniz rules. For a double quasi-Poisson bracket the triple Jacobiator
is prescribed by the cyclic triple bracket built from the universal double derivation
$E_A(a)=a\otimes1-1\otimes a$ (or its relative analogues).
Such a bracket induces ordinary quasi-Poisson structures on representation
spaces of all matrix sizes. This provides a powerful approach to
multiplicative quiver varieties and integrable systems
\cite{VdB,CF17,A,F2}. Massuyeau and Turaev \cite{MT} constructed double
quasi-Poisson brackets on surface group algebras by intersecting based
loops; the induced brackets on invariant trace functions recover twice
the Goldman bracket \cite{G} in their normalization.

\sip

Fern\'andez and Herscovich \cite{FH}, extending the relation between
double Poisson and pre-Calabi--Yau structures \cite{IKV}, associated to
 a unital double quasi-Poisson algebra a cyclic $A_\infty$-structure on
$A\oplus A^*[-1]$, with Bernoulli numbers in the higher operations.
Here we develop a different enhancement:
all higher operations are double $\Lie_\infty$-brackets satisfying
Leibniz rules with respect to a {\it strict}\, associative multiplication.

\sip

More precisely, given a unital double quasi-Poisson algebra $A$
concentrated in degree zero, put
$$
 \hA=A*\K\langle\eta\rangle,\ \ \ \
 |\eta|=1,\ \ \ \ d\eta=\eta^2,\ \ \ \  da=\eta a-a\eta\quad(a\in A).
$$
Here $*$ is the free product of unital associative algebras. Our
Main Theorem~{\ref{5: Main Theorem}} constructs a polyderivational
$\DLie_\infty$-structure on $(\hA,d)$. Its binary bracket $\beta_2$
extends the original double bracket by zero on $\eta$; its higher
{\it even}\, brackets vanish, and the higher  {\it odd}\, ones are given by explicit formulae (\ref{5: Main Theorem eqn}), where $\tau$ is the parameter normalizing  the double quasi-Poisson identity, $B_{2n}$ are
the Bernoulli numbers, and $\cM_{2n+1}$ denotes the  $(2n+1)$-brackets associated as in \cite{VdB} with a  cyclic word in the two double derivations $D$ and $E$,  defined by
\[
 D(a)=0,\ \ \ D(\eta)=1\otimes1,\ \ \ \
 E(a)=a\otimes 1-1\otimes a,\ \ \  E(\eta)=0,\ \ \ \
   \forall a\in A.
\]
 No smoothness
or finite-projectivity assumption on $A$ is required.
Theorem~{\ref{3: Theorem on qis of two properads}}
justifies the properadic interpretation of the resulting structures as
homotopy double Poisson algebras with strict multiplication.

\sip

There are two further results. First, the representation-space transform
turns the above brackets into traces of exterior products of ghost
derivatives and infinitesimal action fields, giving (ordinary) homotopy Poisson
structures on Chevalley--Eilenberg extensions (see Section~{\ref{rep:section}}).
These formulae also work for {\it arbitrary}\, quasi-Poisson
$\mathfrak{gl}_N$-algebras, without assuming that they arise from double
brackets (Theorem~{\ref{8: Theorem about ordinary quasi-P}}). This provides
an alternative proof of the existence part of \cite[Theorem~2.11]{Me}
for such actions.

\sip

Second, we apply the Main Theorem to the Massuyeau--Turaev double
quasi-Poisson brackets on the completed fundamental group algebras of
the pair of pants $\Sigma_{0,3}$ and the once-bordered torus $\Sigma_{1,1}$, and obtain a series of results summarized in the scheme:
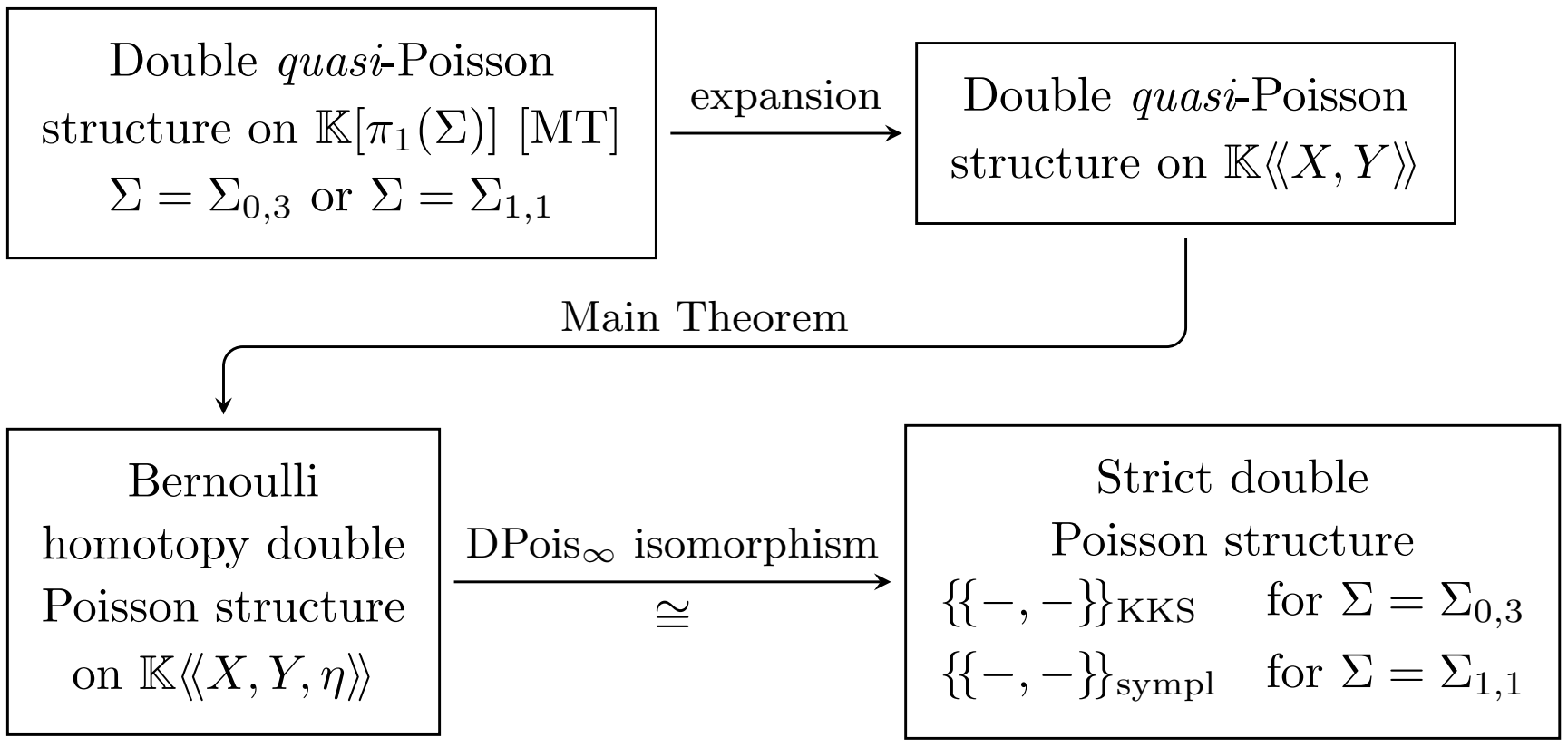
\begin{center}
\begingroup%
\newcommand{\schemeSeries}[1]{%
  \mathbb{K}\langle\!\langle #1\rangle\!\rangle}%
\newcommand{\schemeBracket}[1]{%
  \{\!\{-,-\}\!\}_{\mathrm{#1}}}%
\begin{tikzpicture}[
    color=black,
    font=\small,
    box/.style={draw, line width=.55pt, align=center,
                inner xsep=7pt, inner ysep=7pt, outer sep=0pt},
    map/.style={->, >=stealth, line width=.55pt,
                shorten <=3pt, shorten >=3pt},
    labeltext/.style={font=\footnotesize, inner sep=3pt}
  ]
  \node[box] (surface) at (0,0) {
    Double {\it quasi}-Poisson\\[2pt]
    structure on $\mathbb{K}[\pi_1(\Sigma)]$ [MT]\\[2pt]
    $\Sigma=\Sigma_{0,3}$ or $\Sigma=\Sigma_{1,1}$
  };
  \node[box,anchor=west] (expanded) at ([xshift=19mm]surface.east) {
    Double {\it quasi}-Poisson\\[2pt]
    structure on $\schemeSeries{X,Y}$
  };

  \coordinate (lowerrow) at ([yshift=-15mm]expanded.south);
  \node[box,anchor=north west] (bernoulli) at (surface.west |- lowerrow) {
    Bernoulli\\[1pt]
    homotopy double\\[1pt]
    Poisson structure\\[2pt]
    on $\schemeSeries{X,Y,\eta}$
  };
  \node[box,anchor=west] (strict) at ([xshift=34mm]bernoulli.east) {
    Strict double\\[1pt]
    Poisson structure\\[3pt]
    $\begin{array}{@{}l@{\quad}l@{}}
      \schemeBracket{KKS}   & \text{for }\Sigma=\Sigma_{0,3}\\[3pt]
      \schemeBracket{sympl} & \text{for }\Sigma=\Sigma_{1,1}
    \end{array}$
  };

  \draw[map] (surface.east) -- node[labeltext,above] {expansion}
    (expanded.west);
  \coordinate (turn) at ([yshift=-9mm]expanded.south);
  \draw[map,rounded corners=4pt] (expanded.south) -- (turn)
    -- node[labeltext,above] {Main Theorem} (bernoulli.north |- turn)
    -- (bernoulli.north);
  \draw[map] (bernoulli.east) --
    node[labeltext,above] {$\mathrm{DPois}_{\infty}$ isomorphism}
    node[below] {$\cong$} (strict.west);
\end{tikzpicture}%
\endgroup%
\end{center}

A special expansion for $\Sigma_{0,3}$ and a symplectic expansion for
$\Sigma_{1,1}$ identify the two ghost extensions with the same dg algebra
$\hA=\K\langle\!\langle X,Y,\eta\rangle\!\rangle$.
The higher Bernoulli brackets then coincide for the two surfaces. The Strictification Theorem~{\ref{9: strictification}} shows that all these
higher brackets can be removed by a gauge transformation preserving the
associative product. The resulting strict brackets are, up to normalization,
the linear Kirillov--Kostant--Souriau bracket \cite{AKKN} for the pair of pants and
the constant symplectic bracket \cite{VdB}  for the torus. 

\sip

Using Lemma~{\ref{9: lemma higher Br vanishing}} we prove that the two strict double Poisson brackets can {\it not}\, be homotopy equivalent as $\DP_\infty$-structures. Hence there is no product-preserving $\DP_\infty$-morphism 
between the  associated to these two surfaces Bernoulli homotopy structures (see \S\,{\ref{9: comparison}}).

\sip
\subsection{{Structure of the paper}}
Sections~2--4 introduce the cyclic Lie algebra of brackets and the
properadic and double quasi-Poisson background. Sections~5--7 state and
prove the Main Theorem. Section~8 treats representation spaces and
ordinary quasi-Poisson algebras. Section~9 gives the formula on
generators and applies it to the annulus, the pair of pants and the
once-bordered torus. Sections~{\ref{9: Br cohomology and KKS}}--{\ref{9: comparison}}
prove the vanishing lemma, strictify the last two structures and compare
their binary cohomology classes. Appendix~\ref{app:quasi-iso}
proves the properadic quasi-isomorphism theorem.

\subsection{Some notation} We work over a field $\K$ of characteristic zero.
The cardinality of a finite set $I$ is denoted by $\# I$; its linear span over a field $\K$ is denoted by $\K[I]$. If $V=\oplus_{i\in \Z} V^i$ is a $\Z$-graded vector space and $n\in \Z$, then
$V[n]$ stands for the graded vector space with $V[n]^i:=V^{i+n}$; for $v\in V^i$ we set $|v|:=i$.

\sip

For a left module $V$ over a group $G$ we denote by $V_G$ 
 the $\K$-vector space of coinvariants:
 $V/\mathrm{span}_{\K}\{g(v)-v\mid v\in V,\ g\in G\}$ and by $V^G$ the subspace
of invariants:  $\{v\in V\mid g(v)=v\text{ for all }g\in G\}$. If $G$ is finite, then these
spaces are canonically isomorphic as {$\mathrm{char}(\K)=0$}.

\sip
{\bf Acknowledgements}. Partial support from the Basic Research Program of HSE University is gratefully acknowledged.

\sip

\textbf{AI usage statement.}
The author used ChatGPT (OpenAI, model GPT-6) to assist with
\Xy-pic formatting, proofreading, and double-checking signs in
numerous formulae.
Lemma 9.5.1 was proven with assistance of ChatGPT (ChatGPT's suggestions are explicitly identified in the proof).
The author takes full responsibility for the content of this manuscript.


{\Large
\section{\bf Double Lie algebras  and pre-CY algebras }
}

\mip

\subsection{Double Lie algebras}\label{2: DLie} For a graded vector space $A$, let
\Beq\label{2: tau_n^A}
\Ba{rccc}
\tau^A_n: & A^{\ot n} &\lon & A^{\ot n} \\
       & (a_1\ot  ...\ot a_{n-1}\ot a_n) & \lon & (-1)^{|a_n|(|a_1|+...+|a_{n-1}|)}a_n\ot a_1\ot ...\ot a_{n-1}
\Ea
\Eeq
stand for the cyclic rotation.

\sip

 A (degree-zero) {\it double Lie algebra}\, \cite{VdB} is a graded vector space $A$ equipped with a homogeneous degree-zero linear map
$$
\Ba{rccc}
\mu_2:&  A\ot A & \lon & A\ot A\\
&      a\ot b   &\lon & \{\!\{a,b\}\!\}=:\sum \{\!\{a,b\}\!\}'\ot \{\!\{a,b\}\!\}''
\Ea
$$
that is graded cyclically skew-symmetric,
$$
\mu_2=-\tau^A_2\circ \mu_2\circ\tau^A_2 \ \ \ \Leftrightarrow \ \ \ \ \{\!\{a,b\}\!\}=-(-1)^{|a||b|}\tau^A_{2} \{\!\{b,a\}\!\},
$$
and satisfies the following condition: the \emph{trilinear Jacobiator of $\mu_2$} 
\Beq\label{2: Jacobiator of mu_2}
\{\!\{-,-,-\}\!\}:=  \cyc_3\left((\mu_2\ot \Id)\circ (\Id\ot \mu_2)\right):\ \  A^{\ot 3}\lon  A^{\ot 3}
\Eeq
 vanishes identically. Here
$$
 \Ba{rccl}
\cyc_3: & \Hom_\K(A^{\ot 3}, A^{\ot 3}) & \rar &  \Hom_\K(A^{\ot 3}, A^{\ot 3})\\
&  f  & \rar & \cyc_3(f):= \sum_{i=0}^{2}
 (\tau_3^A)^i\circ f\circ(\tau_3^A)^{-i}.
 \Ea
$$
is the cyclic symmetrization map.

\subsubsection{\bf Properad governing double Lie algebras} Let $\cF ree_2$ be the free properad generated (via gluing of out-legs to in-legs) by a degree-zero  {\it ribbon}\, corolla (i.e.\ the set of out- and in-legs is cyclically ordered clockwise),
$$
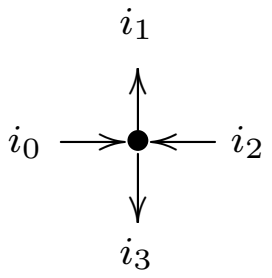
\Ba{c}\resizebox{20.5mm}{!}{  \xy
(0,-8)*+{_{i_3}}="D";
(0,+8)*+{^{i_1}}="U";
    (0,0)*{\bu}="C";
  (8,0)*+{_{i_2}}="R";
   (-8,0)*+{_{i_0}}="L";
\ar @{->} "C";"U" <0pt>
\ar @{->} "C";"D" <0pt>
\ar @{<-} "C";"L" <0pt>
\ar @{<-} "C";"R" <0pt>
 \endxy}
 \Ea.
$$
The in- and out-legs are labelled via some bijections
$$
 \{i_0,i_2\}\rar \{0,2\}, \ \ \ \{i_1,i_3\}\rar \{{1},{3}\},
$$
i.e. we label in-legs by even natural numbers, and out-legs by odd natural numbers, and the relabelling group is assumed to act independently  on even and odd labels. 
The vertex of such a generating corolla is assigned the degree 2, each incoming (resp.\ outgoing) leg has degree $-1$ (resp.\ $0$); it is tacitly assumed that each such corolla comes equipped with an {\it orientation}\, which is an ordering $or$ of incoming legs, say
$$
or=i_0\wedge i_2.
$$ 
Under properadic compositions of such corollas the resulting orderings are recorded via the wedge products of their given orientations. The properad $\DLie$ of double Lie algebras is defined as a quotient
$$
\DLie:= \cF ree_2/I
$$
of the above free properad by the ideal $I$ generated by the following quadratic relation
$$
  \Ba{c}\resizebox{26mm}{!}
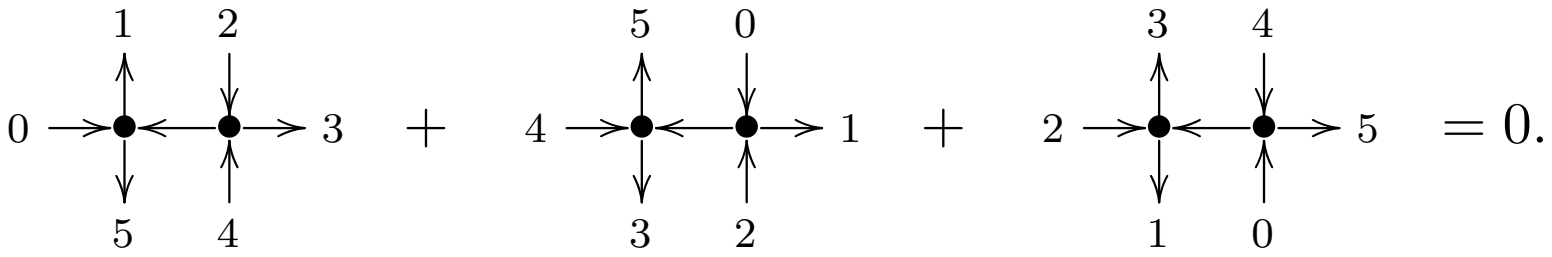
{  \xy
(0,-7)*+{_5}="D";
(0,+7)*+{_1}="U";
 (-7,0)*+{_0}="L";
(0,0)*{\bu}="C";
(7,0)*{\bu}="CR";
  (7,-7)*+{_4}="RD";
(7,+7)*+{_2}="RU";
 (14,0)*+{_3}="RR";
\ar @{->} "C";"U" <0pt>
\ar @{->} "C";"D" <0pt>
\ar @{<-} "C";"L" <0pt>
\ar @{<-} "C";"CR" <0pt>
\ar @{<-} "CR";"RU" <0pt>
\ar @{<-} "CR";"RD" <0pt>
\ar @{->} "CR";"RR" <0pt>
 \endxy}
 \Ea
 +
  \Ba{c}\resizebox{26mm}{!}{  \xy
(0,-7)*+{_3}="D";
(0,+7)*+{_5}="U";
 (-7,0)*+{_4}="L";
(0,0)*{\bu}="C";
(7,0)*{\bu}="CR";
  (7,-7)*+{_2}="RD";
(7,+7)*+{_0}="RU";
 (14,0)*+{_1}="RR";
\ar @{->} "C";"U" <0pt>
\ar @{->} "C";"D" <0pt>
\ar @{<-} "C";"L" <0pt>
\ar @{<-} "C";"CR" <0pt>
\ar @{<-} "CR";"RU" <0pt>
\ar @{<-} "CR";"RD" <0pt>
\ar @{->} "CR";"RR" <0pt>
 \endxy}
 \Ea
  +
  \Ba{c}\resizebox{26mm}{!}{  \xy
(0,-7)*+{_1}="D";
(0,+7)*+{_3}="U";
 (-7,0)*+{_2}="L";
(0,0)*{\bu}="C";
(7,0)*{\bu}="CR";
  (7,-7)*+{_0}="RD";
(7,+7)*+{_4}="RU";
 (14,0)*+{_5}="RR";
\ar @{->} "C";"U" <0pt>
\ar @{->} "C";"D" <0pt>
\ar @{<-} "C";"L" <0pt>
\ar @{<-} "C";"CR" <0pt>
\ar @{<-} "CR";"RU" <0pt>
\ar @{<-} "CR";"RD" <0pt>
\ar @{->} "CR";"RR" <0pt>
 \endxy}
 \Ea=0.
$$
Representations of $\DLie$ in a graded vector space $A$ are precisely double Lie algebra structures on $A$.

\subsubsection{\bf A minimal resolution $\DLie_\infty$ of $\DLie$}\label{2: subsect on DLie_infty} It was proven in \cite{L} that the properad $\DLie$ is Koszul and hence admits a particularly nice cofibrant resolution $\DLie_\infty$ which is the free properad $\cF ree \langle C_{m,m}\rangle_{m\geq 2}$  generated by ribbon corollas $C_{m,m}$ with $m\geq 2$ incoming legs and $m$ outgoing legs such that no two adjacent edges are both incoming or both outgoing, e.g.
\Beq\label{2: Dlie(2,2), (3,s) corollas}
C_{2,2}=
\Ba{c}\resizebox{18.5mm}{!}
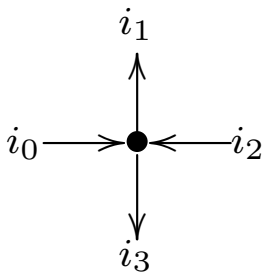
{  \xy
(0,-8)*{_{i_3}}="D";
(0,+8)*{^{i_1}}="U";
    (0,0)*{\bu}="C";
  (8,0)*{_{i_2}}="R";
   (-8,0)*{_{i_0}}="L";
\ar @{->} "C";"U" <0pt>
\ar @{->} "C";"D" <0pt>
\ar @{<-} "C";"L" <0pt>
\ar @{<-} "C";"R" <0pt>
 \endxy}\Ea, \ \ \ \ 
C_{3,3} =\Ba{c}\resizebox{21.5mm}{!}
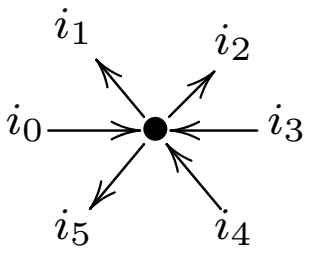
{  \xy
(-5,-6)*{_{i_{5}}}="a1",
(-5,6)*{^{i_{1}}}="a2",
(5,5)*{^{i_{2}}}="a3",
(5,-6)*{_{i_{4}}}="a4",
(8,0)*{\, ^{i_{3}}}="a5",
(-8,0)*{^{i_{0}}}="a6",
(0,0)*{\bu}="b",
\ar @{<-} "a1";"b" <0pt>
\ar @{<-} "a2";"b" <0pt>
\ar @{<-} "a3";"b" <0pt>
\ar @{->} "a4";"b" <0pt>
\ar @{->} "a5";"b" <0pt>
\ar @{->} "a6";"b" <0pt>
\endxy}\Ea.
\Eeq
We assume that the vertex of such a generating corolla $C_{m,m}$ is assigned degree 2, each incoming (resp.\ outgoing) leg has degree $-1$ (resp.\ $0$) so that
$$
|C_{m,m}|=2-m.
$$
It is tacitly assumed that each such corolla comes equipped with an {\it orientation}\, which is an ordering $or$ of incoming legs (up to a permutation and multiplication by the sign of that permutation).
We label in-legs of $C_{m,m}$ by even natural numbers, and out-legs by odd natural numbers, and the relabelling group is assumed to act independently  on even and odd labels. The differential $\delta$ in $\DLie_\infty$ is given by its action on the generating corollas,
\Beq\label{2: d on C_m,m}
\delta C_{m,m}:= -\sum C_{m,m} \circ_v \Ba{c}\resizebox{3mm}{!}{ \xy
 (0,-3)*{\bu}="a",
(0,3)*{\bu}="b",
\ar @{->} "a";"b" <0pt>
\endxy}\Ea
\Eeq
where the right hand side stands for (i) the substitution into the vertex $v$ of the corolla $C_{m,m}$ the graph 
$\resizebox{3mm}{!}{ \xy
 (0,-1)*{\bu}="a",
(0,5)*{\bu}="b",
\ar @{->} "a";"b" <0pt>
\endxy }
$
and then (ii) taking the sum over all possible re-attachments  of the dangling legs of $v$ 
to the newly created two vertices in such a away that the cyclic order of the dangling edges is respected, and the resulting two new corollas are of the legitimate type. If $\bigwedge h_{in}$ is a given orientation of $C_{m,m}$, then the orientation of each summand in $\delta C_{m,m}$ is defined by $h_{new\ in} \wedge \bigwedge h_{in}$, where $h_{new\ in}$ is the end-half-edge of the directed edge in $\resizebox{3mm}{!}{ \xy
 (0,-1)*{\bu}="a",
(0,5)*{\bu}="b",
\ar @{->} "a";"b" <0pt>
\endxy }
$.  
 For example
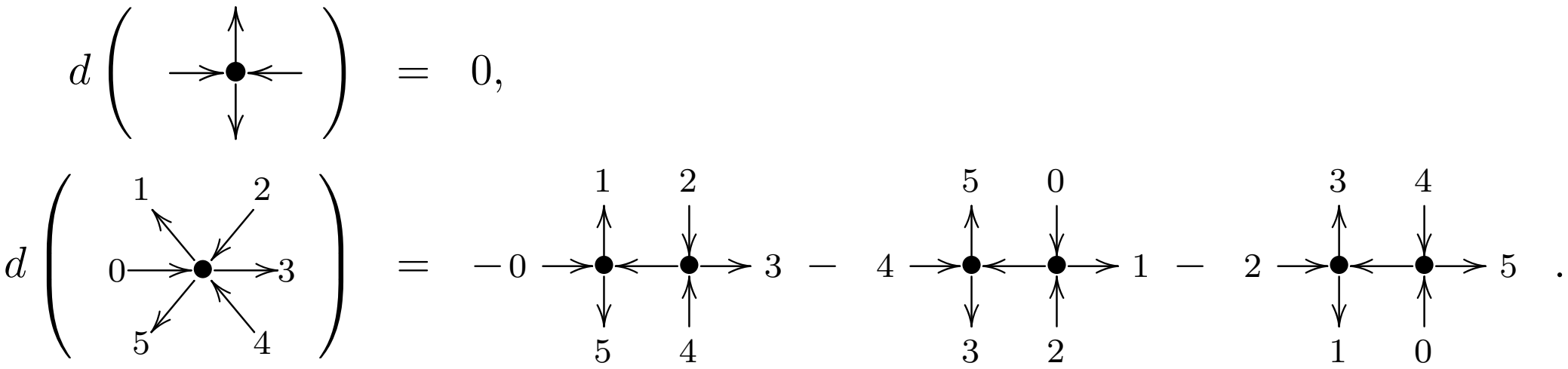
\Beqrn
d\left(  \Ba{c}\resizebox{13mm}{!}{  \xy
(0,-5)*{}="U";
(0,+5)*{}="D";
    (0,0)*{\bu}="C";
  (5,0)*{}="R";
   (-5,0)*{}="L";
\ar @{->} "C";"U" <0pt>
\ar @{->} "C";"D" <0pt>
\ar @{<-} "C";"L" <0pt>
\ar @{<-} "C";"R" <0pt>
 \endxy}
 \Ea\right)&=&0,\\
d\left( \Ba{c}\resizebox{18mm}{!}{  \xy
   (-5,6)*{^1}="UL";
(5,6)*{^2}="UR";
(-5,-6)*{_5}="DL";
(5,-6)*{_4}="DR";
    (0,0)*{\bu}="C";
  (7,0)*{_3}="R";
   (-7,0)*{_0}="L";
\ar @{->} "C";"UL" <0pt>
\ar @{<-} "C";"UR" <0pt>
\ar @{->} "C";"DL" <0pt>
\ar @{<-} "C";"DR" <0pt>
\ar @{<-} "C";"L" <0pt>
\ar @{->} "C";"R" <0pt>
 \endxy}
 \Ea\right)
& = &- \hspace{-4mm}
   \Ba{c}\resizebox{28mm}{!}{  \xy
(0,-7)*+{_5}="D";
(0,+7)*+{_1}="U";
 (-7,0)*+{_0}="L";
(0,0)*{\bu}="C";
(7,0)*{\bu}="CR";
  (7,-7)*+{_4}="RD";
(7,+7)*+{_2}="RU";
 (14,0)*+{_3}="RR";
\ar @{->} "C";"U" <0pt>
\ar @{->} "C";"D" <0pt>
\ar @{<-} "C";"L" <0pt>
\ar @{<-} "C";"CR" <0pt>
\ar @{<-} "CR";"RU" <0pt>
\ar @{<-} "CR";"RD" <0pt>
\ar @{->} "CR";"RR" <0pt>
 \endxy}
 \Ea\hspace{-2mm}
 -\hspace{-2mm}
  \Ba{c}\resizebox{28mm}{!}{  \xy
(0,-7)*+{_3}="D";
(0,+7)*+{_5}="U";
 (-7,0)*+{_4}="L";
(0,0)*{\bu}="C";
(7,0)*{\bu}="CR";
  (7,-7)*+{_2}="RD";
(7,+7)*+{_0}="RU";
 (14,0)*+{_1}="RR";
\ar @{->} "C";"U" <0pt>
\ar @{->} "C";"D" <0pt>
\ar @{<-} "C";"L" <0pt>
\ar @{<-} "C";"CR" <0pt>
\ar @{<-} "CR";"RU" <0pt>
\ar @{<-} "CR";"RD" <0pt>
\ar @{->} "CR";"RR" <0pt>
 \endxy}
 \Ea\hspace{-2mm}
  -\hspace{-2mm}
  \Ba{c}\resizebox{28mm}{!}{  \xy
(0,-7)*+{_1}="D";
(0,+7)*+{_3}="U";
 (-7,0)*+{_2}="L";
(0,0)*{\bu}="C";
(7,0)*{\bu}="CR";
  (7,-7)*+{_0}="RD";
(7,+7)*+{_4}="RU";
 (14,0)*+{_5}="RR";
\ar @{->} "C";"U" <0pt>
\ar @{->} "C";"D" <0pt>
\ar @{<-} "C";"L" <0pt>
\ar @{<-} "C";"CR" <0pt>
\ar @{<-} "CR";"RU" <0pt>
\ar @{<-} "CR";"RD" <0pt>
\ar @{->} "CR";"RR" <0pt>
 \endxy}
 \Ea.
\Eeqrn  
There is a morphism of dg properads
$$
f: \DLie_\infty \lon \DLie, \ \ \ \ \ f(C_{m,m})=0 \ \forall m\geq 3,
$$ 
 which is a quasi-isomorphism \cite{L}.
 
 \sip
 
 A representation of the dg properad $\DLie_\infty$ 
 $$
 \rho: \DLie_\infty \lon \cE nd_A
 $$
 on a dg vector space $(A,d)$ is called a {\it $\DLie_\infty$-algebra structure
  on $A$}. Clearly, this structure is given by a family of linear homogeneous maps 
 \Beq\label{2: Dlie_infty as mu_n}
\left\{\mu_n: \ot^n \A \lon \ot^n A, \ \   \tau_n^A\circ \mu_n\circ (\tau_n^A)^{-1}=(-1)^{n-1}\mu_n,\ \   |\mu_n|=2-n\right\}_{n\geq 1}
 \Eeq
with
$$
\mu_1:=d, \ \ \ \ \mu_n:=\rho(C_{n,n}) \ \text{for}\ \ n\geq 2.
$$ 
The condition that $\rho$ respect differentials gives the higher Jacobi identities. Since their signs are used repeatedly below, we formulate them explicitly after introducing the necessary desuspension conventions and the cyclic necklace Lie algebra.

\subsection{Lie algebra of cyclically (skew)symmetric maps} 
 For a $\Z$-graded vector space $V$ and a natural number $n\geq 2$ denote by $\tau_n$ the linear map (the so-called {\it cyclic rotation})
$$
\Ba{rccc}
\tau^V_n: & V^{\ot n} &\lon & V^{\ot n} \\
       & (v_1\ot  ...\ot v_{n-1}\ot v_n) & \lon & (-1)^{|v_n|(|v_1|+...+|v_{n-1}|)}v_n\ot v_1\ot ...\ot v_{n-1}
\Ea
$$
Given two $\Z$-graded vector spaces $V$ and $W$, the cyclic rotations
define an action of the cyclic subgroup $\Z_n$ (generated by $(1,2,...,n)$) of the permutation group $\bS_n$ on the graded vector space $\Hom_\K(V^{\ot n}, W^{\ot n})$.
Let
$$
\Hom_\K(V^{\ot n}, W^{\ot n})^{\Z_n}\subset \Hom_\K(V^{\ot n}, W^{\ot n})
$$
stand for the subspace of $\Z_n$ invariants. The cyclic symmetrization map 
\Beq\label{2: Cyc_n^V,W}
\Ba{rccc}
\Cyc_n: & \Hom_\K(V^{\ot n}, W^{\ot n}) & \lon & \Hom(V^{\ot n}, W^{\ot n})^{\Z_n}\\
&  F  & \lon & \Cyc_n(F):= \sum_{i=0}^{n-1}
 (\tau_n^W)^i\circ F \circ (\tau^V_n)^{-i}
 \Ea
\Eeq
gives us a projection $\frac{1}{n}\Cyc_n$ onto that invariant subspace.

\subsubsection{\bf The case $V=A[1]$, $W=A$: the cyclic necklace Lie algebra}
\label{2: cyclic necklace on A}
The cyclic graded vector space we review in this subsection is the diagonal part of the higher
cyclic Hochschild complex of \cite{IKV,KTV}.  Namely, for every $k\geq 1$ consider
$$
 C_{(k)}(A):=
 \Hom_\K\bigl((A[1])^{\ot k},A^{\ot k}\bigr)^{\Z_k} \subset \Hom_\K\bigl((A[1])^{\ot k},A^{\ot k}\bigr),
$$
where the generator of $\Z_k$ acts on a linear map $F\in \Hom_\K\bigl((A[1])^{\ot k},A^{\ot k}\bigr)$ by simultaneous cyclic rotation of the
inputs in $A[1]$ and outputs in $A$:
$$
 F\lon
 \tau_k^{A}\circ F\circ(\tau_k^{A[1]})^{-1}.
$$
Thus
$$
 C_{(k)}(A)
 =
 \left\{
 F:(A[1])^{\ot k}\to A^{\ot k}
 \ \left|\
 \tau_k^A F(\tau_k^{A[1]})^{-1}=F
 \right.
 \right\},
$$
There is a natural surjection (cf.\ \eqref{2: Cyc_n^V,W}) 
\Beq\label{2: Cyc_n}
\Ba{rccl}
\Cyc_k: & \Hom_\K((A[1])^{\ot k}, A^{\ot k}) & \rar & C_{(k)}(A)\\
&  F  & \rar & \Cyc_k(F):= \sum_{i=0}^{k-1}
 (\tau_k^{A})^i\circ F \circ (\tau^{A[1]}_k)^{-i}.
 \Ea
\Eeq
The  graded vector space 
\Beq\label{2: Ccyc corrected}
 C_{\cyc}(A):=\prod_{k\geq1}C_{(k)}(A)
\Eeq
has a canonical Lie bracket $[\ ,\ ]_{\cyc}$ of degree $-1$;  equivalently,
$C_{\cyc}(A)[1]$ is a graded Lie algebra.  This bracket is the restriction to the diagonal of the generalized necklace bracket of
\cite[Definitions~2.3--2.5]{IKV}.  In more detail, let
$$
 F\in C_{(n)}(A),\qquad G\in C_{(m)}(A)
$$
be homogeneous, of degrees $|F|$ and $|G|$ as linear maps
$$
 F:(A[1])^{\ot n}\to A^{\ot n},
 \ \ \ \ G:(A[1])^{\ot m}\to A^{\ot m}.
$$
The rooted necklace gluing of $G$ into $F$ is the degree
$|F|+|G|-1$ linear map \cite{KTV}
$$
\begin{aligned}
\Comp_{n,m}(F,G):={}&
(F\ot\id_A^{\ot(m-1)})
\\
&\circ
\bigl(
\id_{A[1]}^{\ot(n-1)}\ot s\ot\id_A^{\ot(m-1)}
\bigr)
\\
&\circ
\bigl(
\id_{A[1]}^{\ot(n-1)}\ot G
\bigr):
(A[1])^{\ot n+m-1}\longrightarrow A^{\ot n+m-1}.
\end{aligned}
$$
Composing it with the cyclic symmetrization $\Cyc_{n+m-1}$ we get the necklace product,
$$
 F\circ_{\rm nec}G:=
 \Cyc_{n+m-1}\bigl(\Comp_{n,m}(F,G)\bigr).
$$
It again belongs to $C_{(n+m-1)}(A)$. The product $\circ_{\rm nec}$ is Lie-admissible: its graded
commutator
\Beqr
[F,G]_{\cyc}
&=&F\circ_{\rm nec}G
-(-1)^{(|F|-1)(|G|-1)}G\circ_{\rm nec}F \label{2: Lie_cyc on F,G}\\
&=&  \Cyc_{n+m-1}\left(
 \Comp_{n,m}(F,G)
 -
 (-1)^{(|F|-1)(|G|-1)}
 \Comp_{m,n}(G,F)
 \right)   \nonumber
\Eeqr
has degree $-1$, i.e.
$$
 |[F,G]_{\cyc}|=|F|+|G|-1,
$$
and satisfies the graded Jacobi identity.  
This is the diagonal specialization of
\cite[Proposition~5]{KTV}.

\subsubsection{\bf Reformulation in terms of $A$ only}
\label{2: subsection on A from A[1]} Using the isomorphism $s: A\rar A[1]$, we express the preceding  construction in
terms of maps between tensor powers of $A$. WE first specify the desuspension convention that determines the signs. 
\sip

 In order to keep the
two versions --- one using $A[1]$ and one using entirely  $A$ --- visually distinct, we use throughout this subsection 
capital letters
$$
 F,G,H,\ldots
$$
for maps $(A[1])^{\ot k}\to A^{\ot k}$, and the small letters
$$
 f,g,h,\ldots                   
$$
for their desuspended versions acting on tensor powers of $A$.

\sip

The standard suspension
\[
 s:A\longrightarrow A[1],\qquad |s|=-1,
\]
induces, for any $k\geq1$, the isomorphism
\[
 S_k:=s^{\ot k}:A^{\ot k}\longrightarrow (A[1])^{\ot k},
\]
where tensor products of homogeneous maps are always evaluated with the
Koszul rule.  Explicitly, for homogeneous $a_1,\ldots,a_k\in A$,
\Beq\label{2: Sn}
 S_k(a_1\ot\cdots\ot a_k)
 =
 (-1)^{\sum_{i=1}^{k}(k-i)|a_i|}
 sa_1\ot\cdots\ot sa_k.
\Eeq
For a homogeneous map
\[
 F:(A[1])^{\ot k}\lon A^{\ot k}
\]
we define its \emph{desuspension} with the standard normalization,
\Beq\label{2: des of F}
 f:=\operatorname{des}(F):=(-1)^{\binom k2} F\circ S_k:\ \ \ \
 A^{\ot k}\longrightarrow A^{\ot k}.
\Eeq
The sign \(\binom k2\) originates from the tensor-product composition rule,
$$
(s^{-1})^{\otimes k}\circ s^{\otimes k}
=
(-1)^{\binom k2}\id_{A^{\otimes k}}.
$$
Therefore
$$
(S_k)^{-1}
=
(-1)^{\binom k2}(s^{-1})^{\otimes k}.
$$
and $
 F=(-1)^{\binom k2}f\circ S_k^{-1}$.
If $F:(A[1])^{ \ot k}\rar A^{\ot k}$ has degree $|F|$ and its desuspension $f: A^{\ot k}\rar A^{\ot k} $ has degree $|f|$, then $|f|=|F|-k$.
\subsubsection{\bf Cyclic invariance after desuspension}
The  maps \eqref{2: Sn} satisfy
\Beq\label{2: tau suspension}
 \tau_k^{A[1]}\circ S_k
 =
 (-1)^{k-1}S_k\circ\tau_k^A.
\Eeq
Therefore the equality 
$$
 \tau_k^A\circ F\circ(\tau_k^{A[1]})^{-1}=F
$$
for a map $ F:(A[1])^{\ot k}\to A^{\ot k}$
is equivalent to the equality
$$
 \tau_k^A\circ f\circ(\tau_k^A)^{-1}
 =
 (-1)^{k-1}f.
$$
for its desuspension $f=\mathrm{des}(F)$.
Thus cyclic invariants in
$\Hom((A[1])^{\ot k},A^{\ot k})$ become cyclically (skew-)invariant maps
on $A^{\ot k}$.
Set
$$
 C_{(k)}^\diamond(A):=
 \left\{
 f\in\Hom_\K(A^{\ot k},A^{\ot k})
 \ \left|\
 \tau_k^Af(\tau_k^A)^{-1}=(-1)^{k-1}f
 \right.
 \right\}
$$
We have a degree zero isomorphism
$$
\Ba{ccc}
C_{(k)}(A) & \stackrel{\sim}{\lon}  &C_{(k)}^\diamond(A)[-k]\\
    F  & \lon & f:=\mathrm{des}(F) 
\Ea
$$
which induces in turn a degree zero isomorphism
\Beq\label{2: iso C_cyc to C_cyc^diamond}
C_\cyc(A)  \stackrel{\sim}{\lon} C_{\cyc}^\diamond(A)
 :=
 \prod_{k\geq1}C_{(k)}^\diamond(A)[-k].
\Eeq
The latter isomorphism makes the graded vector space $C_{\cyc}^\diamond(A)$ into a graded Lie algebra with bracket   $[ \ ,\ ]_\cyc$ of degree $-1$, which is described explicitly in the next subsection.

\subsubsection{\bf Lie bracket after desuspension} The desuspension of the cyclic symmetrization (\ref{2: Cyc_n}) is given by
$$
\Ba{rccl}
\cyc^A_k: & \Hom_\K(A^{\ot k}, A^{\ot k}) & \rar & C_{(k)}^\diamond(A)\\
&  f  & \rar & \cyc^A_k(f):= \sum_{i=0}^{k-1}
 (-1)^{i(k-1)}
 (\tau_k^A)^i\circ f\circ(\tau_k^A)^{-i}.
 \Ea
$$
Equivalently, for every homogeneous $F:(A[1])^{\ot k}\to A^{\ot k}$ one has
$$
 \operatorname{des}\bigl(\Cyc_k(F)\bigr)=\cyc_k^A\bigl(\operatorname{des}(F)\bigr),
$$
which follows immediately from \eqref{2: tau suspension}.
For homogeneous maps
$$
 f:A^{\ot n}\to A^{\ot n},
 \qquad
 g:A^{\ot m}\to A^{\ot m}
$$
define
$$
 \Comp^A_{n,m}(f,g)
 :=
 (f\ot\id_A^{\ot(m-1)})\circ (\id_A^{\ot(n-1)}\ot g):
 A^{\ot m+n-1}\lon A^{\ot m+n-1}.
$$
If
$$
 g(a_n,\ldots,a_{m+n-1})=\sum b_1\ot\cdots\ot b_m,
$$
then
$$
 \begin{aligned}
 &\Comp^A_{n,m}(f,g)(a_1,\ldots,a_{n+m-1})
 \\
 &\ \ \ \ \  =
 (-1)^{|g|(|a_1|+\cdots+|a_{n-1}|)}
 \sum
 f(a_1,\ldots,a_{n-1},b_1)
 \ot b_2\ot\cdots\ot b_m.
\end{aligned}
$$

Note that if $f\in C_{(k)}^\diamond(A)$ has degree $|f|$, then its degree as an element of $C_{(k)}^\diamond(A)[-k]$
is denoted by $\| f\|$, and one has
$$
 \|f\|=|f|+k
$$
%

\sip

The formula \eqref{2: des of F} gives the following useful identity for rooted compositions. If $f=\text{des}(F)$, $g=\text{des}(G)$, then
$$ 
 \operatorname{des}\bigl(\Comp_{n,m}(F,G)\bigr)
 =(-1)^{(n-1)|g|}\Comp^A_{n,m}(f,g).
$$ 
Indeed, before inserting the constant desuspension factors, moving the degree-$|G|$ map $G$ and the degree-$(-1)$ suspension on its distinguished output past the preceding $n-1$ suspended inputs contributes
$(-1)^{(n-1)(|G|+1)}$. Using $|G|=|g|+m$ and
\[
 \binom{n+m-1}{2}-\binom n2-\binom m2=(n-1)(m-1)
\]
reduces the total exponent to $(n-1)|g|$ modulo $2$.

\sip

Transporting the necklace bracket (\ref{2: Lie_cyc on F,G}) through the isomorphism \eqref{2: iso C_cyc to C_cyc^diamond}  gives the following explicit formula
\Beq\label{2: Lie_cyc bracket on A}
 \begin{aligned}
 [f,g]_{\cyc}
 =&
 (-1)^{(n-1)|g|}
 \cyc_{n+m-1}^A
 \Bigl(
 \Comp^A_{n,m}(f,g)
 \\
 &\hspace{17mm}
 -
 (-1)^{|f||g|+(n-1)(m-1)}
 \Comp^A_{m,n}(g,f)
 \Bigr).
 \end{aligned}
\Eeq
We use here the degree $|f|$ (resp.\ $|g|$) of $f=\mathrm{des}(F)$ (resp.\ $g=\mathrm{des}(G)$) as an element of $C_{(n)}^\diamond$ (resp.\ $C_{(m)}^\diamond$); we call these degrees {\it internal}\, from now on. In terms of their (so-called {\it external}) degrees $\|f\|=|f|+n$ and $\|g\|=|g|+m$ as elements of $C_{\cyc}^\diamond(A)$ one has
$$
[f,g]_{\cyc}
 =
 -(-1)^{(\|f\|-1)(\|g\|-1)}
 [g,f]_{\cyc}.
$$
Note that 
$$
 |\ [f,g]_{\cyc}\ |=|f|+|g|,
 \qquad
 \|\ [f,g]_{\cyc}\ \|=\|f\|+\|g\|-1,
$$
We conclude that {\it the graded vector space, 
$$
 C_{\cyc}^\diamond(A)=
 \prod_{k\geq1}C_{(k)}^\diamond(A)[-k],
$$
is a Lie algebra with the Lie bracket $[\ ,\ ]_\cyc$  of degree $-1$ given by \eqref{2: Lie_cyc bracket on A}.}

\subsubsection{\bf Low-arity example}
Let $\nu_2:A^{\ot2}\to A^{\ot2}$ be a degree-zero double bracket. Then
$|\nu_2|=0$ and $\|\nu_2\|=2$. Formula \eqref{2: Lie_cyc bracket on A} gives
$$
 \frac{1}{2}[\nu_2,\nu_2]_{\cyc}
 =\cyc_3^A\Bigl((\nu_2\ot\id)\circ (\id\ot \nu_2)\Bigr),
$$
which is precisely the triple Jacobiator of $\nu_2$ (cf.\ \eqref{2: Jacobiator of mu_2})

\subsection{$\DLie_\infty$-algebras as MC elements}
Given a dg vector space $(A,d)$, a collection of linear maps \eqref{2: Dlie_infty as mu_n} defines a   $\DLie_\infty$-structure if and only if the following 
equation \cite{L}
\Beq\label{2: d mu_n eqn}
 d_{\Hom}\mu_n +\sum_{\substack{i+j=n+1\\i,j\ge2}}
 (-1)^{(i-1)j}\cyc_n
 \Bigl((\mu_i\ot\id^{\ot(j-1)})\circ
       (\id^{\ot(i-1)}\ot\mu_j)\Bigr)=0
       \Eeq
holds for every $n\geq 2$; this is the generator form of the differential in
$\DLie_\infty$ described above.  Since $|\mu_n|=2-n$, each $\mu_n$ has
external degree
\[
 \|\mu_n\|=|\mu_n|+n=2
\]
in $C_{\cyc}^\diamond(A)$.  Hence the family of equations
\eqref{2: d mu_n eqn} is equivalently the single Maurer--Cartan equation
\[
 d_{\Hom}\mu+\frac12[\mu,\mu]_{\cyc}=0,
 \qquad
 \mu:=\sum_{n\ge2}\mu_n\in C_{\cyc}^\diamond(A),
 \qquad \|\mu\|=2.
\]
Thus $\DLie_\infty$-algebra structures on $A$ are equivalent to
Maurer--Cartan elements with zero unary component in the degree-$(-1)$ dg Lie algebra
$\bigl(C_{\cyc}^\diamond(A),d_{\Hom},[\ ,\ ]_{\cyc}\bigr)$ in the
present grading convention.  If all components except $\mu_2$ vanish,
this reduces to a dg double Lie algebra structure.

\subsection{Remark on pre-Calabi-Yau algebras} For any (possibly infinite-dimensional) graded vector space $A$  there is an associated 
{\em higher}\,
 Hochschild graded vector space \cite{IKV,KTV} 
$$
C(A)_{\text{\tiny pCY}} :=\prod_{m\geq 1} 
\left( \bigoplus_{n_1,\ldots, n_m\geq 0\atop m+n_1+...+n_m\geq 2}
\Hom\left(\bigotimes_{i=1}^{m}
(A[1])^{\ot n_i}, A^{\ot m}\right)\right)_{\Z_m},
$$
which comes equipped with a degree $-1$ Lie bracket $[\ ,\ ]$; Maurer-Cartan elements of the Lie algebra $(C(A)_{\text{\tiny pCY}}, [\ ,\ ])$ are called {\it pre-CY algebra structures on $A$}. The Lie algebra $C_\cyc(A)$ discussed above is a Lie subalgebra of $C(A)_{\text{\tiny pCY}}$.

\bip

\bip

{\Large
\section{\bf Polyderivational $\DLie_\infty$-algebras versus homotopy double Poisson algebras}
}

\mip

\subsection{Lie algebra of brackets} 
Let $A$ be a graded associative algebra.  We endow $A^{\ot n}$ with the {\it outer}\, $A$-bimodule structure defined by
$$
a\cdot(a_1\otimes\cdots\otimes a_n)\cdot b
 =(aa_1)\otimes a_2\otimes\cdots\otimes(a_nb)
$$
 Given a homogeneous  element of  $C_{(n)}^\diamond(A)$, that is a linear map of degree, say $d$,
$$
\Ba{rccc}
\{\!\{-,...,-\}\!\}:&  A^{\ot n} & \lon & A^{\ot n}\\
&      a_1\ot a_2 \ot ... \ot a_n   &\lon & \{\!\{a_1,...,a_{n-1}, a_n\}\!\},
\Ea
$$
satisfying the cyclic (skew-)symmetry condition
$$
 \{\!\{-,..., -\}\!\}=(-1)^{n+1} \tau_n \circ  \{\!\{-,..., -\}\!\} \circ \tau_n^{-1},
$$
we call it an {\it $n$-bracket}\, if it is a derivation in the last slot,
$$
\{\!\{a_1,...,a_{n-1}, ab\}\!\}=(-1)^{|a|(d+|a_1|+...|a_{n-1}|)}
a\{\!\{a_1,...,a_{n-1}, b\}\!\}+\{\!\{a_1,...,a_{n-1}, a\}\!\}b.
$$

For any $n\geq1$, let
$\Br_n(A)\subset C_{(n)}^\diamond(A)$ denote the linear space spanned by such $n$-brackets, and set
$$
\Br(A):=
 \prod_{n\geq1}\Br_n(A)[-n]
 \subset C_{\cyc}^\diamond(A).
$$

\subsubsection{\bf Theorem}\label{3: closure of brackets} {\it For a graded  algebra $A$, 
the subspace $\Br(A)\subset C_{\cyc}^\diamond(A)$ is a Lie subalgebra, that is, given any $n$-bracket $\al_n$ and any $m$-bracket $\be_m$, their commutator
$$
 [\alpha_n,\beta_m]_{\cyc}\in \Br_{n+m-1}(A).
$$
 is an $(m+n-1)$-bracket.}

\subsubsection{\bf Remark}
The binary case of this Theorem goes back to Van den Bergh: for an even double bracket $\{\!\{-, -\}\!\}$
its Jacobiator 
\Beqrn
\{\!\{-,-,-\}\!\}&:=& \frac{1}{2} \Bigl[ \{\!\{-, -\}\!\}, \{\!\{-, -\}\!\}\Bigr]_\cyc\\
&=&
 \mathrm{cyc}^A_3\Bigl((\{\!\{-, -\}\!\}\ot \Id)\circ (\Id\ot \{\!\{-, -\}\!\})\Bigr):\ \  A^{\ot 3}\lon  A^{\ot 3},
\Eeqrn
is a triple bracket \cite[Proposition~2.3.1]{VdB}. Van den Bergh also constructed the double
Schouten--Nijenhuis bracket on noncommutative polyvector fields
\cite[Theorem~3.2.2]{VdB} and related polyvector fields to higher brackets
\cite[Propositions~4.1.1--4.1.2]{VdB}. The arbitrary-arity case was established by Pridham in
\cite[Definition~2.6 and Proposition~2.8]{Pr}. Note that no smoothness assumption on $A$ is needed in the above Theorem.

\subsection{Double Poisson algebra}
An associative algebra $A$ equipped with a degree zero double bracket $\{\!\{-, -\}\!\}\in \Br_{2}(A)$ whose triple Jacobiator vanishes is called a {\it double Poisson algebra}.

\sip

Thus a double Poisson algebra $A$ is a double Lie algebra whose last entry in the double bracket is a derivation of $A$ with respect to the outer $A$-bimodule structure.

\subsection{\bf Properad $\DP$ governing double Poisson algebras and its minimal resolution}\label{3: subsec on DPois} The properad $\DP$ is  an extension of the properad $\DLie$ governing double Lie algebras. It is a quotient 
of the free properad generated by two degree zero ribbon corollas  (i.e.\ their set of out- and in-legs is cyclically ordered clockwise),
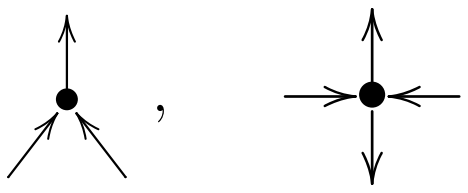
\Beq\label{2: Ass and Dlie(2,2) corollas}
 \Ba{c}\resizebox{9mm}{!}{  \xy
(0,6)*{}="1";
    (0,0.2)*{\bu}="L";
  (-4,-5)*{}="C";
   (+4,-5)*{}="D";
\ar @{->} "D";"L" <0pt>
\ar @{->} "C";"L" <0pt>
\ar @{<-} "1";"L" <0pt>
 \endxy}
 \Ea,
 \ \ \  
  \Ba{c}\resizebox{13mm}{!}{  \xy
(0,-5)*{}="U";
(0,+5)*{}="D";
    (0,0)*{\bu}="C";
  (5,0)*{}="R";
   (-5,0)*{}="L";
\ar @{->} "C";"U" <0pt>
\ar @{->} "C";"D" <0pt>
\ar @{<-} "C";"L" <0pt>
\ar @{<-} "C";"R" <0pt>
 \endxy}
 \Ea\ 
\Eeq
modulo the ideal generated by the following relations

 \Beq\label{3: DPois relations in graphs}
 \Ba{c}\resizebox{13.5mm}{!}
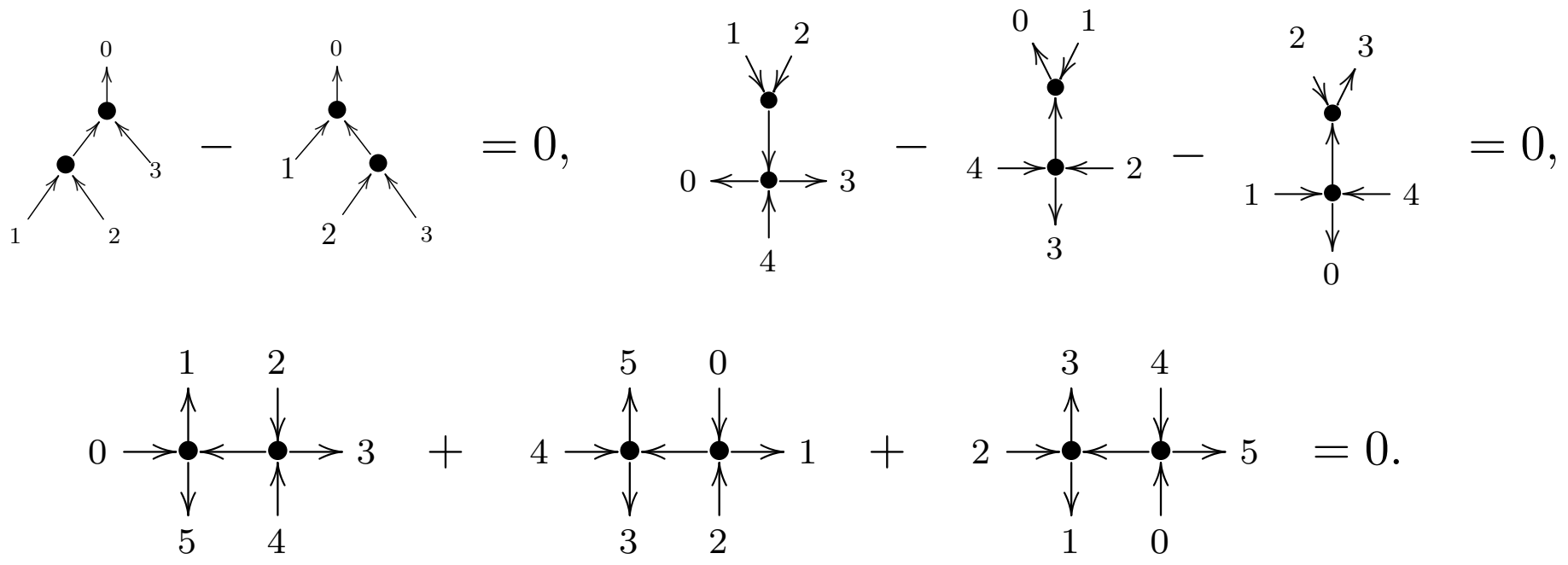
{  \xy
(-9,10)*{^0}="1";
    (-9,+3)*{\bbu}="L";
 (-14,-3.5)*{\bbu}="B";
 (-20,-12)*+{_1}="b1";
 (-8,-12)*+{_2}="b2";
  (-3,-4)*{_3}="C";
\ar @{->} "C";"L" <0pt>
\ar @{->} "B";"L" <0pt>
\ar @{<-} "B";"b1" <0pt>
\ar @{<-} "B";"b2" <0pt>
\ar @{<-} "1";"L" <0pt>
 \endxy}
 \Ea
 -
  \Ba{c}\resizebox{13.5mm}{!}{  \xy
(9,10)*{^0}="1";
    (9,+3)*{\bbu}="L";
 (14,-3.5)*{\bbu}="B";
 (20,-12)*+{_3}="b1";
 (8,-12)*+{2}="b2";
  (3,-4)*{1}="C";
\ar @{->} "C";"L" <0pt>
\ar @{->} "B";"L" <0pt>
\ar @{<-} "B";"b1" <0pt>
\ar @{<-} "B";"b2" <0pt>
\ar @{<-} "1";"L" <0pt>
 \endxy}
 \Ea
 =0, 
 \ \ \    \Ba{c}\resizebox{17mm}{!}{  \xy
(-3,13)*+{_1}="UL";
(3,13)*+{_2}="UR";
(0,7)*{\bu}="U";
(0,-7)*+{_4}="D";
    (0,0)*{\bu}="C";
  (7,0)*+{_3}="R";
   (-7,0)*+{_0}="L";
\ar @{<-} "U";"UL" <0pt>   
\ar @{<-} "U";"UR" <0pt>  
\ar @{<-} "C";"U" <0pt>
\ar @{<-} "C";"D" <0pt>
\ar @{->} "C";"L" <0pt>
\ar @{->} "C";"R" <0pt>
 \endxy}
 \Ea
 \hspace{-1mm}
 -
 \hspace{-2mm}
   \Ba{c}\resizebox{17mm}{!}{  \xy
(-3,13)*+{_0}="UL";
(3,13)*+{_1}="UR";
(0,7)*{\bu}="U";
(0,-7)*+{_3}="D";
    (0,0)*{\bu}="C";
  (7,0)*+{_2}="R";
   (-7,0)*+{_4}="L";
\ar @{->} "U";"UL" <0pt>   
\ar @{<-} "U";"UR" <0pt>  
\ar @{->} "C";"U" <0pt>
\ar @{->} "C";"D" <0pt>
\ar @{<-} "C";"L" <0pt>
\ar @{<-} "C";"R" <0pt>
 \endxy}
 \hspace{0mm}
-
\hspace{-2mm}
     \Ba{c}\resizebox{17mm}{!}{  \xy
(-3,13)*+{^2}="UL";
(3,13)*+{_3}="UR";
(0,7)*{\bu}="U";
(0,-7)*+{_0}="D";
    (0,0)*{\bu}="C";
  (7,0)*+{_4}="R";
   (-7,0)*+{_1}="L";
\ar @{<-} "U";"UL" <0pt>   
\ar @{->} "U";"UR" <0pt>  
\ar @{->} "C";"U" <0pt>
\ar @{->} "C";"D" <0pt>
\ar @{<-} "C";"L" <0pt>
\ar @{<-} "C";"R" <0pt>
 \endxy}
 \Ea
 \Ea
 \hspace{-2mm}
 =0,
\Eeq
$$ 
  \Ba{c}\resizebox{26mm}{!}{  \xy
(0,-7)*+{_5}="D";
(0,+7)*+{_1}="U";
 (-7,0)*+{_0}="L";
(0,0)*{\bu}="C";
(7,0)*{\bu}="CR";
  (7,-7)*+{_4}="RD";
(7,+7)*+{_2}="RU";
 (14,0)*+{_3}="RR";
\ar @{->} "C";"U" <0pt>
\ar @{->} "C";"D" <0pt>
\ar @{<-} "C";"L" <0pt>
\ar @{<-} "C";"CR" <0pt>
\ar @{<-} "CR";"RU" <0pt>
\ar @{<-} "CR";"RD" <0pt>
\ar @{->} "CR";"RR" <0pt>
 \endxy}
 \Ea
 +
  \Ba{c}\resizebox{26mm}{!}{  \xy
(0,-7)*+{_3}="D";
(0,+7)*+{_5}="U";
 (-7,0)*+{_4}="L";
(0,0)*{\bu}="C";
(7,0)*{\bu}="CR";
  (7,-7)*+{_2}="RD";
(7,+7)*+{_0}="RU";
 (14,0)*+{_1}="RR";
\ar @{->} "C";"U" <0pt>
\ar @{->} "C";"D" <0pt>
\ar @{<-} "C";"L" <0pt>
\ar @{<-} "C";"CR" <0pt>
\ar @{<-} "CR";"RU" <0pt>
\ar @{<-} "CR";"RD" <0pt>
\ar @{->} "CR";"RR" <0pt>
 \endxy}
 \Ea
  +
  \Ba{c}\resizebox{26mm}{!}{  \xy
(0,-7)*+{_1}="D";
(0,+7)*+{_3}="U";
 (-7,0)*+{_2}="L";
(0,0)*{\bu}="C";
(7,0)*{\bu}="CR";
  (7,-7)*+{_0}="RD";
(7,+7)*+{_4}="RU";
 (14,0)*+{_5}="RR";
\ar @{->} "C";"U" <0pt>
\ar @{->} "C";"D" <0pt>
\ar @{<-} "C";"L" <0pt>
\ar @{<-} "C";"CR" <0pt>
\ar @{<-} "CR";"RU" <0pt>
\ar @{<-} "CR";"RD" <0pt>
\ar @{->} "CR";"RR" <0pt>
 \endxy}
 \Ea=0.
$$
The input legs of each such corolla are assigned cohomological degree $-1$, the output legs degree $0$, and the vertex is assigned the degree $2$. Hence both generating corollas have total degree zero. Each corolla is tacitly assumed to be equipped with an ordering of incoming legs (up to a permutation and multiplication by the sign of that permutation). 

\sip

The trivalent generator stands for the associative multiplication in a double Poisson algebra, while the four-valent generator for the double Lie bracket.

\sip

Leray proved that this properad is Koszul \cite[Theorem~5.11]{L}. For the description of its minimal resolution $\DP_\infty$ see \cite[\S\,1]{LV}. It is generated by ribbon $(m,n)$-corollas with $m\geq 1$ outgoing legs and $n\geq 2$ incoming legs, $m\leq n$, such that no two outgoing edges are neighboring each other (i.e.\ there is at least one incoming edge between them in the clockwise cyclic ordering). For example, a generating corolla with three outgoing legs and four incoming legs is of the form 
$$
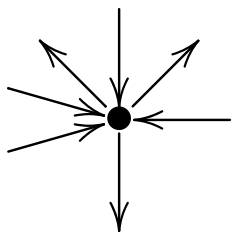
\Ba{c}\resizebox{16mm}{!}{  \xy
(0,7)*{}="U";
(-5,5)*{}="UL";
(5,5)*{}="UR";
(0,-7)*{}="D";
    (0,0)*{\bu}="C";
(-7,2)*{}="L1";
(-7,-2)*{}="L2";    
  (7,0)*{}="R";
  
\ar @{<-} "C";"U" <0pt>
\ar @{->} "C";"UL" <0pt>
\ar @{->} "C";"UR" <0pt>
\ar @{->} "C";"D" <0pt>
\ar @{<-} "C";"L1" <0pt>
\ar @{<-} "C";"L2" <0pt>
\ar @{<-} "C";"R" <0pt>
 \endxy}
 \Ea.
$$
Each such $(m,n)$-corolla has degree $2-n$  and comes equipped with an orientation understood as an ordering --- up to a permutation and its sign --- of its incoming legs (we use the same rule of assigning degrees to parts of $C_{m,n}$ as we used
for the generating corollas of $\DP$).

\sip

The differential $\delta$ in the properad $\DP_\infty$ 
is defined via its action on the unique vertex $v$ of the generating $(m,n)$ corollas (cf.\ \eqref{2: d on C_m,m}),
$$
\delta C_{m,n}:= -\sum C_{m,n} \circ_v \Ba{c}\resizebox{3mm}{!}{ \xy
 (0,-3)*{\bu}="a",
(0,3)*{\bu}="b",
\ar @{->} "a";"b" <0pt>
\endxy}\Ea
$$
where the right hand side stands for (i) the substitution into the vertex $v$ of the corolla $C_{m,n}$ the graph 
$\resizebox{3mm}{!}{ \xy
 (0,-1)*{\bu}="a",
(0,5)*{\bu}="b",
\ar @{->} "a";"b" <0pt>
\endxy }
$
and then (ii) taking the sum over all possible re-attachments  of the dangling legs of $v$ 
to the newly created two vertices in such a way that the cyclic order of the dangling edges is respected, and the resulting two new corollas are of the legitimate type. If $\bigwedge h_{in}$ is a given orientation of $C_{m,n}$, then the orientation of each summand in $\delta C_{m,n}$ is defined by $h_{new} \wedge \bigwedge h_{in}$, where $h_{new}$ is the end-half-edge of the directed edge in $\resizebox{3mm}{!}{ \xy
 (0,-1)*{\bu}="a",
(0,5)*{\bu}="b",
\ar @{->} "a";"b" <0pt>
\endxy }
$.  
 For example
$$
\delta \Ga:= \sum_{v\in V(\Ga)} 
\delta_v\Ga,
$$
and the graph $\delta_v\Ga$ is obtained from $\Ga$  by substituting into the vertex $v$ the ribbon graph $\xy
 (0,0)*{\bu}="a",
(5,0)*{\bu}="b",
\ar @{->} "a";"b" <0pt>
\endxy$ and then taking the  sum over all reattachments preserving the  cyclic order and giving each new  vertex at least two inputs, at least one output, and no adjacent outputs (cf. \S {\ref{2: subsect on DLie_infty}}).

\sip 
There is a morphism of dg properads
$$
f: \DP_\infty \lon \DP, \ \ \ \ \ f(C_{m,n})=0 \ \ \ \forall (m,n)\notin \{(1,2), (2,2)\}.
$$ 
 which is a quasi-isomorphism \cite{LV}.

\subsection{Polyderivational $\DLie_\infty$-algebras}\label{3: subsec on deriv DLie_infty} Let $A$ be a dg algebra. A $\DLie_\infty$-algebra structure \eqref{2: Dlie_infty as mu_n} on $A$ is called {\it polyderivational}\, if each operation $\mu_n$ is an $n$-bracket, that is, a derivation of $A$ in the last slot with respect to the outer $A$-bimodule structure.

\sip

There is a dg properad $\PDLie_\infty$ which governs polyderivational $\DLie_\infty$-algebras. It is the quotient of the dg free properad $\DP_\infty$ by the differential closure $K=I+\delta I$ of the graded ideal $I\subset \DP_\infty$ generated by all corollas $C_{m,n}$ with $m\neq n$ except the corolla $C_{1,2}$ standing for the associative multiplication in representations. Thus there is a short exact sequence of morphisms of dg properads
$$
0 \lon K \lon \DP_\infty \stackrel{\pi}{\lon} \PDLie_\infty \lon 0.
$$ 
In particular, every polyderivational $\DLie_\infty$-algebra is a $\DP_\infty$-algebra.

\subsubsection{\bf Theorem}\label{3: Theorem on qis of two properads} {\it The epimorphism of dg properads
$$
\DP_\infty \stackrel{\pi}{\lon} \PDLie_\infty
$$
is a quasi-isomorphism.}

\sip

We show the proof of this statement in the Appendix.

\bip

{\Large
\section{\bf Double quasi-Poisson algebras and double derivations}
}

\mip

\subsection{Double quasi-Poisson algebras}
Let $A$ be a unital graded associative algebra. We equip $A^{\otimes 2}$ with the outer
$A$-bimodule structure
\[
 a\cdot(u\otimes v)\cdot b=au\otimes vb.
\]
A homogeneous linear map
$$
 \Ba{rccc}
 D: & A & \rar & A^{\otimes 2}\\
    & a & \lon & \sum D'(a)\otimes D''(a)
 \Ea
$$
is called a {\it double derivation} if
$$
 D(ab)=D(a)b+(-1)^{|a||D|}aD(b)
$$
for all homogeneous $a,b\in A$. For example, the degree-zero map
\Beq\label{2: E definition}
 \Ba{rccc}
 \EA: & A & \lon & A\otimes A\\
      & a & \lon & a\otimes 1-1\otimes a
 \Ea
\Eeq
is a double derivation.

\sip

Each homogeneous double derivation $D:A\rar A\otimes A$ of arbitrary
degree $d=|D|$ gives rise to an associated triple bracket of degree $3d$
(the graded version of the construction in \cite{VdB}). For homogeneous
$a,b,c\in A$, it is given by
$$
 \{\!\{a,b,c\}\!\}_D
 =\sum (-1)^{\epsilon}
 D'(c)D''(a)\otimes D'(a)D''(b)\otimes D'(b)D''(c),
$$
where the sign is computed separately for each homogeneous tensor summand,
$$
 \epsilon=d|b|+|D'(c)|(|a|+|b|)
       +|D'(a)||D''(a)|+|D'(b)||D''(b)|.
$$

In particular,  we obtain
\[
\begin{aligned}
\{\!\{a,b,c\}\!\}_{\EA}={}&
 a\otimes1\otimes bc+1\otimes ab\otimes c-1\otimes a\otimes bc-a\otimes b\otimes c
 \\
&
 +(-1)^{|c|(|a|+|b|)}\bigl(ca\otimes b\otimes1
 + c\otimes a\otimes b- ca\otimes1\otimes b
 - c\otimes ab\otimes1\bigr).
\end{aligned}
\]

Let $\mu_2=\{\!\{-,-\}\!\}$ be a degree-zero double bracket on $A$.
Recall that its triple Jacobiator is defined by
\eqref{2: Jacobiator of mu_2}. Explicitly, putting
$J^L=(\mu_2\otimes\mathrm{id})\circ(\mathrm{id}\otimes\mu_2)$,
one has, for homogeneous $a,b,c$,
$$
\{\!\{a,b,c\}\!\}=J^L(a,b,c)\\
 +(-1)^{|a|(|b|+|c|)}\tau_3^A J^L(b,c,a)+(-1)^{|c|(|a|+|b|)}(\tau_3^A)^2J^L(c,a,b),
 $$
where $\tau_3^A$ is the graded cyclic rotation of
\eqref{2: tau_n^A}.
A degree-zero double bracket on $A$ is called {\it double quasi-Poisson}
if its triple Jacobiator satisfies
\Beq\label{4: quasi-double P eq}
 \{\!\{a,b,c\}\!\}=\frac{\tau}{4}\{\!\{a,b,c\}\!\}_{\EA}
\Eeq
for all homogeneous $a,b,c\in A$ and some parameter $\tau\in\K$.
Our normalized convention is $\tau=1$; the Massuyeau--Turaev convention
used later corresponds to $\tau=4$. Rescaling the double bracket by
$\lambda$ replaces $\tau$ by $\lambda^2\tau$. Thus a nonzero parameter
can be normalized to $1$ whenever $\tau$ has a square root in the
ground field $\K$.

\subsubsection{\bf Pictorial presentation} If we represent multiplication
$a_1\ot a_2 \rar a_1a_2$ and a double derivation $D: a \rar D'(a)\ot D''(a)$ by the following planar $(1,2)$- and $(2,1)$-corollas respectively,
$$
 \Ba{c}\resizebox{18mm}{!}
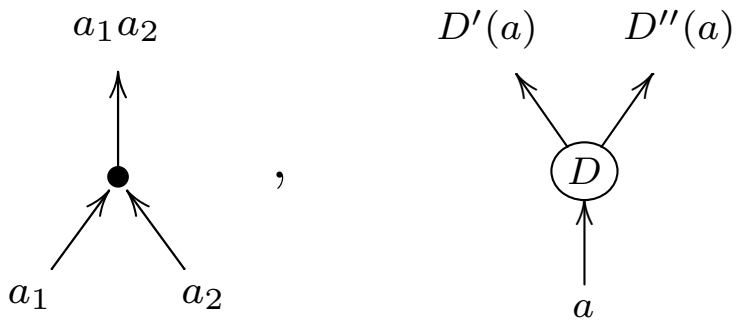
{  \xy
(0,10)*+{^{a_1a_2}}="1";
    (0,0.2)*{\bu}="L";
  (-6,-8)*+{_{a_1}}="C";
   (6,-8)*+{_{a_2}}="D";
\ar @{->} "D";"L" <0pt>
\ar @{->} "C";"L" <0pt>
\ar @{<-} "1";"L" <0pt>
 \endxy}
 \Ea,
\ \ \ \ \
\Ba{c}
\resizebox{22mm}{!}{%
\xy
 (0,0)*+[o][F-]{\scriptstyle D}="D";
 (-7,10)*+{^{D'(a)}}="outL";
 (7,10)*+{^{D''(a)}}="outR";
 (0,-10)*+{_a}="in";
 \ar "in";"D"
 \ar "D";"outL"
 \ar "D";"outR"
\endxy}
\Ea
$$
then the compatibility between these two operations takes the following pictorial form
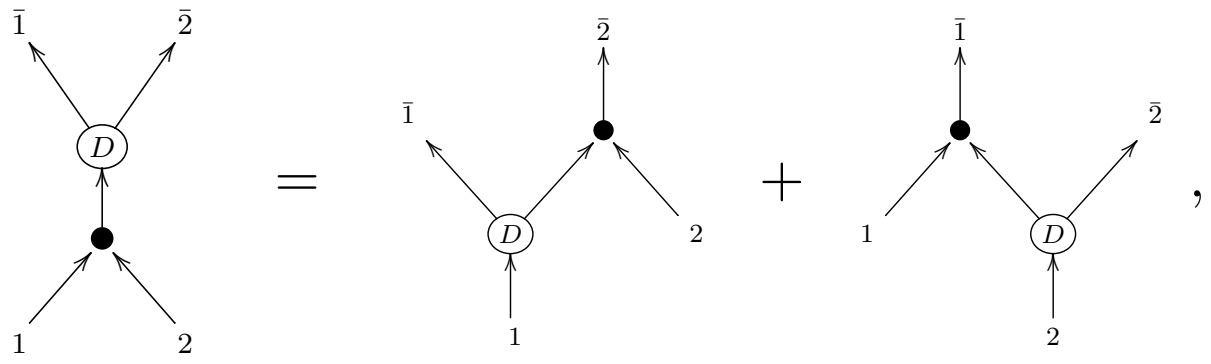
\Beq\label{4: D graph com with ass graphs}
\Ba{c}
\resizebox{12mm}{!}{%
\xy
 (0,4)*+[o][F-]{\scriptstyle D}="D";
 (0,-5)*{\bbu}="m";
 (-7,-13)*{}="a";
 (7,-13)*{}="b";
 (-7,14)*{}="o1";
 (7,14)*{}="o2";
 (-8,-15)*{\scriptstyle 1};
 (8,-15)*{\scriptstyle 2};
 (-8,16)*{\scriptstyle \bar1};
 (8,16)*{\scriptstyle \bar2};
 \ar "a";"m"
 \ar "b";"m"
 \ar "m";"D"
 \ar "D";"o1"
 \ar "D";"o2"
\endxy}
\Ea \ \ 
= \ \
\Ba{c}
\resizebox{20mm}{!}{%
\xy
 (-3,-5)*+[o][F-]{\scriptstyle D}="D";
 (7,6)*{\bbu}="m";
 (-3,-14)*{}="a";
 (15,-3)*{}="b";
 (-12,5)*{}="o1";
 (7,15)*{}="o2";
 (-2.5,-16)*{\scriptstyle 1};
 (17,-5)*{\scriptstyle 2};
 (-14,8)*{\scriptstyle \bar1};
 (7,17)*{\scriptstyle \bar2};
 \ar "a";"D"
 \ar "D";"o1"
 \ar "D";"m"
 \ar "b";"m"
 \ar "m";"o2"
\endxy}
\Ea
\;+\;
\Ba{c}
\resizebox{20mm}{!}{%
\xy
 (3,-5)*+[o][F-]{\scriptstyle D}="D";
 (-7,6)*{\bbu}="m";
 (-15,-3)*{}="a";
 (3,-14)*{}="b";
 (-7,15)*{}="o1";
 (12,5)*{}="o2";
 (-17,-5)*{\scriptstyle 1};
 (3,-16)*{\scriptstyle 2};
 (-7,17)*{\scriptstyle \bar1};
 (14,8)*{\scriptstyle \bar2};
 \ar "b";"D"
 \ar "D";"m"
 \ar "D";"o2"
 \ar "a";"m"
 \ar "m";"o1"
\endxy}
\Ea,
\Eeq
while the associated triple bracket $\{\!\{-,-,-\}\!\}_D$ takes the form
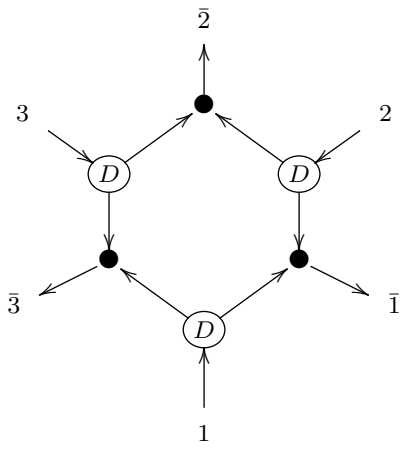
\Beq\label{4: graph for cM_3(DDD)}
\Ba{c}
\resizebox{26mm}{!}{%
\xy
  (0,-12)*+[o][F-]{\scriptstyle D}="D1";
  (-11,6)*+[o][F-]{\scriptstyle D}="D2";
  (11,6)*+[o][F-]{\scriptstyle D}="D3";
  (-11,-4)*{\bbu}="m2";
  (0,14)*{\bbu}="m3";
  (11,-4)*{\bbu}="m1";
  (0,-21)*{}="in1";
  (-18,11)*{}="in2";
  (18,11)*{}="in3";
  (-19,-8)*{}="out2";
  (0,21)*{}="out3";
  (19,-8)*{}="out1";
  (0,-24)*{\scriptstyle 1};
  (-21,13)*{\scriptstyle 3};
  (21,13)*{\scriptstyle 2};
  (-22,-9)*{\scriptstyle \bar3};
  (0,24)*{\scriptstyle \bar2};
  (22,-9)*{\scriptstyle \bar1};
  \ar "in1";"D1"
  \ar "in2";"D2"
  \ar "in3";"D3"
  \ar "D1";"m1"
  \ar "D1";"m2"
  \ar "D2";"m2"
  \ar "D2";"m3"
  \ar "D3";"m3"
  \ar "D3";"m1"
  \ar "m1";"out1"
  \ar "m2";"out2"
  \ar "m3";"out3"
\endxy}
\Ea
\Eeq
which makes its  $\cyc_3$-invariant structure transparent.

\subsection{Higher brackets out of double derivations}\label{4: subsec on double der}
For any natural number $p\geq 1$ consider a linear map multiplying consecutive pairs of  tensor factors
$$
\Ba{rccc}
\text{mult}^{\ot p}: & A^{\ot 2p} &\lon & A^{\ot p}\\
     & {a}_1'\ot {a}_1''\ot {a}_2'\ot {a}_2''\ot... \ot {a}_{p}' \ot {a}_{p}'' &\lon &
     ({a}_1' {a}_1'')\ot ({a}_2'{a}_2'')\ot... \ot ({a}_{p}' {a}_{p}''),
\Ea
$$
and let $\tau_p'$ be a cyclic permutation acting only on the primed tensor factors in $A^{\ot 2p}$ as follows
$$
\Ba{rccc}
\tau_p': & A^{\ot 2p} &\lon & A^{\ot 2p}\\
     &{a}_1'\ot {a}_1''\ot... \ot {a}_{p}' \ot {a}_{p}''
     &\lon & (-1)^{\text{Koszul}}
     {a}_p'\ot {a}_1''\ot {a}_1'\ot {a}_2''\ot... \ot {a}_{p-1}' \ot {a}_{p}''
\Ea
$$
Given a collection of homogeneous double derivations 
$$
\left\{D_i({a})=\sum D_i'( a)\ot D_i''(a) \ \ \forall \ {a}\in A\right\}_{i\in [p]}, \ \ \ p\geq 1,
$$
there is an associated linear map
$$
M_p(D_1,D_2,\ldots,D_p): A^{\ot p}\lon A^{\ot p}
$$
given by the composition
$$
M_p(D_1,D_2,\ldots,D_p):=\text{mult}^{\ot p}\circ \tau_p' \circ (D_1\ot D_2\ot \ldots\ot D_p).
$$
with the Koszul sign of the tensor evaluation and of the output-leg permutation. Its cyclic symmetrization is
$$
 \cM_p( D_1\cdots D_p)
 :=\cyc^{A}_p\bigl(M_p(D_1,\ldots,D_p)\bigr).
$$
For example (with clockwise cyclic ordering of double derivations),
$$
\cM_3(D_1, D_2, D_3)=
\Ba{c}
\resizebox{26mm}{!}
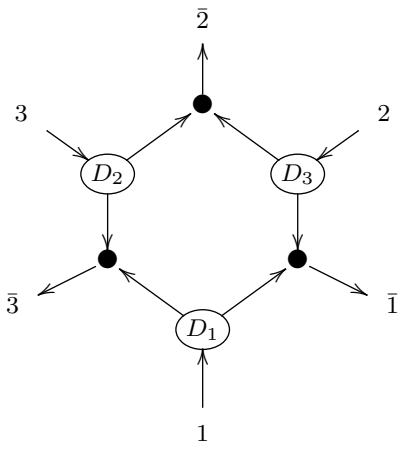
{%
\xy
  (0,-12)*+[o][F-]{\scriptstyle D_1}="D1";
  (-11,6)*+[o][F-]{\scriptstyle D_2}="D2";
  (11,6)*+[o][F-]{\scriptstyle D_3}="D3";
  (-11,-4)*{\bbu}="m2";
  (0,14)*{\bbu}="m3";
  (11,-4)*{\bbu}="m1";
  (0,-21)*{}="in1";
  (-18,11)*{}="in2";
  (18,11)*{}="in3";
  (-19,-8)*{}="out2";
  (0,21)*{}="out3";
  (19,-8)*{}="out1";
  (0,-24)*{\scriptstyle 1};
  (-21,13)*{\scriptstyle 3};
  (21,13)*{\scriptstyle 2};
  (-22,-9)*{\scriptstyle \bar3};
  (0,24)*{\scriptstyle \bar2};
  (22,-9)*{\scriptstyle \bar1};
  \ar "in1";"D1"
  \ar "in2";"D2"
  \ar "in3";"D3"
  \ar "D1";"m1"
  \ar "D1";"m2"
  \ar "D2";"m2"
  \ar "D2";"m3"
  \ar "D3";"m3"
  \ar "D3";"m1"
  \ar "m1";"out1"
  \ar "m2";"out2"
  \ar "m3";"out3"
\endxy}
\Ea
+
\Ba{c}
\resizebox{26mm}{!}
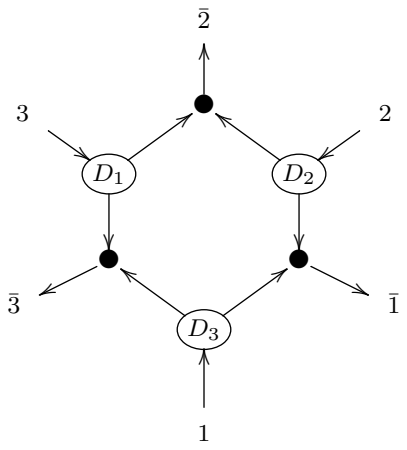
{%
\xy
  (0,-12)*+[o][F-]{\scriptstyle D_3}="D1";
  (-11,6)*+[o][F-]{\scriptstyle D_1}="D2";
  (11,6)*+[o][F-]{\scriptstyle D_2}="D3";
  (-11,-4)*{\bbu}="m2";
  (0,14)*{\bbu}="m3";
  (11,-4)*{\bbu}="m1";
  (0,-21)*{}="in1";
  (-18,11)*{}="in2";
  (18,11)*{}="in3";
  (-19,-8)*{}="out2";
  (0,21)*{}="out3";
  (19,-8)*{}="out1";
  (0,-24)*{\scriptstyle 1};
  (-21,13)*{\scriptstyle 3};
  (21,13)*{\scriptstyle 2};
  (-22,-9)*{\scriptstyle \bar3};
  (0,24)*{\scriptstyle \bar2};
  (22,-9)*{\scriptstyle \bar1};
  \ar "in1";"D1"
  \ar "in2";"D2"
  \ar "in3";"D3"
  \ar "D1";"m1"
  \ar "D1";"m2"
  \ar "D2";"m2"
  \ar "D2";"m3"
  \ar "D3";"m3"
  \ar "D3";"m1"
  \ar "m1";"out1"
  \ar "m2";"out2"
  \ar "m3";"out3"
\endxy}
\Ea
+
\Ba{c}
\resizebox{26mm}{!}
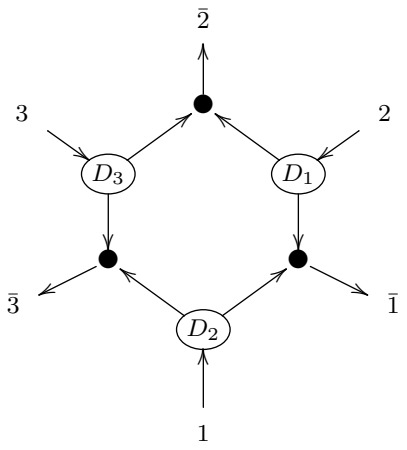
{%
\xy
  (0,-12)*+[o][F-]{\scriptstyle D_2}="D1";
  (-11,6)*+[o][F-]{\scriptstyle D_3}="D2";
  (11,6)*+[o][F-]{\scriptstyle D_1}="D3";
  (-11,-4)*{\bbu}="m2";
  (0,14)*{\bbu}="m3";
  (11,-4)*{\bbu}="m1";
  (0,-21)*{}="in1";
  (-18,11)*{}="in2";
  (18,11)*{}="in3";
  (-19,-8)*{}="out2";
  (0,21)*{}="out3";
  (19,-8)*{}="out1";
  (0,-24)*{\scriptstyle 1};
  (-21,13)*{\scriptstyle 3};
  (21,13)*{\scriptstyle 2};
  (-22,-9)*{\scriptstyle \bar3};
  (0,24)*{\scriptstyle \bar2};
  (22,-9)*{\scriptstyle \bar1};
  \ar "in1";"D1"
  \ar "in2";"D2"
  \ar "in3";"D3"
  \ar "D1";"m1"
  \ar "D1";"m2"
  \ar "D2";"m2"
  \ar "D2";"m3"
  \ar "D3";"m3"
  \ar "D3";"m1"
  \ar "m1";"out1"
  \ar "m2";"out2"
  \ar "m3";"out3"
\endxy}
\Ea
$$

\subsubsection{\bf Proposition} {\it Let $D_1,\ldots,D_p$ be homogeneous double derivations of a graded associative algebra $A$. The linear map 
$$
\cM_p(D_1\cdots D_p): A^{\ot p} \lon A^{\ot p}
$$
is a $p$-bracket, i.e.
$$
\cM_p(D_1\cdots D_p)
\in \Br_p(A).
$$
}

\sip

This is the graded version of  Van den Bergh's construction
\cite[Proposition~4.1.1]{VdB}.

\sip

We have, for the double derivation $E_A$ defined in (\ref{2: E definition}),
$$
 \cM_3(E_A,E_A,E_A)=3M_3(E_A,E_A,E_A)=3\{\!\{-,-,-\}\!\}_{E_A}.
$$
Hence  {\it a degree zero double bracket $\{\!\{-,-\}\!\}\in \Br_2(A)$ defines a double quasi-Poisson structure on a graded associative algebra $A$ if and only if the equation
\Beq\label{4: quasi-P eqn in terms of cM_3}
\frac{1}{2}\Bigl[\{\!\{-,-\}\!\}, \{\!\{-,-\}\!\}\Bigr]_\cyc= \frac{\tau}{12} \cM_3(E_A,E_A,E_A)
\Eeq
holds true}.
This form of equation \eqref{4: quasi-double P eq} defining a double quasi-Poisson structure 
is the starting point of our inductive construction of the associated polyderivational $\DLie_\infty$ algebra in the next sections.

\bip


{\Large
\section{\bf Formulation of the Main Theorem}
}

\mip

\subsection{A graded ``ghost'' extension of $A$}\label{5: subsec on def of hA}
Let $\K\langle\eta\rangle$ stand for the free associative algebra generated by one formal symbol $\eta$ of cohomological degree $1$:
$$
\K\langle\eta\rangle
=\K\cdot 1\oplus\K\eta
\oplus\mathbb K\eta^2\oplus\mathbb K\eta^3\oplus\cdots.
$$
The grading is determined by $|\eta^n|=n$.
Although \(\eta\) has odd degree, we do not impose $\eta^2=0$: the algebra  $\K\langle\eta\rangle$  is associative, not graded-commutative.

\sip

Let $\bigl(A,\{\!\{-,-\}\!\}\bigr)$ be a double quasi-Poisson algebra concentrated (for simplicity of signs) in cohomological degree zero, and let
$$
\hA=A*\K\langle \eta\rangle,
$$
be the free product of $A$ and $\K\langle \eta\rangle$. Its elements are finite linear combinations of expressions
$$
{a_0\eta a_1\eta\cdots\eta a_n,\ \ \ \  a_i\in A,\quad n\geq0.}
$$
Multiplication is simply concatenation, using multiplication in \(A\) whenever two letters  from $A$ become adjacent.

\sip

Let us  equip the tensor powers ${\ot ^n}\hA$ with the outer $\hA$-bimodule structure as in the case of $A$. The double bracket $\{\!\{-,-\}\!\}$ on $A$ is extended to a double bracket $\beta_2$ on $\hA$,
$$
\be_2:  \hA\ot \hA \lon \hA\ot \hA,
$$
by setting
\Beq\label{5: be_2}
\be_2(a,b):=\{\!\{a,b\}\!\}, \ \ \ \beta_2(a,\eta)=\beta_2(\eta,a)=\beta_2(\eta,\eta)=0, \ \ \ \forall\ a,b\in A.
\Eeq
We extend the double derivation $\EA$ on $A$  (see (\ref{2: E definition})) to a double derivation on $\hA$ in two ways, as $E$ and $\hE$:
$$
E(a):=\EA(a), \ \ E(\eta):=0, \ \ \  
\hE(a):=E_A(a), \ \ \hE(\eta):=\eta\ot 1-1\ot \eta, \ \ \ \forall a\in A.  
$$
It is easy to check that $\be_2$ is a double bracket on $\hA$, and $E$ and $\hE$ are both double derivations indeed.

\sip

Consider a  degree +1 derivation $d$ on $\hA$ defined on generators by
$$
 da=\eta a-a\eta,\ \ \  d\eta=\eta^2, \ \ \ \ \forall \ a\in A,
$$
and extended to the whole of $\hA$ by the standard (graded) Leibniz rule. This operation is a differential, $d^2=0$,  as one has
\Beqrn
d^2(a) &=& d(\eta a-a\eta)\\
      &=&\eta^2a - \eta(\eta a-a\eta) -(\eta a-a\eta)\eta - a\eta^2\\
      &=&0.
\Eeqrn
Also, $d^2(\eta)=d(\eta^2)=\eta^3-\eta^3=0$.  The differential $d$ induces the Hom-complex differential on morphisms
$f:\ot^n \hA \rar \ot^n\hA$, which we denote by $d_{\Hom}$:
$$
d_{\Hom}f:= d\circ f - (-1)^{|f|} f\circ d.
$$
Here the occurrences of $d$ on the right-hand side are the differentials
on the source and target tensor powers, whereas $d_{\Hom}$ acts on the
operator $f$.

\subsubsection{\bf Lemma}
{\it The double derivation
$\SD: \hA \to \hA\otimes \hA$ of degree $-1$ uniquely determined by
\Beq\label{3: D on hA}
 \SD(a)=0  \ \  \text{and}\ \  \SD(\eta)=1\otimes1 \ \ \forall a\in A
\Eeq
 satisfies
\Beq\label{3: dD}
d_{\Hom}\SD=-\hE
\Eeq
}
\begin{proof} One has for any $a\in A$
\Beqrn
(d_{\Hom}\SD)(a) &=& d\circ \SD(a) + \SD\circ d(a)\\
&=& \SD(\eta a-a\eta ) \\
&=&  (1\ot 1)\ a-a(1\ot 1)\\
&=&1\ot a - a\ot 1=-E(a)=-\hE(a).
\Eeqrn
Similarly,
\Beqrn
(d_{\Hom}\SD)(\eta)&=& d\circ \SD(\eta) + \SD\circ d(\eta)\\
&=& d(1\ot 1) + \SD(\eta^2)\\
&=& \SD(\eta)\eta - \eta(\SD(\eta))\\
&=& (1\ot 1)\eta - \eta (1\ot 1)=-\hE(\eta).
\Eeqrn
\end{proof}

The above Lemma implies
$$
d_{\Hom}\hE=0.
$$
On the other hand, we have
\Beq\label{5: dE}
 (d_{\Hom}E)(\eta)=0,\ \ \ \
 (d_{\Hom}E)(a)=\eta\ot a+a\ot\eta-a\eta\ot 1 - 1\ot\eta a \ \ \ \ \forall a\in A,
\Eeq
i.e.\  in general $d_{\Hom}E\neq 0$.

\subsubsection{\bf Lemma}\label{5:  Lemma dbe_2=0}  $d_{\Hom}\be_2=0$

\begin{proof}Since  $d_{\Hom}\beta_2$ is a double bracket, it is enough to check its vanishing on pairs from the generating family $A\cup\{\eta\}$.

\sip

For $a,b\in A$, write $\beta_2(a,b)=\sum u\otimes v$. Using $da=\eta a-a\eta$, $\beta_2(\eta,-)=\beta_2(-,\eta)=0$ and the Leibniz rule, we obtain  
$$
\begin{aligned}
\beta_2(da,b)
 &=\sum\bigl(u\otimes\eta v-u\eta\otimes v\bigr),\\
\beta_2(a,db)
 &=\sum\bigl(\eta u\otimes v-u\otimes v\eta\bigr).
\end{aligned}
$$
Consequently,
$$
\beta_2(da,b)+\beta_2(a,db)
=\sum\bigl(du\otimes v+u\otimes dv\bigr)
=d_{\widehat A^{\otimes2}}\beta_2(a,b),
$$
so $(d_{\Hom}\beta_2)(a,b)=0$.
\sip

On a generator pair containing \(\eta\), every term vanishes because \(d\eta=\eta^2\) and brackets with $\eta$ and hence with $\eta^2$ are all zero. Thus $d_{\Hom}\beta_2=0$ on all of $\widehat A^{\otimes2}$. 
\end{proof}

\mip

Let $B_k$ be the signed Bernoulli numbers, defined by
$$
 \frac{z}{e^z-1}=\sum_{k\ge0}B_k\frac{z^k}{k!},
 \qquad B_2=\frac16,\quad B_4=-\frac1{30},\quad
 B_6=\frac1{42},\quad B_8=-\frac1{30}.
$$

\subsection{Main Theorem}\label{5: Main Theorem} {\it Let $A$ be a unital double quasi-Poisson algebra concentrated in degree zero,
that is, a unital associative algebra equipped with a double bracket 
$\{\!\{-,-\}\!\}$ satisfying the equation 
$$
\Bigl[\{\!\{-,-\}\!\}, \{\!\{-,-\}\!\}\Bigr]_\cyc= \frac{\tau}{3!} \cM_3(E_A,E_A,E_A), \ \ \ \tau\in \K.
$$
 The associated dg algebra $(\hA, d)$ 
comes equipped with a polyderivational $\DLie_\infty$-algebra structure $\{\be_2, \be_{2n+1}\}_{n\geq 1}$ such that the double bracket $\be_2$ is given by (\ref{5: be_2}), $\be_{2n}=0$ for $n\geq 2$, and the higher  brackets $\be_{2n+1}\in \Br_{2n+1}(\hA)$ of odd arity are given explicitly by
\Beq\label{5: Main Theorem eqn}
\displaystyle
 \beta_{2n+1}
 =\frac{\tau^n|B_{2n}|}{(2n)!}
    \sum_{k=0}^{n-1}\binom{2n-1}{k}
       \cM_{2n+1}\bigl(\SD^{2n-1-k},E,\SD^{k},E\bigr),\ \ \ \ n\ge1.
\Eeq
}

\sip 

In particular, we have
\begin{align}
 \beta_3={}&\frac{\tau}{12}\cM_3(\SD,E,E), \label{5: beta_3}\\
 \beta_5={}&\frac{\tau^2}{720}
       \bigl(\cM_5(\SD,\SD,\SD,E,E)+3\cM_5(\SD,\SD,E,\SD,E)\bigr),\nonumber\\
 \beta_7={}&\frac{\tau^3}{30240}
       \bigl(\cM_7(\SD^{5},E,E)+5\cM_7(\SD^{4},E,\SD,E)
                       +10\cM_7(\SD^{3},E,\SD^{2},E)\bigr).\nonumber
\end{align}
Here the symbol
$
\cM_{l+k+2}(\SD^{l},E,\SD^{k},E)
$ stands for
$$
\cM_{l+k+2}\bigl(\underbrace{\SD, \ldots, \SD}_{l\ \text{times}},E,\underbrace{\SD, \ldots, \SD}_{k\ \text{times}},E\bigr),
$$
and the double derivations $E$ and $D$ are given by 
$$
E(a)=\EA(a), \ \ E(\eta)=0, \ \  \ D(a)=0, \ \ \ D(\eta)=1\ot 1\ \ \ \ \forall a\in A.
$$

\sip

 Let $\hbar$ be a formal parameter of degree zero. The Lie bracket $[\ ,\ ]_\cyc$ on $\Br(\widehat A)$ extends $\K[[\hbar]]$-bilinearly to $\Br(\widehat A)[[\hbar]]$.

\subsection{Corollary}\label{5: Corollary about beta_hbar}
{\it Let $(A,\{\!\{-,-\}\!\})$ be as in the Main Theorem. The
formal series
\[
 \beta_\hbar=\hbar\beta_2+
       \sum_{n=1}^{\infty}\hbar^{2n}\beta_{2n+1}
\]
is a Maurer--Cartan element:
\[
 d_{\Hom}\beta_\hbar+
 \frac12[\beta_\hbar,\beta_\hbar]_{\cyc}=0
\]
in the dg Lie algebra
$(\Br(\widehat A)[[\hbar]],d_\Hom, [\ ,\ ]_{\cyc})$. Here the higher
operations are those of \eqref{5: Main Theorem eqn}.}

\mip

This straightforward reformulation of the main theorem is useful in some applications which we discuss below.

\subsection{Remark}
 The above theorem says that for any double quasi-Poisson algebra
$A$ there is a natural morphism of dg properads
\[
 F:\DLie_\infty\longrightarrow\cE nd_{\widehat A}
\]
given on the generating corollas $C_{n,n}$ (see
(\ref{2: Dlie(2,2), (3,s) corollas})) by
\[
 F(C_{2,2})=\beta_2,\qquad
 F(C_{2n,2n})=0\ (n\geq2),\qquad
 F(C_{2n+1,2n+1})=\beta_{2n+1}\ (n\geq1).
\]
Moreover, all operations $F(C_{n,n})$ on $\widehat A$ are cyclically
(skew-)invariant {\it brackets}, that is, derivations of $\hA$ in the last input slot with respect to the outer $\hA$-bimodule structure on the tensor powers $\ot^n \hA$.

\subsection{The initial step of the inductive proof}\label{5: subsec on initial step be_3} Let us check by an explicit calculation that the map $\beta_3$ given by \eqref{5: beta_3} does satisfy the equation
\Beqrn
d_{\Hom}\beta_3 &=& -\frac{1}{2}[\be_2,\be_2]_\cyc\\
          &=& -\frac{\tau}{12} \cM_3(E,E,E).
\Eeqrn
This claim follows from the following

\subsubsection{\bf Lemma}\label{5: Lemma on d of cM_3}
$
(d_{\Hom}\cM_3)(\SD,E,E)=-\cM_3(E,E,E).
$

\begin{proof} Recall that $d_{\Hom}E$ does not vanish in general (see \eqref{5: dE}). Hence we have, using \eqref{3: dD},
$$
(d_{\Hom}\cM_3)(\SD,E,E)= -\cM_3(\hE, E,E) -  \cM_3(\SD,d_{\Hom}E,E) -\cM_3(\SD,E,d_{\Hom}E)
$$
On generator tuples in $(A\cup\{\eta\})^3$, the $3$-bracket $\cM_3(E,E,E)$ can be nonzero only when all three entries lie in $A$:
$$
\cM_3(E,E,E)(x,y,z)=0\ \ \ \ \text{on generator tuples containing }\eta,
$$
and 
$$
\cM_3(E,E,E)(a,b,c)=3\{\!\{a,b,c\}\!\}_{E_A}\qquad(a,b,c\in A).
$$
On the other hand
$$
\begin{aligned}
(d_{\Hom}\cM_3)(\SD,E,E)(a,b,c)
&=-\cM_3(\hE,E,E)(a,b,c)\\
&=-\cM_3(E,E,E)(a,b,c),\ \ \ \ a,b,c\in A.
\end{aligned}
$$

Thus the Lemma is proven once we show that
$$
(d_{\Hom}\cM_3)(\SD,E,E)(x,y,z)=0  \ \ \ \text{on generator tuples containing }\eta.
$$
As $E(\eta)=(d_{\Hom}E)(\eta)=0$, the only non-trivial case to check is the following one, for any $a,b\in A$,
$$
(d_{\Hom}\cM_3)(\SD,E,E)(\eta,a,b)=\hspace{90mm}
$$
$$
\hspace{20mm}-\left(\cM_3(\hE, E,E) +  \cM_3(\SD,d_{\Hom}E,E) +\cM_3(\SD,E,d_{\Hom}E)\right)(\eta,a,b).
$$
We have (by straightforward calculations)
$$
\begin{aligned}
-\cM_3(\hE, E,E)(\eta,a,b)
={}&
 b\eta\ot1\ot a
 -\eta\ot1\ot ab
 -b\eta\ot a\ot1
 +\eta\ot a\ot b
\\
&\quad
 -b\ot\eta\ot a
 +1\ot\eta\ot ab
 +b\ot\eta a\ot1
 -1\ot\eta a\ot b.
\end{aligned}
$$
$$
\begin{aligned}
-\cM_3(D, d_{\Hom}E,E)(\eta,a,b)
={}&
 b\ot a\ot\eta
 -1\ot a\ot\eta b
 +b\ot\eta\ot a
 -1\ot\eta\ot ab
\\
&\quad
 -b\ot1\ot a\eta
 +1\ot1\ot a\eta b
 -b\ot\eta a\ot1
 +1\ot\eta a\ot b.
\end{aligned}
$$
$$
\begin{aligned}
-\cM_3(D,E,d_{\Hom}E)(\eta,a,b)
={}&
 \eta\ot1\ot ab
 +b\ot1\ot a\eta
 -b\eta\ot1\ot a
 -1\ot1\ot a\eta b
\\
&\quad
 -\eta\ot a\ot b
 -b\ot a\ot\eta
 +b\eta\ot a\ot1
 +1\ot a\ot\eta b.
\end{aligned}
$$
The sum of the above three terms vanishes indeed. The Lemma follows.
\end{proof}

\subsubsection{\bf Remark}
Already this initial step $n=1$ tells us that a {\it direct}\, approach to proving the Main Theorem is unlikely to work well. The massive cancellations above look rather mysterious, and we have to find a more effective way --- a ``simplifying trick" --- to achieve the desired result. 
\sip

Since we want to have universal formulae, valid for any double  quasi-Poisson algebra, the higher operations $\be_{2n+1}$ are expected to be built from double derivations which make sense in any $\hA$, such as $E$, $\hE$ and $D$ defined above. 

\sip

The first term $\be_3$ in the above infinite series was computed {\it directly}\, via "trial-and-error computations" by testing various candidates (not that many for degree reasons). The resulting explicit formula for $\be_3$ does {\it not}\, involve the universal derivation $\hE$. In the next two sections we study in detail  special higher brackets built from $E$ and $D$ solely, and prove two statements which explain the mysterious massive cancellations in the above direct proof of Lemma {\ref{5: Lemma on d of cM_3}},  and which simplify our arguments proving the Main Theorem a lot.

\bip

{\Large
\section{\bf Dg Lie algebra of special brackets}
}

\mip

\subsection{The first key observation used in the proof of the Main Theorem}  For any $p\geq 3$, call a $p$-bracket on $\hA$ {\it special}\, if it is  generated (as in \S {\ref{4: subsec on double der}}) by double derivations $D$ and $E$ only. Thus a special $p$-bracket has the form 
\Beq\label{5: special p brace}
\cM_p(D_1,D_2,\ldots, D_p) \ \ \text{with}\ \  D_i\in\{D,E\} \ \ \ \forall i\in [p].
\Eeq
Define a new differential $\delta$ acting formally on the generating double derivations $D$ and $E$ by
$$
 \delta\SD=-E,\ \ \ \delta E=0,
$$
{and write $d_{\Hom}$ for the differential induced on operators by $d$ on $\widehat A$.}

\subsubsection{\bf Proposition}\label{6: Prop on d versis delta} {\it For any special $p$-bracket
$\cM_p(D_1,D_2,\ldots, D_p)$ as in \eqref{5: special p brace}, one has the equality of $p$-brackets on $\hA$,
$$
(d_{\Hom}\cM_p)(D_1,D_2,\ldots, D_p)=\sum_{i=1}^p(-1)^{\sum_{k=1}^{i-1}|D_k|}\cM_p(D_1,\ldots,
D_{i-1},\delta D_i,D_{i+1}\ldots, D_p).
$$
}

\begin{proof} We have to show that the sum
\Beq\label{5: Delta cM_p}
Y:=
\sum_{i=1}^p(-1)^{\sum_{k=1}^{i-1}|D_k|}\cM_p(D_1,\ldots,
D_{i-1},\Delta D_i,D_{i+1}\ldots, D_p), 
\Eeq
where 
$$
\Delta D_i:=(d_{\Hom}-\delta) D_i,
$$
vanishes identically. We have
$$
\Delta D= E-\hE, \ \ \ \Delta E= d_{\Hom}E.
$$
so that
$$
\Delta D(a)=0,\ \ \  \Delta D(\eta)=1\ot\eta- \eta\ot1
$$
and
$$
\Delta E(a)=\eta\ot a+a\ot\eta-a\eta\ot1-1\ot\eta a, \ \ \  \Delta E(\eta)=0.
$$

\sip

{\sc Claim}: {\it  If we write (abusing notation) for any $D_i\in \{D,E\}$ with fixed index $i$,
$$
D_i(x_i)= \sum X'_i\ot X_i'',\ \ \ \forall  x_i\in \hA.
$$
then $\Delta D_i$ acts on $x_i$ as follows 
$$
\Delta D_i (x_i)= \sum \Bigl(X_i'\ot \eta X_i'' - X_i'\eta\ot  X_i''\Bigr)\ \ \forall x_i\in A\sqcup \{\eta\}.
$$
}

\sip
Indeed, computing the r.h.s. for $D_i=D$ applied to $\eta$ gives 
$$
1\ot  (\eta\cdot 1) - (1\cdot \eta)\ot 1,
$$
while for $D_i=E$ applied to $a\in A$:
$$
a\ot \eta - a\eta\ot 1 -  1\ot \eta a +  \eta\ot a.
$$
This is in full agreement with the above calculations for $\Delta D$ and $\Delta E$ (in the non-trivial cases). The Claim is proven.

\sip

Thus the sum (\ref{5: Delta cM_p}) takes the form
$$
Y(x_1,\ldots, x_p) =\hfill
$$
\Beqrn
&=& \sum_{i=1}^p(-1)^{Koszul}\cM_p(D_1(x_1),...,
D_{i-1}(x_{i-1}),\Bigl(X_i'\ot \eta X_i'' - X_i'\eta\ot  X_i''\Bigr),..., D_p(x_p))\\
&=&\sum_{i=1}^p(-1)^{Koszul}\cyc_p\Bigl(X'_pX''_1\ot X'_1X_2''\ot ... \ot  X_{i-1}'\eta X_i''\ot X'_{i}\ot X''_{i+1} ... \ot X_{p-1}'X_p''\Bigr)\\
&&-\sum_{i=1}^p(-1)^{Koszul}\cyc_p\Bigl(X'_pX''_1\ot X'_1X_2''\ot ... \ot  X_{i}'\eta X_{i+1}''\ot ... \ot X_{p-1}'X_p''\Bigr)
\Eeqrn
We see that every summand $\ldots \ot  X_{i-1}'\eta X_i''\ot\ldots$ occurs twice with opposite signs. Hence the sum  (\ref{5: Delta cM_p}) vanishes identically. The Proposition is proven.
\end{proof}

Using the above proposition we obtain the main equality behind Lemma {\ref{5: Lemma on d of cM_3}}  immediately,
$$
(d_{\Hom}\cM_3)(\SD,E,E)=\cM_3(\delta\SD,E,E)=-\cM_3(E,E,E),
$$
i.e.\ the cancellations observed in the direct calculations are no more mysterious. The moral is that though $d_{\Hom}E\neq 0$, {\it in computing  $d_{\Hom}$ applied to any special $p$-bracket  one can  assume that $d_{\Hom}E=0$ and $d_{\Hom}D=-E$}!

\subsection{The second key observation: Lie algebra  of special brackets}
For $p\geq3$, define the space of {\it special $p$-brackets}\, on $\hA$,
$$
 \SBr_p(\hA)
 :=\text{span}_{\K}
 \{\cM_p(X_1,\ldots,X_p):X_i\in\{D,E\}\} \subset \Br_p(\hA).
$$
and then a direct product
$$
 \SBr(\hA):= \prod_{p\geq 3} \SBr_p(\hA)[-p]\subset \Br(\hA).
$$
Our purpose in this subsection is to show that  the subspace $\SBr(\hA)$ is a Lie subalgebra of $(\Br(\hA), [\ ,\ ]_\cyc)$. The subspace  $\SBr_p(\hA)$
is bigraded,
$$
\SBr_p(\hA)=\bigoplus_{p=r+s} \SBr_{r,s}(\hA),
$$
where $\SBr_{r,s}(\hA)$ is spanned by special $(r+s)$-brackets $\cM_{r+s}(X_1,\ldots,X_{r+s})$ having precisely $r$ letters $D$ and $s$ letters $E$. The cohomological degree  of such a special bracket as an element of  $\SBr_p(\hA)$ is given by
$$
|\cM_{r+s}(X_1,\ldots,X_{r+s})|=-r,
$$
and, as an element of  $\SBr_p(\hA)[-p]$, it has the following degree 
$$
||\cM_{r+s}(X_1,\ldots,X_{r+s})||=-r+p=s.
$$

\subsubsection{\bf Proposition}\label{6: prop on Lie bracket in SBr} {\it The subspace $\SBr(\hA)$ is a Lie subalgebra of $(\Br(\hA), [\ ,\ ]_\cyc)$. More precisely,
$$
\bigl[\SBr_{r_1,s_1}, \SBr_{r_2,s_2}\bigr]_\cyc \subset \SBr_{r_1+r_2,s_1+s_2-1}
$$
}

\begin{proof}   Let $\bfX=X_1\cdots X_p$ and $\bfY=Y_1\cdots Y_q$ with $X_i, Y_j\in \{D,E\}$, and write $M_p(\bfX)=\text{mult}^{\ot p}\circ \tau'_p\circ (X_1\ot\cdots\ot X_p)$ so that $\cM_p(\bfX)=\cyc^\hA_p(M_p(\bfX))$. Notice that $|\cM_p(\bfX)|=\sum_{i=1}^p |X_i|$.

\sip

By \eqref{2: Lie_cyc bracket on A}, put $f=\cM_p(\bfX)$,
$g=\cM_q(\bfY)$, and $N=p+q-1$. Then
$$
 [f,g]_\cyc=(-1)^{(p-1)|\bfY|}\cyc_{p+q-1}^{\hA}
 \Bigl(\Comp^{\hA}_{p,q}(f,g)
 -(-1)^{|\bfX||\bfY|+(p-1)(q-1)}\Comp^{\hA}_{q,p}(g,f)\Bigr).
$$
Expanding the two cyclic sums gives rooted strings ending at
$X_i$ and $Y_j$, with coefficients
$$
\begin{aligned}
 &(-1)^{i(p-1)+|X_1\cdots X_i|\,|X_{i+1}\cdots X_p|},\\
 &(-1)^{j(q-1)+|Y_1\cdots Y_j|\,|Y_{j+1}\cdots Y_q|},
\end{aligned}
$$
respectively. We first consider a pictorial incarnation of the forward rooted map
$$
 \Comp^{\hA}_{p,q}
 \bigl(M_p(X_{i+1}\cdots X_pX_1\cdots X_i),
       M_q(Y_{j+1}\cdots Y_qY_1\cdots Y_j)\bigr).
$$
The drawings show the $p=q=3$ case; the case of larger arities  does not change anything conceptually making only the corresponding strings of vertices much longer.
If we represent the special brackets pictorially as in \eqref{4: graph for cM_3(DDD)}, then a rooted composition
$$
\mathrm{Comp}^\hA_{p,q}\bigl( M_p(X_{i+1},\ldots,X_i),\, M_q(Y_{j+1},\ldots,Y_j)\bigr)
$$
is given by gluing the first outgoing leg of the graph corresponding to $M_q(Y_{j+1},\ldots,Y_j)$ (which carries the product $Y'_jY''_{j+1}$) to the last incoming leg of the graph corresponding to $M_p(X_{i+1},\ldots,X_i)$ (which enters the vertex $X_i$). 
This composition is given by the following graph:
$$
\mathrm{Comp}^\hA_{p,q}\bigl( M_p(X_{i+1}...X_i),\, M_q(Y_{j+1}...Y_j)\bigr) \underbrace{=}_{\text{in the case}\ p=q=3 \atop \text{for visual simplicity}}
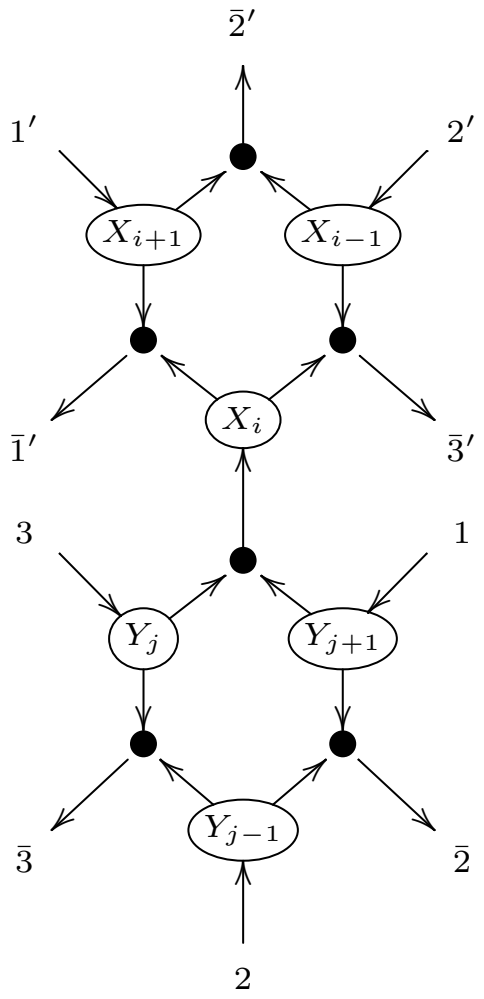
\Ba{c}
\resizebox{31mm}{!}{\fontsize{7.5pt}{6.6pt}\selectfont
\xy
  \POS ( -7.6, 29.2)*+[o][F-]{X_{i+1}}="Xp"
  \POS (  7.6, 29.2)*+[o][F-]{X_{i-1}}="Xm"
  \POS (    0, 15.1)*+[o][F-]{X_i}="X"
  \POS ( -7.6, -1.6)*+[o][F-]{Y_j}="Yl"
  \POS (  7.6, -1.6)*+[o][F-]{Y_{j+1}}="Yr"
  \POS (    0,-16.2)*+[o][F-]{Y_{j-1}}="Yb"
  \POS (    0, 35.1)*{\bbu}="Xt"
  \POS ( -7.6, 21.1)*{\bbu}="Xl"
  \POS (  7.6, 21.1)*{\bbu}="Xr"
  \POS (    0,  4.3)*{\bbu}="Yt"
  \POS ( -7.6, -9.7)*{\bbu}="Bl"
  \POS (  7.6, -9.7)*{\bbu}="Br"
  \POS (    0, 42.1)*{}="t2"
  \POS (-14.0, 35.6)*{}="t3"
  \POS ( 14.0, 35.6)*{}="tr2"
  \POS (-14.6, 15.1)*{}="x3"
  \POS ( 14.6, 15.1)*{}="x1"
  \POS (-14.0,  4.9)*{}="y3"
  \POS ( 14.0,  4.9)*{}="y2"
  \POS (-14.6,-16.2)*{}="b3"
  \POS ( 14.6,-16.2)*{}="b1"
  \POS (    0,-24.8)*{}="b0"
  \ar@{<-} "Xp";"Xt";
  \ar@{<-} "Xm";"Xt";
  \ar@{<-} "Xp";"Xl";
  \ar@{<-} "Xm";"Xr";
  \ar@{<-} "X";"Xl";
  \ar@{<-} "X";"Xr";
  \ar@{<-} "Yl";"Yt";
  \ar@{<-} "Yr";"Yt";
  \ar@{<-} "Yl";"Bl";
  \ar@{<-} "Yr";"Br";
  \ar@{<-} "Yb";"Bl";
  \ar@{<-} "Yb";"Br";
  \ar@{<-} "Yt";"X";
  \ar@{<-} "Xt";"t2";
  \ar@{<-} "t3";"Xp";
  \ar@{<-} "tr2";"Xm";
  \ar@{<-} "Xl";"x3";
  \ar@{<-} "Xr";"x1";
  \ar@{<-} "y3";"Yl";
  \ar@{<-} "y2";"Yr";
  \ar@{<-} "Bl";"b3";
  \ar@{<-} "Br";"b1";
  \ar@{<-} "b0";"Yb";
  \POS (    0, 45.4)*{\bar 2'}
  \POS (-16.7, 37.3)*{1'}
  \POS ( 16.7, 37.3)*{2'}
  \POS (-16.7, 13.0)*{\bar 1'}
  \POS ( 16.7, 13.0)*{\bar 3'}
  \POS (-16.7,  6.5)*{3}
  \POS ( 16.7,  6.5)*{1}
  \POS (-16.7,-18.4)*{\bar 3}
  \POS ( 16.7,-18.4)*{\bar 2}
  \POS (    0,-27.5)*{2}
\endxy}
\Ea
$$
Applying the Leibniz rule relation \eqref{4: D graph com with ass graphs} for $X_i(Y'_jY''_{j+1})$, we rewrite the above composition as the sum of two terms:
\Beq\label{6: first step in X Y comp}
\resizebox{31mm}{!}{\fontsize{7.5pt}{6.6pt}\selectfont
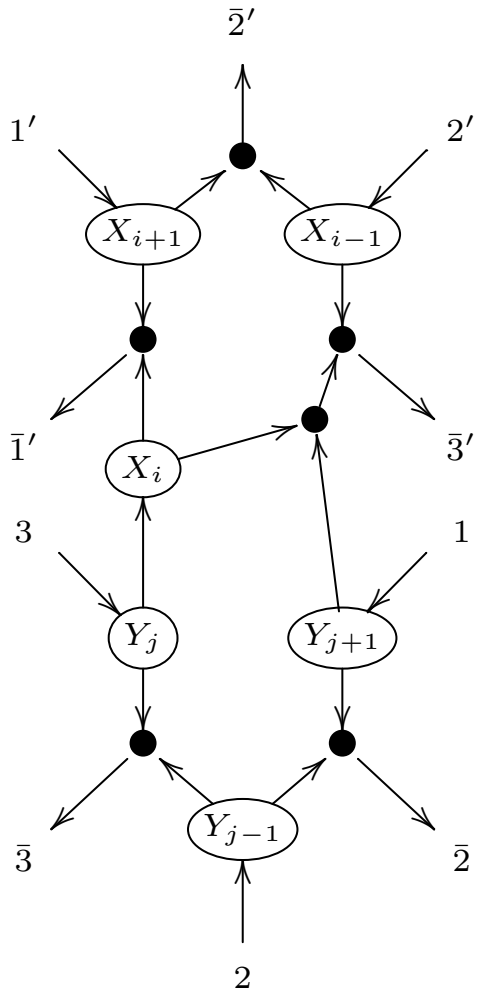
\xy
  \POS ( -7.6, 29.2)*+[o][F-]{X_{i+1}}="Xp"
  \POS (  7.6, 29.2)*+[o][F-]{X_{i-1}}="Xm"
  \POS ( -7.6, 11.3)*+[o][F-]{X_i}="X"
  \POS ( -7.6, -1.6)*+[o][F-]{Y_j}="Yl"
  \POS (  7.6, -1.6)*+[o][F-]{Y_{j+1}}="Yr"
  \POS (    0,-16.2)*+[o][F-]{Y_{j-1}}="Yb"
  \POS (    0, 35.1)*{\bbu}="Xt"
  \POS ( -7.6, 21.1)*{\bbu}="Xl"
  \POS (  7.6, 21.1)*{\bbu}="Xr"
  \POS (  5.5, 15.0)*{\bbu}="M"
  \POS ( -7.6, -9.7)*{\bbu}="Bl"
  \POS (  7.6, -9.7)*{\bbu}="Br"
  \POS (    0, 42.1)*{}="t2"
  \POS (-14.0, 35.6)*{}="t3"
  \POS ( 14.0, 35.6)*{}="tr2"
  \POS (-14.6, 15.1)*{}="x3"
  \POS ( 14.6, 15.1)*{}="x1"
  \POS (-14.0,  4.9)*{}="y3"
  \POS ( 14.0,  4.9)*{}="y2"
  \POS (-14.6,-16.2)*{}="b3"
  \POS ( 14.6,-16.2)*{}="b1"
  \POS (    0,-24.8)*{}="b0"
  \ar@{<-} "Xp";"Xt";
  \ar@{<-} "Xm";"Xt";
  \ar@{<-} "Xp";"Xl";
  \ar@{<-} "Xm";"Xr";
  \ar@{<-} "X";"Xl";
  \ar@{<-} "X";"M";
  \ar@{<-} "M";"Xr";
  \ar@{<-} "Yl";"X";
  \ar@{<-} "Yr";"M";
  \ar@{<-} "Yl";"Bl";
  \ar@{<-} "Yr";"Br";
  \ar@{<-} "Yb";"Bl";
  \ar@{<-} "Yb";"Br";
  \ar@{<-} "Xt";"t2";
  \ar@{<-} "t3";"Xp";
  \ar@{<-} "tr2";"Xm";
  \ar@{<-} "Xl";"x3";
  \ar@{<-} "Xr";"x1";
  \ar@{<-} "y3";"Yl";
  \ar@{<-} "y2";"Yr";
  \ar@{<-} "Bl";"b3";
  \ar@{<-} "Br";"b1";
  \ar@{<-} "b0";"Yb";
  \POS (    0, 45.4)*{\bar 2'}
  \POS (-16.7, 37.3)*{1'}
  \POS ( 16.7, 37.3)*{2'}
  \POS (-16.7, 13.0)*{\bar 1'}
  \POS ( 16.7, 13.0)*{\bar 3'}
  \POS (-16.7,  6.5)*{3}
  \POS ( 16.7,  6.5)*{1}
  \POS (-16.7,-18.4)*{\bar 3}
  \POS ( 16.7,-18.4)*{\bar 2}
  \POS (    0,-27.5)*{2}
\endxy}
\qquad \raisebox{8mm}{$+$} \qquad
\resizebox{31mm}{!}
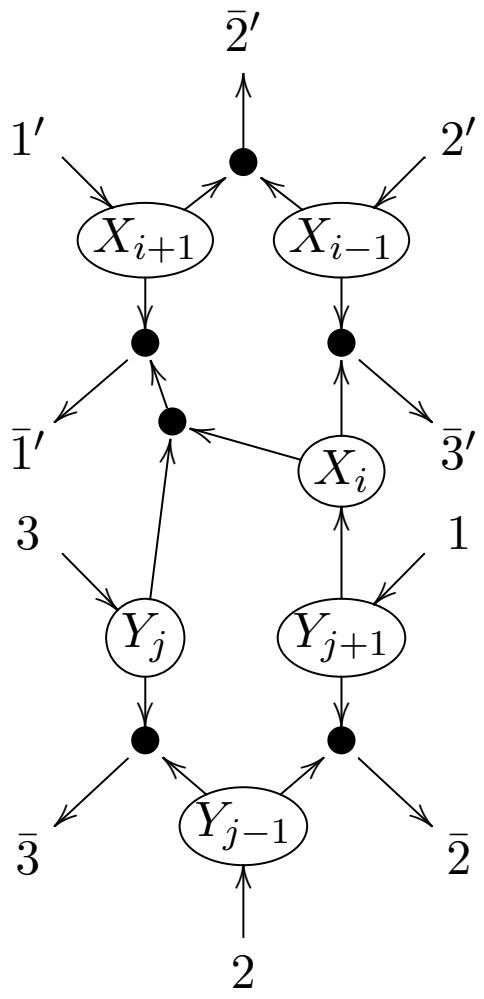
{\xy
  \POS ( -7.6, 29.2)*+[o][F-]{X_{i+1}}="Xp"
  \POS (  7.6, 29.2)*+[o][F-]{X_{i-1}}="Xm"
  \POS (  7.6, 11.3)*+[o][F-]{X_i}="X"
  \POS ( -7.6, -1.6)*+[o][F-]{Y_j}="Yl"
  \POS (  7.6, -1.6)*+[o][F-]{Y_{j+1}}="Yr"
  \POS (    0,-16.2)*+[o][F-]{Y_{j-1}}="Yb"
  \POS (    0, 35.1)*{\bbu}="Xt"
  \POS ( -7.6, 21.1)*{\bbu}="Xl"
  \POS (  7.6, 21.1)*{\bbu}="Xr"
  \POS ( -5.5, 15.0)*{\bbu}="M"
  \POS ( -7.6, -9.7)*{\bbu}="Bl"
  \POS (  7.6, -9.7)*{\bbu}="Br"
  \POS (    0, 42.1)*{}="t2"
  \POS (-14.0, 35.6)*{}="t3"
  \POS ( 14.0, 35.6)*{}="tr2"
  \POS (-14.6, 15.1)*{}="x3"
  \POS ( 14.6, 15.1)*{}="x1"
  \POS (-14.0,  4.9)*{}="y3"
  \POS ( 14.0,  4.9)*{}="y2"
  \POS (-14.6,-16.2)*{}="b3"
  \POS ( 14.6,-16.2)*{}="b1"
  \POS (    0,-24.8)*{}="b0"
  \ar@{<-} "Xp";"Xt";
  \ar@{<-} "Xm";"Xt";
  \ar@{<-} "Xp";"Xl";
  \ar@{<-} "Xm";"Xr";
  \ar@{<-} "M";"Xl";
  \ar@{<-} "X";"M";
  \ar@{<-} "X";"Xr";
  \ar@{<-} "Yl";"M";
  \ar@{<-} "Yr";"X";
  \ar@{<-} "Yl";"Bl";
  \ar@{<-} "Yr";"Br";
  \ar@{<-} "Yb";"Bl";
  \ar@{<-} "Yb";"Br";
  \ar@{<-} "Xt";"t2";
  \ar@{<-} "t3";"Xp";
  \ar@{<-} "tr2";"Xm";
  \ar@{<-} "Xl";"x3";
  \ar@{<-} "Xr";"x1";
  \ar@{<-} "y3";"Yl";
  \ar@{<-} "y2";"Yr";
  \ar@{<-} "Bl";"b3";
  \ar@{<-} "Br";"b1";
  \ar@{<-} "b0";"Yb";
  \POS (    0, 45.4)*{\bar 2'}
  \POS (-16.7, 37.3)*{1'}
  \POS ( 16.7, 37.3)*{2'}
  \POS (-16.7, 13.0)*{\bar 1'}
  \POS ( 16.7, 13.0)*{\bar 3'}
  \POS (-16.7,  6.5)*{3}
  \POS ( 16.7,  6.5)*{1}
  \POS (-16.7,-18.4)*{\bar 3}
  \POS ( 16.7,-18.4)*{\bar 2}
  \POS (    0,-27.5)*{2}
\endxy}
\Eeq
In the first summand, $X_i$ differentiates the first output
$Y'_j$, so the inserted map is $(X_i\ot\id)Y_j$.
In the second, it differentiates the second output $Y''_{j+1}$,
so the inserted map is $(\id\ot X_i)Y_{j+1}$.
Thus every expanded term contains one partial composition of
two double derivations. Our next purpose is to strengthen this observation by showing that these compositions occur in certain pairs.
Using associativity and planar isotopy in
\eqref{6: first step in X Y comp}, the two branches take the forms
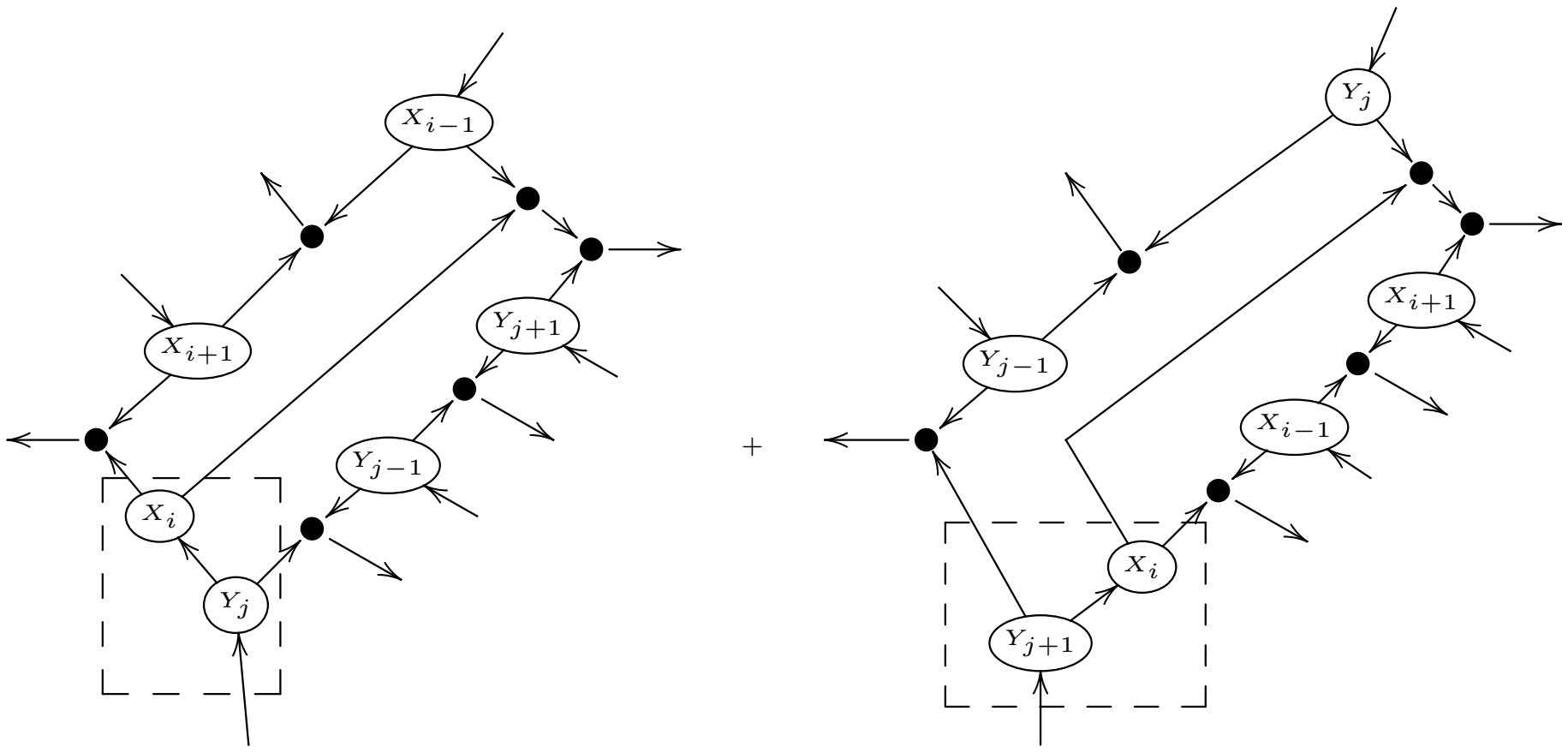
\Beq\label{6: second X to Y}
\Ba{c}
\resizebox{120mm}{!}{\fontsize{5.5pt}{6.6pt}\selectfont
\xy
  \POS (-17.5,12.0)*{}="LTL"
  \POS ( -3.5,12.0)*{}="LTR"
  \POS ( -3.5,-5.0)*{}="LBR"
  \POS (-17.5,-5.0)*{}="LBL"
  \ar@{--} "LTL";"LTR"
  \ar@{--} "LTR";"LBR"
  \ar@{--} "LBR";"LBL"
  \ar@{--} "LBL";"LTL"
  \POS (-10,22)*+[o][F-]{X_{i+1}}="LXip"
  \POS ( 9,40)*+[o][F-]{X_{i-1}}="LJim"
  \POS (-13, 9)*+[o][F-]{X_i}="LXi"
  \POS ( -7, 2)*+[o][F-]{Y_j}="LYi"
  \POS (  5,13)*+[o][F-]{Y_{j-1}}="LYim"
  \POS ( 16,24)*+[o][F-]{Y_{j+1}}="LYip"
  \POS (-18,15)*{\bbu}="LA"
  \POS ( -1,31)*{\bbu}="LB"
  \POS ( 16,34)*{\bbu}="LC"
  \POS ( 21,30)*{\bbu}="LD"
  \POS ( 11,19)*{\bbu}="LE"
  \POS ( -1, 8)*{\bbu}="LF"
  \ar@{<-} "LXip";"LA";
  \ar@{<-} "LXip";"LB";
  \ar@{<-} "LJim";"LB";
  \ar@{<-} "LJim";"LC";
  \ar@{<-} "LC";"LD";
  \ar@{<-} "LXi";"LA";
  \ar@{<-} "LXi";"LC";
  \ar@{<-} "LYi";"LXi";
  \ar@{<-} "LYi";"LF";
  \ar@{<-} "LYim";"LF";
  \ar@{<-} "LYim";"LE";
  \ar@{<-} "LYip";"LE";
  \ar@{<-} "LYip";"LD";
  \POS (-25,15)*{}="La"
  \POS (-16,28)*{}="Lb"
  \POS ( -5,36)*{}="Lc"
  \POS ( 14,47)*{}="Ld"
  \POS ( 28,30)*{}="Le"
  \POS ( 23,20)*{}="Lf"
  \POS ( 18,15)*{}="Lg"
  \POS ( 12, 9)*{}="Lh"
  \POS (  6, 4)*{}="Li"
  \POS ( -6,-9)*{}="Lj"
  \ar@{<-} "LA";"La";
  \ar@{<-} "Lb";"LXip";
  \ar@{<-} "LB";"Lc";
  \ar@{<-} "Ld";"LJim";
  \ar@{<-} "LD";"Le";
  \ar@{<-} "Lf";"LYip";
  \ar@{<-} "LE";"Lg";
  \ar@{<-} "Lh";"LYim";
  \ar@{<-} "LF";"Li";
  \ar@{<-} "Lj";"LYi";
\endxy
\qquad\raisebox{14mm}{$+$}\qquad
\xy
  \POS (-20.5,8.5)*{}="RTL"
  \POS (  0.0,8.5)*{}="RTR"
  \POS (  0.0,-6)*{}="RBR"
  \POS (-20.5,-6)*{}="RBL"
  \ar@{--} "RTL";"RTR"
  \ar@{--} "RTR";"RBR"
  \ar@{--} "RBR";"RBL"
  \ar@{--} "RBL";"RTL"
  \POS (-15,21)*+[o][F-]{Y_{j-1}}="RYim"
  \POS ( 12,42)*+[o][F-]{Y_j}="RYi"
  \POS ( 17,26)*+[o][F-]{X_{i+1}}="RXip"
  \POS (  7,16)*+[o][F-]{X_{i-1}}="RXim"
  \POS ( -5, 5)*+[o][F-]{X_i}="RXi"
  \POS (-13,-1)*+[o][F-]{Y_{j+1}}="RYip"
  \POS (-22,15)*{\bbu}="RA"
  \POS ( -6,29)*{\bbu}="RB"
  \POS ( 17,36)*{\bbu}="RC"
  \POS ( 21,32)*{\bbu}="RD"
  \POS ( 12,21)*{\bbu}="RE"
  \POS (  1,11)*{\bbu}="RF"
  \ar@{<-} "RYim";"RA";
  \ar@{<-} "RYim";"RB";
  \ar@{<-} "RYi";"RB";
  \ar@{<-} "RYi";"RC";
  \ar@{<-} "RC";"RD";
  \ar@{<-} "RXip";"RD";
  \ar@{<-} "RXip";"RE";
  \ar@{<-} "RXim";"RE";
  \ar@{<-} "RXim";"RF";
  \ar@{<-} "RXi";"RF";
  \ar@{<-} "RYip";"RA";
  \ar@{<-} "RYip";"RXi";
  \POS (-11,15)*{}="RK";
  \ar@{-} "RXi";"RK";
  \ar@{<-} "RK";"RC";
  \POS (-30,15)*{}="Ra";
  \POS (-21,27)*{}="Rb";
  \POS (-11,36)*{}="Rc";
  \POS ( 15,49)*{}="Rd";
  \POS ( 28,32)*{}="Re";
  \POS ( 24,22)*{}="Rf";
  \POS ( 19,17)*{}="Rg";
  \POS ( 13,12)*{}="Rh";
  \POS (  8, 7)*{}="Ri";
  \POS (-13,-9)*{}="Rj";
  \ar@{<-} "RA";"Ra";
  \ar@{<-} "Rb";"RYim";
  \ar@{<-} "RB";"Rc";
  \ar@{<-} "Rd";"RYi";
  \ar@{<-} "RD";"Re";
  \ar@{<-} "Rf";"RXip";
  \ar@{<-} "RE";"Rg";
  \ar@{<-} "Rh";"RXim";
  \ar@{<-} "RF";"Ri";
  \ar@{<-} "Rj";"RYip";
\endxy}
\Ea
\Eeq
The corresponding reverse rooted composition is
\[
 \Comp^{\hA}_{q,p}
 \bigl(M_q(Y_{j+1},\ldots,Y_j),
       M_p(X_i,X_{i+1},\ldots,X_{i-1})\bigr).
\]
Here the inner $X$-root has changed from
$X_{i+1}\cdots X_{i-1}X_i$ to
$X_iX_{i+1}\cdots X_{i-1}$.
Its two branches, drawn again for $p=q=3$, are
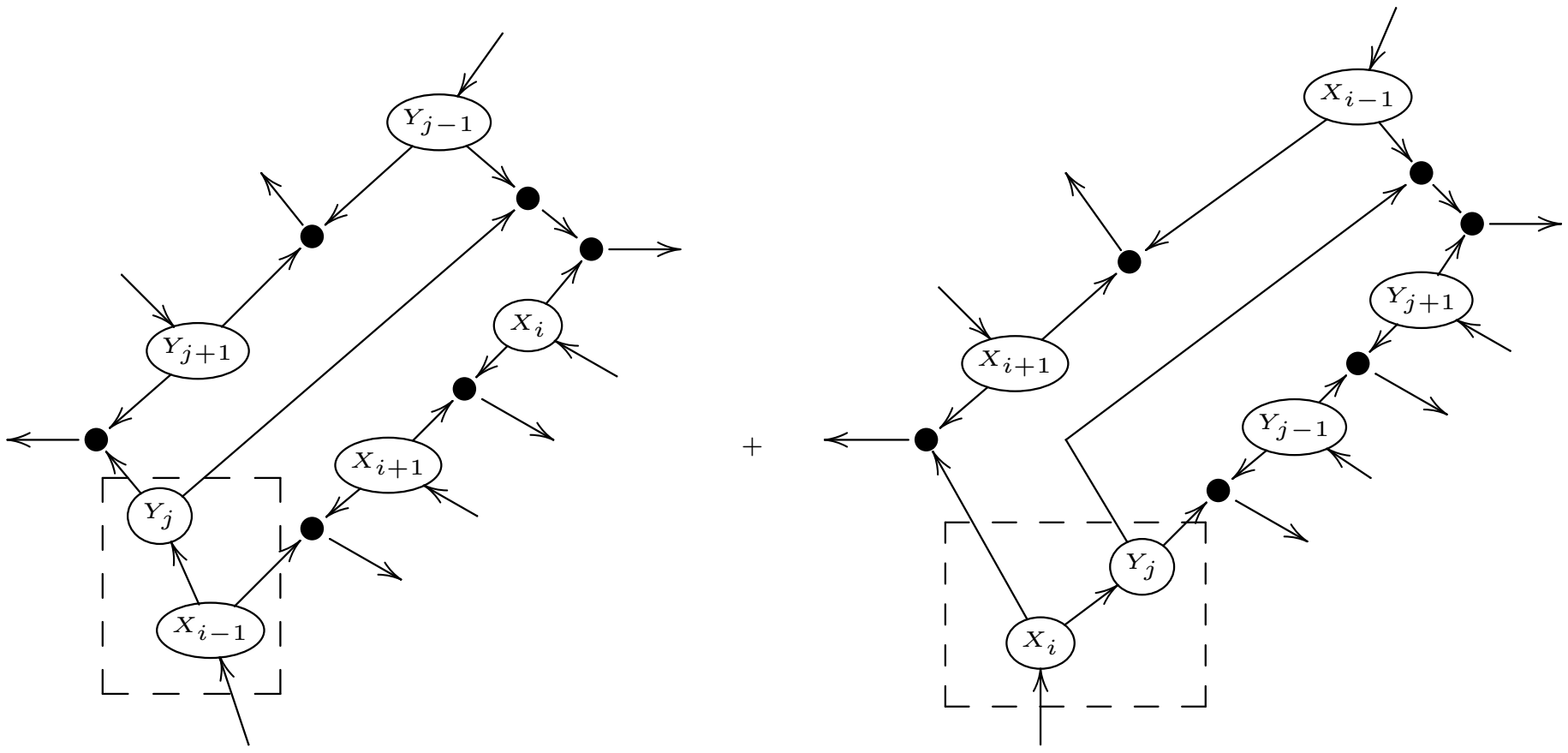
\Beq\label{6: third X to Y}
\Ba{c}
\resizebox{120mm}{!}{\fontsize{5.5pt}{6.6pt}\selectfont
\xy
  \POS (-17.5,12.0)*{}="LTL"
  \POS ( -3.5,12.0)*{}="LTR"
  \POS ( -3.5,-5.0)*{}="LBR"
  \POS (-17.5,-5.0)*{}="LBL"
  \ar@{--} "LTL";"LTR"
  \ar@{--} "LTR";"LBR"
  \ar@{--} "LBR";"LBL"
  \ar@{--} "LBL";"LTL"
  \POS (-10,22)*+[o][F-]{Y_{j+1}}="LXip"
  \POS ( 9,40)*+[o][F-]{Y_{j-1}}="LJim"
  \POS (-13, 9)*+[o][F-]{Y_j}="LXi"
  \POS ( -9, 0)*+[o][F-]{X_{i-1}}="LYi"
  \POS (  5,13)*+[o][F-]{X_{i+1}}="LYim"
  \POS ( 16,24)*+[o][F-]{X_{i}}="LYip"
  \POS (-18,15)*{\bbu}="LA"
  \POS ( -1,31)*{\bbu}="LB"
  \POS ( 16,34)*{\bbu}="LC"
  \POS ( 21,30)*{\bbu}="LD"
  \POS ( 11,19)*{\bbu}="LE"
  \POS ( -1, 8)*{\bbu}="LF"
  \ar@{<-} "LXip";"LA";
  \ar@{<-} "LXip";"LB";
  \ar@{<-} "LJim";"LB";
  \ar@{<-} "LJim";"LC";
  \ar@{<-} "LC";"LD";
  \ar@{<-} "LXi";"LA";
  \ar@{<-} "LXi";"LC";
  \ar@{<-} "LYi";"LXi";
  \ar@{<-} "LYi";"LF";
  \ar@{<-} "LYim";"LF";
  \ar@{<-} "LYim";"LE";
  \ar@{<-} "LYip";"LE";
  \ar@{<-} "LYip";"LD";
  \POS (-25,15)*{}="La"
  \POS (-16,28)*{}="Lb"
  \POS ( -5,36)*{}="Lc"
  \POS ( 14,47)*{}="Ld"
  \POS ( 28,30)*{}="Le"
  \POS ( 23,20)*{}="Lf"
  \POS ( 18,15)*{}="Lg"
  \POS ( 12, 9)*{}="Lh"
  \POS (  6, 4)*{}="Li"
  \POS ( -6,-9)*{}="Lj"
  \ar@{<-} "LA";"La";
  \ar@{<-} "Lb";"LXip";
  \ar@{<-} "LB";"Lc";
  \ar@{<-} "Ld";"LJim";
  \ar@{<-} "LD";"Le";
  \ar@{<-} "Lf";"LYip";
  \ar@{<-} "LE";"Lg";
  \ar@{<-} "Lh";"LYim";
  \ar@{<-} "LF";"Li";
  \ar@{<-} "Lj";"LYi";
\endxy
\qquad\raisebox{14mm}{$+$}\qquad
\xy
  \POS (-20.5,8.5)*{}="RTL"
  \POS (  0.0,8.5)*{}="RTR"
  \POS (  0.0,-6)*{}="RBR"
  \POS (-20.5,-6)*{}="RBL"
  \ar@{--} "RTL";"RTR"
  \ar@{--} "RTR";"RBR"
  \ar@{--} "RBR";"RBL"
  \ar@{--} "RBL";"RTL"
  \POS (-15,21)*+[o][F-]{X_{i+1}}="RYim"
  \POS ( 12,42)*+[o][F-]{X_{i-1}}="RYi"
  \POS ( 17,26)*+[o][F-]{Y_{j+1}}="RXip"
  \POS (  7,16)*+[o][F-]{Y_{j-1}}="RXim"
  \POS ( -5, 5)*+[o][F-]{Y_j}="RXi"
  \POS (-13,-1)*+[o][F-]{X_{i}}="RYip"
  \POS (-22,15)*{\bbu}="RA"
  \POS ( -6,29)*{\bbu}="RB"
  \POS ( 17,36)*{\bbu}="RC"
  \POS ( 21,32)*{\bbu}="RD"
  \POS ( 12,21)*{\bbu}="RE"
  \POS (  1,11)*{\bbu}="RF"
  \ar@{<-} "RYim";"RA";
  \ar@{<-} "RYim";"RB";
  \ar@{<-} "RYi";"RB";
  \ar@{<-} "RYi";"RC";
  \ar@{<-} "RC";"RD";
  \ar@{<-} "RXip";"RD";
  \ar@{<-} "RXip";"RE";
  \ar@{<-} "RXim";"RE";
  \ar@{<-} "RXim";"RF";
  \ar@{<-} "RXi";"RF";
  \ar@{<-} "RYip";"RA";
  \ar@{<-} "RYip";"RXi";
  \POS (-11,15)*{}="RK";
  \ar@{-} "RXi";"RK";
  \ar@{<-} "RK";"RC";
  \POS (-30,15)*{}="Ra";
  \POS (-21,27)*{}="Rb";
  \POS (-11,36)*{}="Rc";
  \POS ( 15,49)*{}="Rd";
  \POS ( 28,32)*{}="Re";
  \POS ( 24,22)*{}="Rf";
  \POS ( 19,17)*{}="Rg";
  \POS ( 13,12)*{}="Rh";
  \POS (  8, 7)*{}="Ri";
  \POS (-13,-9)*{}="Rj";
  \ar@{<-} "RA";"Ra";
  \ar@{<-} "Rb";"RYim";
  \ar@{<-} "RB";"Rc";
  \ar@{<-} "Rd";"RYi";
  \ar@{<-} "RD";"Re";
  \ar@{<-} "Rf";"RXip";
  \ar@{<-} "RE";"Rg";
  \ar@{<-} "Rh";"RXim";
  \ar@{<-} "RF";"Ri";
  \ar@{<-} "Rj";"RYip";
\endxy}
\Ea
\Eeq
Now we are ready to make the first crucial observation: the first summand in  (\ref{6: second X to Y}) and the second one in (\ref{6: third X to Y}) are identical to each other outside the dashed box,
and inside the dashed box their difference is controlled (when signs are taken into account) by the following linear combination

$$
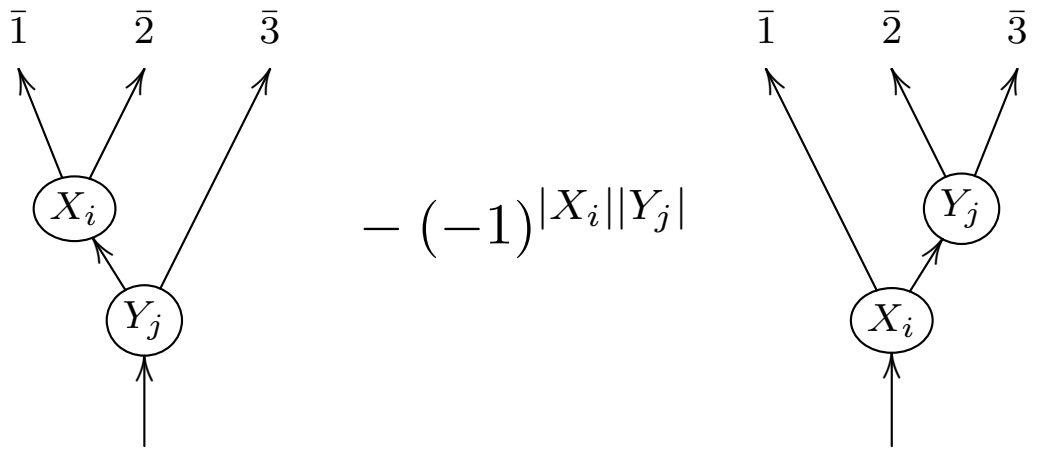
\Ba{c}
\resizebox{18mm}{!}{\xy
  (0,-3)*+[o][F-]{\scriptstyle Y_j}="B";
  (-5,5)*+[o][F-]{\scriptstyle X_i}="T";
  (0,-12)*{}="i";
  (-9,15)*{}="o1";
  (0,15)*{}="o2";
  (9,15)*{}="o3";
  (-9,18)*{\scriptstyle\bar1};
  (0,18)*{\scriptstyle\bar2};
  (9,18)*{\scriptstyle\bar3};
  \ar@{<-} "i";"B";
  \ar@{<-} "B";"T";
  \ar@{<-} "B";"o3";
  \ar@{<-} "T";"o1";
  \ar@{<-} "T";"o2";
 \endxy}\Ea
\ \ - (-1)^{|X_i||Y_j|} \ \
\Ba{c}\resizebox{18mm}{!}{\xy
  (0,-3)*+[o][F-]{\scriptstyle X_i}="B";
  (5,5)*+[o][F-]{\scriptstyle Y_j}="T";
  (0,-12)*{}="i";
  (-9,15)*{}="o1";
  (0,15)*{}="o2";
  (9,15)*{}="o3";
  (-9,18)*{\scriptstyle\bar1};
  (0,18)*{\scriptstyle\bar2};
  (9,18)*{\scriptstyle\bar3};
  \ar@{<-} "i";"B";
  \ar@{<-} "B";"o1";
  \ar@{<-} "B";"T";
  \ar@{<-} "T";"o2";
  \ar@{<-} "T";"o3";
 \endxy}\Ea
$$
Now  we come to the second crucial observation: the above linear combination does not vanish {\it identically}\, only if both $X_i$ and $Y_j$ are equal to the double derivation $E$. In this case one has, for any $a\in A$, 
$$
\begin{aligned}
 (E\otimes\mathrm{id})E(a)
   &=a\otimes1\otimes1-1\otimes a\otimes1,\\
 (\mathrm{id}\otimes E)E(a)
   &=-1\otimes a\otimes1+1\otimes1\otimes a.
\end{aligned}
$$
Their difference $E_{13}$ is given by
$$
E_{13}(x):= \bigl((E\otimes\mathrm{id})\circ E - (\mathrm{id}\otimes E)\circ E\bigr)(x)= E'(x)\ot 1\ot E''(x), \ \ \ \ \forall x\in \hA.
$$
Pictorially, we have the identity
$$
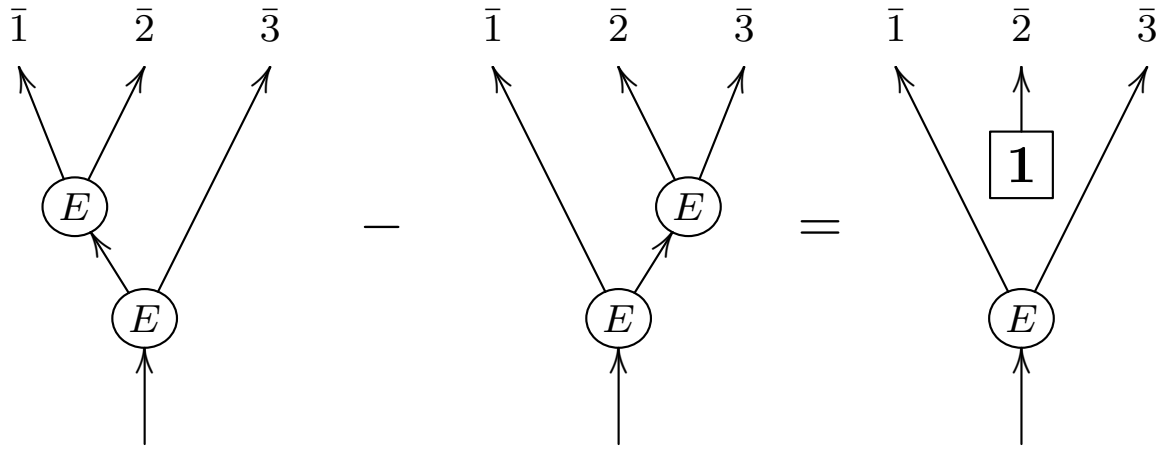
\Ba{c}
\resizebox{18mm}{!}{\xy
  (0,-3)*+[o][F-]{\scriptstyle E}="B";
  (-5,5)*+[o][F-]{\scriptstyle E}="T";
  (0,-12)*{}="i";
  (-9,15)*{}="o1";
  (0,15)*{}="o2";
  (9,15)*{}="o3";
  (-9,18)*{\scriptstyle\bar1};
  (0,18)*{\scriptstyle\bar2};
  (9,18)*{\scriptstyle\bar3};
  \ar@{<-} "i";"B";
  \ar@{<-} "B";"T";
  \ar@{<-} "B";"o3";
  \ar@{<-} "T";"o1";
  \ar@{<-} "T";"o2";
 \endxy}\Ea
\ \ -  \ \
\Ba{c}\resizebox{18mm}{!}{\xy
  (0,-3)*+[o][F-]{\scriptstyle E}="B";
  (5,5)*+[o][F-]{\scriptstyle E}="T";
  (0,-12)*{}="i";
  (-9,15)*{}="o1";
  (0,15)*{}="o2";
  (9,15)*{}="o3";
  (-9,18)*{\scriptstyle\bar1};
  (0,18)*{\scriptstyle\bar2};
  (9,18)*{\scriptstyle\bar3};
  \ar@{<-} "i";"B";
  \ar@{<-} "B";"o1";
  \ar@{<-} "B";"T";
  \ar@{<-} "T";"o2";
  \ar@{<-} "T";"o3";
 \endxy}\Ea
=
 \Ba{c}\resizebox{18mm}{!}{\xy
  (0,-3)*+[o][F-]{\scriptstyle E}="E";
  (0,8)*+[F-]{\mathbf 1}="u";
  (0,-12)*{}="i";
  (-9,15)*{}="o1";
  (0,15)*{}="o2";
  (9,15)*{}="o3";
  (-9,18)*{\scriptstyle\bar1};
  (0,18)*{\scriptstyle\bar2};
  (9,18)*{\scriptstyle\bar3};
  \ar@{<-} "i";"E";
  \ar@{<-} "E";"o1";
  \ar@{<-} "E";"o3";
  \ar@{<-} "u";"o2";
 \endxy}\Ea
$$
Here the squared vertex with $\textbf{1}$ means the insertion of the unit into the operation with input corresponding to the middle output distinguished by $\bar2$.  Substituting this equality back into our {\it model}\, linear combination (such linear combinations span the whole $[\cM_p(\bfX) ,\cM_q(\bfY) ]_{\cyc}$, and we present it up to an overall sign)
$$
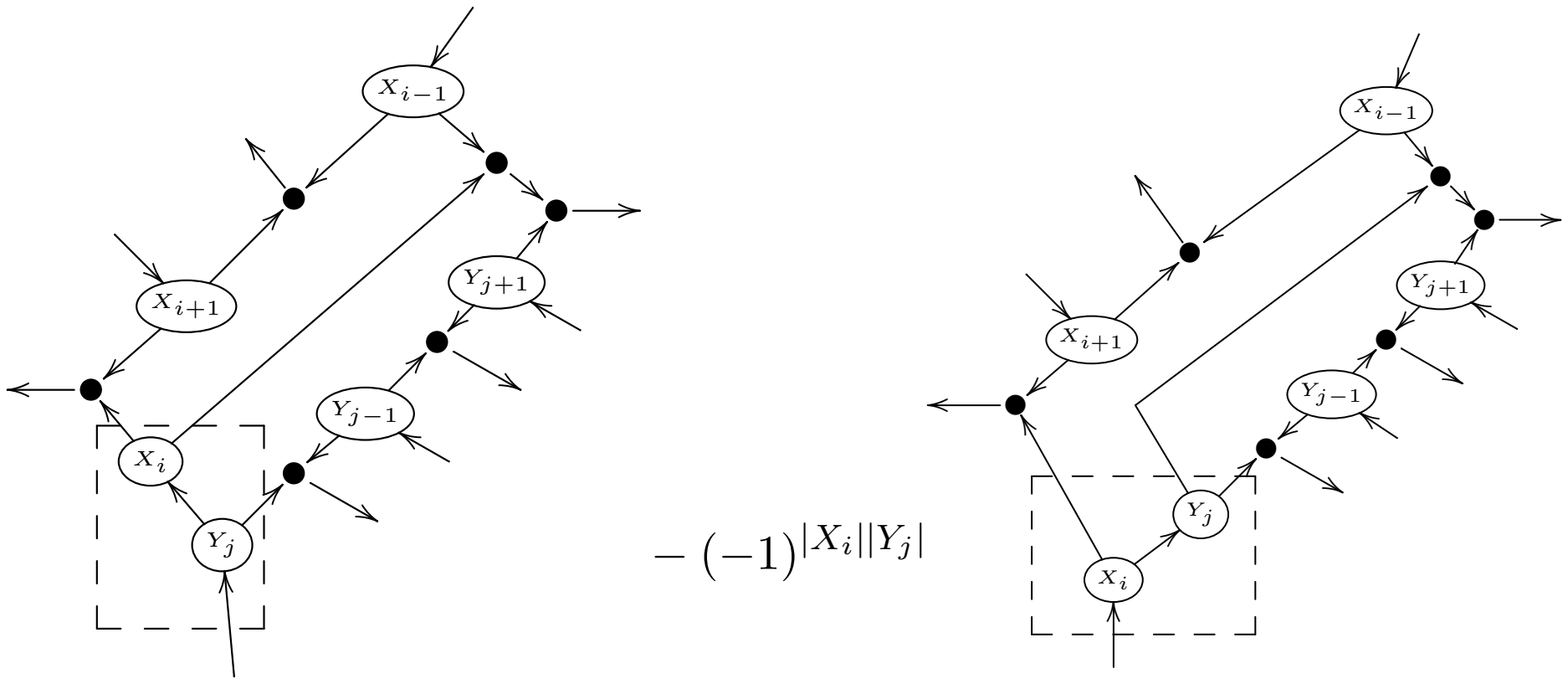
\resizebox{50mm}{!}{\fontsize{5.5pt}{6.6pt}\selectfont
\xy
  \POS (-17.5,12.0)*{}="LTL"
  \POS ( -3.5,12.0)*{}="LTR"
  \POS ( -3.5,-5.0)*{}="LBR"
  \POS (-17.5,-5.0)*{}="LBL"
  \ar@{--} "LTL";"LTR"
  \ar@{--} "LTR";"LBR"
  \ar@{--} "LBR";"LBL"
  \ar@{--} "LBL";"LTL"
  \POS (-10,22)*+[o][F-]{X_{i+1}}="LXip"
  \POS ( 9,40)*+[o][F-]{X_{i-1}}="LJim"
  \POS (-13, 9)*+[o][F-]{X_i}="LXi"
  \POS ( -7, 2)*+[o][F-]{Y_j}="LYi"
  \POS (  5,13)*+[o][F-]{Y_{j-1}}="LYim"
  \POS ( 16,24)*+[o][F-]{Y_{j+1}}="LYip"
  \POS (-18,15)*{\bbu}="LA"
  \POS ( -1,31)*{\bbu}="LB"
  \POS ( 16,34)*{\bbu}="LC"
  \POS ( 21,30)*{\bbu}="LD"
  \POS ( 11,19)*{\bbu}="LE"
  \POS ( -1, 8)*{\bbu}="LF"
  \ar@{<-} "LXip";"LA";
  \ar@{<-} "LXip";"LB";
  \ar@{<-} "LJim";"LB";
  \ar@{<-} "LJim";"LC";
  \ar@{<-} "LC";"LD";
  \ar@{<-} "LXi";"LA";
  \ar@{<-} "LXi";"LC";
  \ar@{<-} "LYi";"LXi";
  \ar@{<-} "LYi";"LF";
  \ar@{<-} "LYim";"LF";
  \ar@{<-} "LYim";"LE";
  \ar@{<-} "LYip";"LE";
  \ar@{<-} "LYip";"LD";
  \POS (-25,15)*{}="La"
  \POS (-16,28)*{}="Lb"
  \POS ( -5,36)*{}="Lc"
  \POS ( 14,47)*{}="Ld"
  \POS ( 28,30)*{}="Le"
  \POS ( 23,20)*{}="Lf"
  \POS ( 18,15)*{}="Lg"
  \POS ( 12, 9)*{}="Lh"
  \POS (  6, 4)*{}="Li"
  \POS ( -6,-9)*{}="Lj"
  \ar@{<-} "LA";"La";
  \ar@{<-} "Lb";"LXip";
  \ar@{<-} "LB";"Lc";
  \ar@{<-} "Ld";"LJim";
  \ar@{<-} "LD";"Le";
  \ar@{<-} "Lf";"LYip";
  \ar@{<-} "LE";"Lg";
  \ar@{<-} "Lh";"LYim";
  \ar@{<-} "LF";"Li";
  \ar@{<-} "Lj";"LYi";
\endxy
}
-(-1)^{|X_i||Y_j|}
\resizebox{50mm}{!}{\fontsize{5.5pt}{6.6pt}\selectfont
\xy
  \POS (-20.5,8.5)*{}="RTL"
  \POS (  0.0,8.5)*{}="RTR"
  \POS (  0.0,-6)*{}="RBR"
  \POS (-20.5,-6)*{}="RBL"
  \ar@{--} "RTL";"RTR"
  \ar@{--} "RTR";"RBR"
  \ar@{--} "RBR";"RBL"
  \ar@{--} "RBL";"RTL"
  \POS (-15,21)*+[o][F-]{X_{i+1}}="RYim"
  \POS ( 12,42)*+[o][F-]{X_{i-1}}="RYi"
  \POS ( 17,26)*+[o][F-]{Y_{j+1}}="RXip"
  \POS (  7,16)*+[o][F-]{Y_{j-1}}="RXim"
  \POS ( -5, 5)*+[o][F-]{Y_j}="RXi"
  \POS (-13,-1)*+[o][F-]{X_{i}}="RYip"
  \POS (-22,15)*{\bbu}="RA"
  \POS ( -6,29)*{\bbu}="RB"
  \POS ( 17,36)*{\bbu}="RC"
  \POS ( 21,32)*{\bbu}="RD"
  \POS ( 12,21)*{\bbu}="RE"
  \POS (  1,11)*{\bbu}="RF"
  \ar@{<-} "RYim";"RA";
  \ar@{<-} "RYim";"RB";
  \ar@{<-} "RYi";"RB";
  \ar@{<-} "RYi";"RC";
  \ar@{<-} "RC";"RD";
  \ar@{<-} "RXip";"RD";
  \ar@{<-} "RXip";"RE";
  \ar@{<-} "RXim";"RE";
  \ar@{<-} "RXim";"RF";
  \ar@{<-} "RXi";"RF";
  \ar@{<-} "RYip";"RA";
  \ar@{<-} "RYip";"RXi";
  \POS (-11,15)*{}="RK";
  \ar@{-} "RXi";"RK";
  \ar@{<-} "RK";"RC";
  \POS (-30,15)*{}="Ra";
  \POS (-21,27)*{}="Rb";
  \POS (-11,36)*{}="Rc";
  \POS ( 15,49)*{}="Rd";
  \POS ( 28,32)*{}="Re";
  \POS ( 24,22)*{}="Rf";
  \POS ( 19,17)*{}="Rg";
  \POS ( 13,12)*{}="Rh";
  \POS (  8, 7)*{}="Ri";
  \POS (-13,-9)*{}="Rj";
  \ar@{<-} "RA";"Ra";
  \ar@{<-} "Rb";"RYim";
  \ar@{<-} "RB";"Rc";
  \ar@{<-} "Rd";"RYi";
  \ar@{<-} "RD";"Re";
  \ar@{<-} "Rf";"RXip";
  \ar@{<-} "RE";"Rg";
  \ar@{<-} "Rh";"RXim";
  \ar@{<-} "RF";"Ri";
  \ar@{<-} "Rj";"RYip";
\endxy}
$$
we conclude that it can contribute non-trivially to  $[\cM_p(\bfX) ,\cM_q(\bfY) ]_{\cyc}$ only if $X_i=Y_j=E$, and in this case one has 
the identity
$$
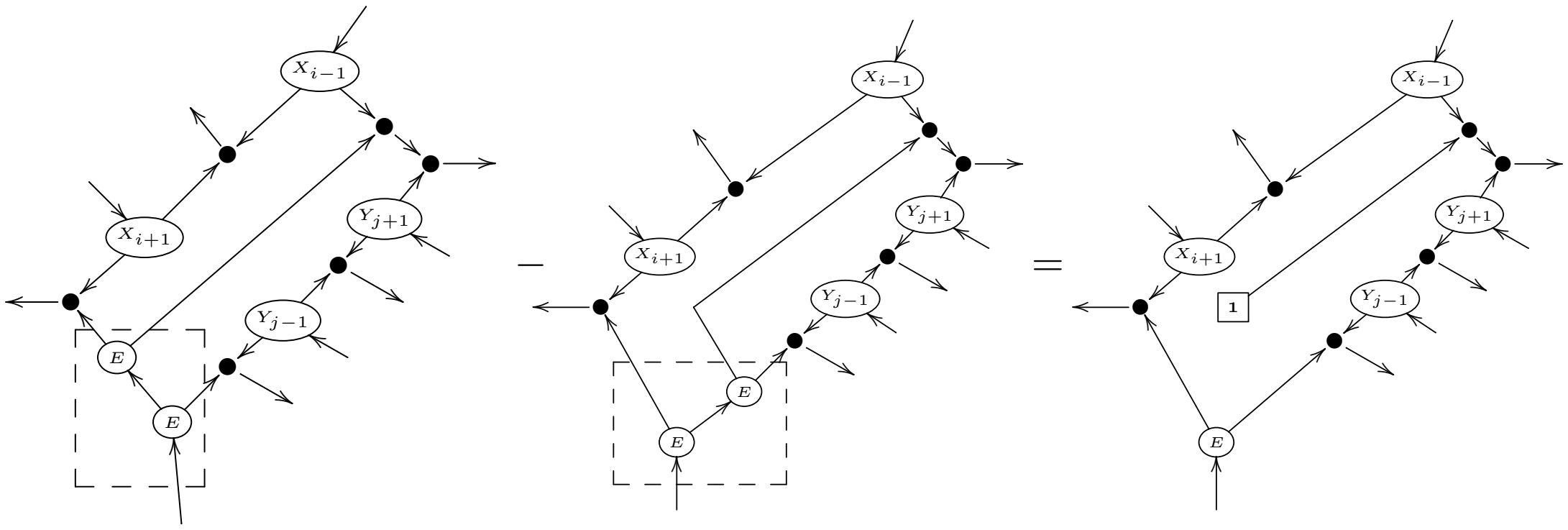
\Ba{c}\resizebox{45mm}{!}{\fontsize{5.5pt}{6.6pt}\selectfont
\xy
  \POS (-17.5,12.0)*{}="LTL"
  \POS ( -3.5,12.0)*{}="LTR"
  \POS ( -3.5,-5.0)*{}="LBR"
  \POS (-17.5,-5.0)*{}="LBL"
  \ar@{--} "LTL";"LTR"
  \ar@{--} "LTR";"LBR"
  \ar@{--} "LBR";"LBL"
  \ar@{--} "LBL";"LTL"
  \POS (-10,22)*+[o][F-]{X_{i+1}}="LXip"
  \POS ( 9,40)*+[o][F-]{X_{i-1}}="LJim"
  \POS (-13, 9)*+[o][F-]{E}="LXi"
  \POS ( -7, 2)*+[o][F-]{E}="LYi"
  \POS (  5,13)*+[o][F-]{Y_{j-1}}="LYim"
  \POS ( 16,24)*+[o][F-]{Y_{j+1}}="LYip"
  \POS (-18,15)*{\bbu}="LA"
  \POS ( -1,31)*{\bbu}="LB"
  \POS ( 16,34)*{\bbu}="LC"
  \POS ( 21,30)*{\bbu}="LD"
  \POS ( 11,19)*{\bbu}="LE"
  \POS ( -1, 8)*{\bbu}="LF"
  \ar@{<-} "LXip";"LA";
  \ar@{<-} "LXip";"LB";
  \ar@{<-} "LJim";"LB";
  \ar@{<-} "LJim";"LC";
  \ar@{<-} "LC";"LD";
  \ar@{<-} "LXi";"LA";
  \ar@{<-} "LXi";"LC";
  \ar@{<-} "LYi";"LXi";
  \ar@{<-} "LYi";"LF";
  \ar@{<-} "LYim";"LF";
  \ar@{<-} "LYim";"LE";
  \ar@{<-} "LYip";"LE";
  \ar@{<-} "LYip";"LD";
  \POS (-25,15)*{}="La"
  \POS (-16,28)*{}="Lb"
  \POS ( -5,36)*{}="Lc"
  \POS ( 14,47)*{}="Ld"
  \POS ( 28,30)*{}="Le"
  \POS ( 23,20)*{}="Lf"
  \POS ( 18,15)*{}="Lg"
  \POS ( 12, 9)*{}="Lh"
  \POS (  6, 4)*{}="Li"
  \POS ( -6,-9)*{}="Lj"
  \ar@{<-} "LA";"La";
  \ar@{<-} "Lb";"LXip";
  \ar@{<-} "LB";"Lc";
  \ar@{<-} "Ld";"LJim";
  \ar@{<-} "LD";"Le";
  \ar@{<-} "Lf";"LYip";
  \ar@{<-} "LE";"Lg";
  \ar@{<-} "Lh";"LYim";
  \ar@{<-} "LF";"Li";
  \ar@{<-} "Lj";"LYi";
\endxy
}
\Ea 
- \hspace{-2mm}\hspace{-1mm} 
\Ba{c}\resizebox{45mm}{!}{\fontsize{5.5pt}{6.6pt}\selectfont
\xy
  \POS (-20.5,8.5)*{}="RTL"
  \POS (  0.0,8.5)*{}="RTR"
  \POS (  0.0,-6)*{}="RBR"
  \POS (-20.5,-6)*{}="RBL"
  \ar@{--} "RTL";"RTR"
  \ar@{--} "RTR";"RBR"
  \ar@{--} "RBR";"RBL"
  \ar@{--} "RBL";"RTL"
  \POS (-15,21)*+[o][F-]{X_{i+1}}="RYim"
  \POS ( 12,42)*+[o][F-]{X_{i-1}}="RYi"
  \POS ( 17,26)*+[o][F-]{Y_{j+1}}="RXip"
  \POS (  7,16)*+[o][F-]{Y_{j-1}}="RXim"
  \POS ( -5, 5)*+[o][F-]{E}="RXi"
  \POS (-13,-1)*+[o][F-]{E}="RYip"
  \POS (-22,15)*{\bbu}="RA"
  \POS ( -6,29)*{\bbu}="RB"
  \POS ( 17,36)*{\bbu}="RC"
  \POS ( 21,32)*{\bbu}="RD"
  \POS ( 12,21)*{\bbu}="RE"
  \POS (  1,11)*{\bbu}="RF"
  \ar@{<-} "RYim";"RA";
  \ar@{<-} "RYim";"RB";
  \ar@{<-} "RYi";"RB";
  \ar@{<-} "RYi";"RC";
  \ar@{<-} "RC";"RD";
  \ar@{<-} "RXip";"RD";
  \ar@{<-} "RXip";"RE";
  \ar@{<-} "RXim";"RE";
  \ar@{<-} "RXim";"RF";
  \ar@{<-} "RXi";"RF";
  \ar@{<-} "RYip";"RA";
  \ar@{<-} "RYip";"RXi";
  \POS (-11,15)*{}="RK";
  \ar@{-} "RXi";"RK";
  \ar@{<-} "RK";"RC";
  \POS (-30,15)*{}="Ra";
  \POS (-21,27)*{}="Rb";
  \POS (-11,36)*{}="Rc";
  \POS ( 15,49)*{}="Rd";
  \POS ( 28,32)*{}="Re";
  \POS ( 24,22)*{}="Rf";
  \POS ( 19,17)*{}="Rg";
  \POS ( 13,12)*{}="Rh";
  \POS (  8, 7)*{}="Ri";
  \POS (-13,-9)*{}="Rj";
  \ar@{<-} "RA";"Ra";
  \ar@{<-} "Rb";"RYim";
  \ar@{<-} "RB";"Rc";
  \ar@{<-} "Rd";"RYi";
  \ar@{<-} "RD";"Re";
  \ar@{<-} "Rf";"RXip";
  \ar@{<-} "RE";"Rg";
  \ar@{<-} "Rh";"RXim";
  \ar@{<-} "RF";"Ri";
  \ar@{<-} "Rj";"RYip";
\endxy}
\Ea
\hspace{-2mm}=\hspace{-2mm}
\Ba{c}\resizebox{45mm}{!}{\fontsize{5.5pt}{6.6pt}\selectfont
\xy
  \POS (-15,21)*+[o][F-]{X_{i+1}}="RYim"
  \POS ( 12,42)*+[o][F-]{X_{i-1}}="RYi"
  \POS ( 17,26)*+[o][F-]{Y_{j+1}}="RXip"
  \POS (  7,16)*+[o][F-]{Y_{j-1}}="RXim"
  \POS (-13,-1)*+[o][F-]{E}="RYip"
  \POS (-22,15)*{\bbu}="RA"
  \POS ( -6,29)*{\bbu}="RB"
  \POS ( 17,36)*{\bbu}="RC"
  \POS ( 21,32)*{\bbu}="RD"
  \POS ( 12,21)*{\bbu}="RE"
  \POS (  1,11)*{\bbu}="RF"
  \ar@{<-} "RYim";"RA";
  \ar@{<-} "RYim";"RB";
  \ar@{<-} "RYi";"RB";
  \ar@{<-} "RYi";"RC";
  \ar@{<-} "RC";"RD";
  \ar@{<-} "RXip";"RD";
  \ar@{<-} "RXip";"RE";
  \ar@{<-} "RXim";"RE";
  \ar@{<-} "RXim";"RF";
  \ar@{<-} "RYip";"RA";
\ar@{<-} "RYip";"RF";
 \POS (-11,15)*+[F-]{\mathbf 1}="RK";
  \ar@{<-} "RK";"RC";
  \POS (-30,15)*{}="Ra";
  \POS (-21,27)*{}="Rb";
  \POS (-11,36)*{}="Rc";
  \POS ( 15,49)*{}="Rd";
  \POS ( 28,32)*{}="Re";
  \POS ( 24,22)*{}="Rf";
  \POS ( 19,17)*{}="Rg";
  \POS ( 13,12)*{}="Rh";
  \POS (  8, 7)*{}="Ri";
  \POS (-13,-9)*{}="Rj";
  \ar@{<-} "RA";"Ra";
  \ar@{<-} "Rb";"RYim";
  \ar@{<-} "RB";"Rc";
  \ar@{<-} "Rd";"RYi";
  \ar@{<-} "RD";"Re";
  \ar@{<-} "Rf";"RXip";
  \ar@{<-} "RE";"Rg";
  \ar@{<-} "Rh";"RXim";
  \ar@{<-} "RF";"Ri";
  \ar@{<-} "Rj";"RYip";
\endxy}
\Ea
$$
As multiplication by $\textbf{1}$ is the identity map, the right hand side of the above equality gets rewritten equivalently as the following graphical composition of double derivations,
$$
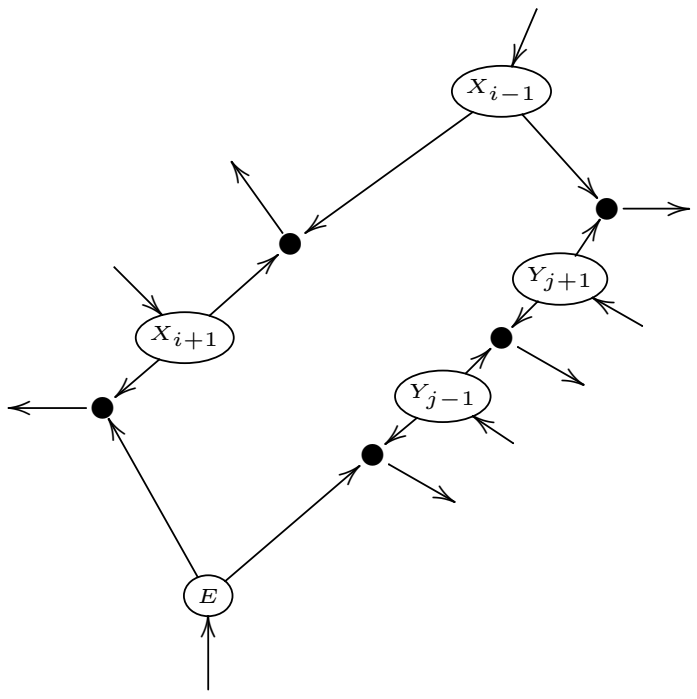
\Ba{c}\resizebox{45mm}{!}{\fontsize{5.5pt}{6.6pt}\selectfont
\xy
  \POS (-15,21)*+[o][F-]{X_{i+1}}="RYim"
  \POS ( 12,42)*+[o][F-]{X_{i-1}}="RYi"
  \POS ( 17,26)*+[o][F-]{Y_{j+1}}="RXip"
  \POS (  7,16)*+[o][F-]{Y_{j-1}}="RXim"
  \POS (-13,-1)*+[o][F-]{E}="RYip"
  \POS (-22,15)*{\bbu}="RA"
  \POS ( -6,29)*{\bbu}="RB"
  \POS ( 21,32)*{\bbu}="RD"
  \POS ( 12,21)*{\bbu}="RE"
  \POS (  1,11)*{\bbu}="RF"
  \ar@{<-} "RYim";"RA";
  \ar@{<-} "RYim";"RB";
  \ar@{<-} "RYi";"RB";
   \ar@{<-} "RYi";"RD";
  \ar@{<-} "RXip";"RD";
  \ar@{<-} "RXip";"RE";
  \ar@{<-} "RXim";"RE";
  \ar@{<-} "RXim";"RF";
  \ar@{<-} "RYip";"RA";
\ar@{<-} "RYip";"RF";
  \POS (-30,15)*{}="Ra";
  \POS (-21,27)*{}="Rb";
  \POS (-11,36)*{}="Rc";
  \POS ( 15,49)*{}="Rd";
  \POS ( 28,32)*{}="Re";
  \POS ( 24,22)*{}="Rf";
  \POS ( 19,17)*{}="Rg";
  \POS ( 13,12)*{}="Rh";
  \POS (  8, 7)*{}="Ri";
  \POS (-13,-9)*{}="Rj";
  \ar@{<-} "RA";"Ra";
  \ar@{<-} "Rb";"RYim";
  \ar@{<-} "RB";"Rc";
  \ar@{<-} "Rd";"RYi";
  \ar@{<-} "RD";"Re";
  \ar@{<-} "Rf";"RXip";
  \ar@{<-} "RE";"Rg";
  \ar@{<-} "Rh";"RXim";
  \ar@{<-} "RF";"Ri";
  \ar@{<-} "Rj";"RYip";
\endxy}
\Ea.
$$
What we see above is a typical special bracket from the complex $\SBr(\hA)$! Our sequence of graphical computations proves that the Lie bracket $[\cM_p(\bfX) ,\cM_q(\bfY) ]_{\cyc}$ is a sum   of special brackets indexed by pairs of letters $(E, E)$ which occur in the Cartesian product  $\bfX\times \bfY$ of the input cyclic words; moreover,  for each such a pair $(E, E)$ the corresponding summand in $[\cM_p(\bfX) ,\cM_q(\bfY) ]_{\cyc}$ can be described explicitly. The Proposition is proven. 
\end{proof}

\subsection{\bf Corollary: an explicit sum over marked $(E,E)$ pairs}
\label{6: corollary explicit EE bracket}
Let $\bfX=X_1\cdots X_p$ and $\bfY=Y_1\cdots Y_q$ be cyclic words
in $\{D,E\}$, with $p,q\geq3$, and set $N=p+q-1$.
For every pair of positions $i,j$ with $X_i=Y_j=E$, write
$$
 \bfX=P_iEQ_i,\qquad \bfY=R_jES_j,
 \qquad \bfX'_i=Q_iP_i,\quad \bfY'_j=S_jR_j.
$$
Thus $P_i=X_1\cdots X_{i-1}$, $Q_i=X_{i+1}\cdots X_p$,
and similarly for $R_j,S_j$. The rooted representatives
associated with this marked pair have the forms
$$
 \bfX^{(i)}=\bfX'_iE,\qquad
 \bfY^{(j)}=E\bfY'_j.
$$
Empty words have length and degree zero.

\subsubsection{\bf Lemma}\label{6: Lemma on [  ]_cyc of special X} {\it  One has, in the above notation,
\Beq\label{6: explicit EE sum}
\begin{aligned}
 [\cM_p(\bfX),\cM_q(\bfY)]_{\cyc}
 &={}(-1)^{(p-1)|\bfY|}
 \sum_{\substack{1\leq i\leq p,\ X_i=E\\
                 1\leq j\leq q,\ Y_j=E}}
 (-1)^{i(p-1)+(j-1)(q-1)+|P_i||Q_i|+|R_j||S_j|}
 \\
 &\quad\cdot\Bigl(
   (-1)^{q-1}\cM_N(\bfX'_i\bfY'_jE)
   -\cM_N(\bfX'_iE\bfY'_j)
 \Bigr).
\end{aligned}
\Eeq
The sum runs over labelled occurrences of $E$; if one of the input words  contains no $E$, the sum is zero.}

\begin{proof}
\newcommand{\EERightContextA}[1]{%
\vcenter{\hbox{\resizebox{#1}{!}{$\xy
  \POS (-15,21)*+[o][F-]{L_1}="L1"
  \POS (12,42)*+[o][F-]{L_2}="L2"
  \POS (17,26)*+[o][F-]{K_1}="K1"
  \POS (7,16)*+[o][F-]{K_2}="K2"
  \POS (-22,15)*{\bullet}="RA"
  \POS (-6,29)*{\bullet}="RB"
  \POS (21,32)*{\bullet}="RD"
  \POS (12,21)*{\bullet}="RE"
  \POS (1,11)*{\bullet}="RF"
  \POS (-24,9)*{}="tl"
  \POS (3,9)*{}="tr"
  \POS (3,-7)*{}="br"
  \POS (-24,-7)*{}="bl"
  \POS (-24,4)*{}="p1"
  \POS (-10,9)*{}="p2"
  \POS (3,4)*{}="p3"
  \POS (-23,28)*{}="iL1"
  \POS (15,50)*{}="iL2"
  \POS (25,24)*{}="iK1"
  \POS (28,23)*{1}="rootlabel"
  \POS (15,10)*{}="iK2"
  \POS (-13,-14)*{}="in"
  \POS (-15.5,15.6)*{}="oRA"
  \POS (-2.9,25.1)*{}="oRB"
  \POS (14,32)*{}="oRD"
  \POS (7.7,25.3)*{}="oRE"
  \POS (-3.5,16.3)*{}="oRF"
  \POS (17,36)*{\bullet}="RC"
  \POS (-11,15)*{}="bend"
  \POS (-13,-2)*+[o][F-]{E_Y}="lower"
  \POS (-5,5)*+[o][F-]{E_X}="upper"
  \POS (-27,4)*{\scriptscriptstyle t_1}
  \POS (5.7,4)*{\scriptscriptstyle t_3}
  \POS (-6.8,11.2)*{\scriptscriptstyle t_2}
  \ar@{--} "tl";"tr"
  \ar@{--} "tr";"br"
  \ar@{--} "br";"bl"
  \ar@{--} "bl";"tl"
  \ar@{-} "lower";"p1"
  \ar@{-} "upper";"p2"
  \ar@{-} "upper";"p3"
  \ar@{-} "p2";"bend"
  \ar@{->} "L1";"RA"
  \ar@{->} "L1";"RB"
  \ar@{->} "L2";"RB"
  \ar@{->} "K1";"RD"
  \ar@{->} "K1";"RE"
  \ar@{->} "K2";"RE"
  \ar@{->} "K2";"RF"
  \ar@{->} "iL1";"L1"
  \ar@{->} "iL2";"L2"
  \ar@{->} "iK1";"K1"
  \ar@{->} "iK2";"K2"
  \ar@{->} "RA";"oRA"
  \ar@{->} "RB";"oRB"
  \ar@{->} "RD";"oRD"
  \ar@{->} "RE";"oRE"
  \ar@{->} "RF";"oRF"
  \ar@{->} "in";"lower"
  \ar@{->} "p1";"RA"
  \ar@{->} "p3";"RF"
  \ar@{->} "L2";"RC"
  \ar@{->} "RC";"RD"
  \ar@{->} "bend";"RC"
  \ar@{->} "lower";"upper"
\endxy$}}}}

\newcommand{\EERightContextB}[1]{%
\vcenter{\hbox{\resizebox{#1}{!}{$\xy
  \POS (-15,21)*+[o][F-]{L_1}="L1"
  \POS (12,42)*+[o][F-]{L_2}="L2"
  \POS (17,26)*+[o][F-]{K_1}="K1"
  \POS (7,16)*+[o][F-]{K_2}="K2"
  \POS (-22,15)*{\bullet}="RA"
  \POS (-6,29)*{\bullet}="RB"
  \POS (21,32)*{\bullet}="RD"
  \POS (12,21)*{\bullet}="RE"
  \POS (1,11)*{\bullet}="RF"
  \POS (-24,9)*{}="tl"
  \POS (3,9)*{}="tr"
  \POS (3,-7)*{}="br"
  \POS (-24,-7)*{}="bl"
  \POS (-24,4)*{}="p1"
  \POS (-10,9)*{}="p2"
  \POS (3,4)*{}="p3"
  \POS (-23,28)*{}="iL1"
  \POS (15,50)*{}="iL2"
  \POS (25,24)*{}="iK1"
  \POS (28,23)*{1}="rootlabel"
  \POS (15,10)*{}="iK2"
  \POS (-13,-14)*{}="in"
  \POS (-15.5,15.6)*{}="oRA"
  \POS (-2.9,25.1)*{}="oRB"
  \POS (14,32)*{}="oRD"
  \POS (7.7,25.3)*{}="oRE"
  \POS (-3.5,16.3)*{}="oRF"
  \POS (17,36)*{\bullet}="RC"
  \POS (-11,15)*{}="bend"
  \POS (-13,-2)*+[o][F-]{E_X}="lower"
  \POS (-18,5)*+[o][F-]{E_Y}="upper"
  \POS (-27,4)*{\scriptscriptstyle t_1}
  \POS (5.7,4)*{\scriptscriptstyle t_3}
  \POS (-6.8,11.2)*{\scriptscriptstyle t_2}
  \ar@{--} "tl";"tr"
  \ar@{--} "tr";"br"
  \ar@{--} "br";"bl"
  \ar@{--} "bl";"tl"
  \ar@{-} "upper";"p1"
  \ar@{-} "upper";"p2"
  \ar@{-} "lower";"p3"
  \ar@{-} "p2";"bend"
  \ar@{->} "L1";"RA"
  \ar@{->} "L1";"RB"
  \ar@{->} "L2";"RB"
  \ar@{->} "K1";"RD"
  \ar@{->} "K1";"RE"
  \ar@{->} "K2";"RE"
  \ar@{->} "K2";"RF"
  \ar@{->} "iL1";"L1"
  \ar@{->} "iL2";"L2"
  \ar@{->} "iK1";"K1"
  \ar@{->} "iK2";"K2"
  \ar@{->} "RA";"oRA"
  \ar@{->} "RB";"oRB"
  \ar@{->} "RD";"oRD"
  \ar@{->} "RE";"oRE"
  \ar@{->} "RF";"oRF"
  \ar@{->} "in";"lower"
  \ar@{->} "p1";"RA"
  \ar@{->} "p3";"RF"
  \ar@{->} "L2";"RC"
  \ar@{->} "RC";"RD"
  \ar@{->} "bend";"RC"
  \ar@{->} "lower";"upper"
\endxy$}}}}

\newcommand{\EERightContextUnit}[1]{%
\vcenter{\hbox{\resizebox{#1}{!}{$\xy
  \POS (-15,21)*+[o][F-]{L_1}="L1"
  \POS (12,42)*+[o][F-]{L_2}="L2"
  \POS (17,26)*+[o][F-]{K_1}="K1"
  \POS (7,16)*+[o][F-]{K_2}="K2"
  \POS (-22,15)*{\bullet}="RA"
  \POS (-6,29)*{\bullet}="RB"
  \POS (21,32)*{\bullet}="RD"
  \POS (12,21)*{\bullet}="RE"
  \POS (1,11)*{\bullet}="RF"
  \POS (-24,9)*{}="tl"
  \POS (3,9)*{}="tr"
  \POS (3,-7)*{}="br"
  \POS (-24,-7)*{}="bl"
  \POS (-24,4)*{}="p1"
  \POS (-10,9)*{}="p2"
  \POS (3,4)*{}="p3"
  \POS (-23,28)*{}="iL1"
  \POS (15,50)*{}="iL2"
  \POS (25,24)*{}="iK1"
  \POS (28,23)*{1}="rootlabel"
  \POS (15,10)*{}="iK2"
  \POS (-13,-14)*{}="in"
  \POS (-15.5,15.6)*{}="oRA"
  \POS (-2.9,25.1)*{}="oRB"
  \POS (14,32)*{}="oRD"
  \POS (7.7,25.3)*{}="oRE"
  \POS (-3.5,16.3)*{}="oRF"
  \POS (17,36)*{\bullet}="RC"
  \POS (-11,15)*{}="bend"
  \POS (-13,-2)*+[o][F-]{E}="lower"
  \POS (-10,4)*+[F-]{\mathbf1}="unit"
  \POS (-27,4)*{\scriptscriptstyle t_1}
  \POS (5.7,4)*{\scriptscriptstyle t_3}
  \POS (-6.8,11.2)*{\scriptscriptstyle t_2}
  \ar@{--} "tl";"tr"
  \ar@{--} "tr";"br"
  \ar@{--} "br";"bl"
  \ar@{--} "bl";"tl"
  \ar@{-} "lower";"p1"
  \ar@{-} "lower";"p3"
  \ar@{-} "unit";"p2"
  \ar@{-} "p2";"bend"
  \ar@{->} "L1";"RA"
  \ar@{->} "L1";"RB"
  \ar@{->} "L2";"RB"
  \ar@{->} "K1";"RD"
  \ar@{->} "K1";"RE"
  \ar@{->} "K2";"RE"
  \ar@{->} "K2";"RF"
  \ar@{->} "iL1";"L1"
  \ar@{->} "iL2";"L2"
  \ar@{->} "iK1";"K1"
  \ar@{->} "iK2";"K2"
  \ar@{->} "RA";"oRA"
  \ar@{->} "RB";"oRB"
  \ar@{->} "RD";"oRD"
  \ar@{->} "RE";"oRE"
  \ar@{->} "RF";"oRF"
  \ar@{->} "in";"lower"
  \ar@{->} "p1";"RA"
  \ar@{->} "p3";"RF"
  \ar@{->} "L2";"RC"
  \ar@{->} "RC";"RD"
  \ar@{->} "bend";"RC"
\endxy$}}}}

\newcommand{\EERightContextContracted}[1]{%
\vcenter{\hbox{\resizebox{#1}{!}{$\xy
  \POS (-15,21)*+[o][F-]{L_1}="L1"
  \POS (12,42)*+[o][F-]{L_2}="L2"
  \POS (17,26)*+[o][F-]{K_1}="K1"
  \POS (7,16)*+[o][F-]{K_2}="K2"
  \POS (-22,15)*{\bullet}="RA"
  \POS (-6,29)*{\bullet}="RB"
  \POS (21,32)*{\bullet}="RD"
  \POS (12,21)*{\bullet}="RE"
  \POS (1,11)*{\bullet}="RF"
  \POS (-24,9)*{}="tl"
  \POS (3,9)*{}="tr"
  \POS (3,-7)*{}="br"
  \POS (-24,-7)*{}="bl"
  \POS (-24,4)*{}="p1"
  \POS (-10,9)*{}="p2"
  \POS (3,4)*{}="p3"
  \POS (-23,28)*{}="iL1"
  \POS (15,50)*{}="iL2"
  \POS (25,24)*{}="iK1"
  \POS (28,23)*{1}="rootlabel"
  \POS (15,10)*{}="iK2"
  \POS (-13,-14)*{}="in"
  \POS (-15.5,15.6)*{}="oRA"
  \POS (-2.9,25.1)*{}="oRB"
  \POS (14,32)*{}="oRD"
  \POS (7.7,25.3)*{}="oRE"
  \POS (-3.5,16.3)*{}="oRF"
  \POS (-13,-2)*+[o][F-]{E}="lower"
  \POS (-27,4)*{\scriptscriptstyle t_1}
  \POS (5.7,4)*{\scriptscriptstyle t_3}
  \ar@{--} "tl";"tr"
  \ar@{--} "tr";"br"
  \ar@{--} "br";"bl"
  \ar@{--} "bl";"tl"
  \ar@{-} "lower";"p1"
  \ar@{-} "lower";"p3"
  \ar@{->} "L1";"RA"
  \ar@{->} "L1";"RB"
  \ar@{->} "L2";"RB"
  \ar@{->} "K1";"RD"
  \ar@{->} "K1";"RE"
  \ar@{->} "K2";"RE"
  \ar@{->} "K2";"RF"
  \ar@{->} "iL1";"L1"
  \ar@{->} "iL2";"L2"
  \ar@{->} "iK1";"K1"
  \ar@{->} "iK2";"K2"
  \ar@{->} "RA";"oRA"
  \ar@{->} "RB";"oRB"
  \ar@{->} "RD";"oRD"
  \ar@{->} "RE";"oRE"
  \ar@{->} "RF";"oRF"
  \ar@{->} "in";"lower"
  \ar@{->} "p1";"RA"
  \ar@{->} "p3";"RF"
  \ar@{->} "L2";"RD"
\endxy$}}}}

Fix a marked pair, put $K=\bfX'_i$, $L=\bfY'_j$, and choose roots
$KE_X,E_YL$, distinguishing the two occurrences of $E$ by subscripts.
The pairing of Proposition~{\ref{6: prop on Lie bracket in SBr}}
gives the local maps shown inside the dashed frames
$$
 A=(\id\otimes E_X)E_Y,
 \ \ \ \ \ B=(E_Y\otimes\id)E_X.
$$ 
which satisfy  $A-B=-E_{13}$.
Let $\Gamma$ denote the fixed outside attachment in the second
graph of \eqref{6: second X to Y}, relabelled for this marked pair.
For $K=K_1K_2$, $L=L_1L_2$, with root at input $1$, we obtain
$$
 \underbrace{\EERightContextA{40mm}}_{\Gamma(A)}
 \; -\;
 \underbrace{\EERightContextB{40mm}}_{\Gamma(B)}
 \; =\; -\underbrace{\EERightContextUnit{40mm}}_{\Gamma_R(E_{13})}.
$$
The unit on the middle output $t_2$ removes its adjacent black vertex:
$$
 \EERightContextUnit{40mm}
 \quad=\quad
 \underbrace{\EERightContextContracted{40mm}}_{M_5(K_1K_2EL_1L_2)}.
$$
The same contraction along longer $K$- and $L$-chains gives
$-\cM_N(KEL)$ after cyclic summation.

\sip

The left contraction in Proposition~{\ref{6: prop on Lie bracket in SBr}}
uses the root $LE_Y$ and gives $+\cM_N(KLE)$.
When we cyclically rotate $E_YL$ into the position $LE_Y$, we get the sign $(-1)^{q-1}$.
 Moving $E_Y$ past $L$ contributes the Koszul factor $(-1)^{|E_Y||L|}=1$, since $|E_Y|=0$.
Including the global factor from \eqref{2: Lie_cyc bracket on A},
the marked pair contributes
\Beq\label{6: rooted EE contribution}
 (-1)^{(p-1)|\bfY|}
 \Bigl((-1)^{q-1}\cM_N(KLE)-\cM_N(KEL)\Bigr).
\Eeq
The rotations $P_iEQ_i\mapsto Q_iP_iE$, $R_jES_j\mapsto ES_jR_j$
have respective coefficients
\[
 (-1)^{i(p-1)+|P_i||Q_i|},
 \qquad
 (-1)^{(j-1)(q-1)+|R_j||S_j|}.
\]
Multiplying by these coefficients and summing over the labelled
marked pairs proves \eqref{6: explicit EE sum}.
\end{proof}

\mip

{\Large
\section{\bf Proof of the Main Theorem}
\label{7: Section-proof}
}

\sip

\subsection{An outline}
As before,  we abbreviate $\cM_p(X_1,\ldots,X_p)$ to  $\cM_p(\bfX)$, where  $\bfX:=X_1\cdots X_p$ is a cyclic word  of double derivations, $X_i\in \{D,E\}$.
To prove the theorem, we have to find a family of brackets $\{\be_m\}_{m\geq 2}$,  special for $m\geq 3$, which, by \eqref{2: d mu_n eqn}, satisfy  the equations
\Beq\label{7:MC for m geq 2}
 d_{\Hom}\beta_m+\frac12
 \sum_{\substack{r+s=m+1\\r,s\geq2}}
 [\beta_r,\beta_s]_\cyc=0\qquad(m\geq2).
\Eeq
Every
operation $\beta_m$ must have internal degree $|\beta_m|=2-m$ and
external degree $\|\beta_m\|=2$. Consequently the (degree $-1$) Lie bracket is
symmetric on pairs of these operations. The initial operation 
$$
\be_2: \hA \ot \hA \lon \hA \ot \hA
$$
 is fixed by the condition that it equals the straightforward  extension (\ref{5: be_2}) to $\hA$   of the given double quasi-Poisson bracket $\{\!\{ - ,-\}\!\}$ on $A$.

\sip

We use two results from the preceding section. First,
Proposition~{\ref{6: Prop on d versis delta}} gives
$$
 d_{\Hom}\cM_p(\bfX)=\cM_p(\delta 
 \bfX), 
 \ \ \ \ \delta D=-E,\quad\delta E=0,
$$
where $\delta$ has internal degree one and acts by the graded
Leibniz rule on strings. Second, Corollary~{\ref{6: corollary explicit EE bracket}}
computes a bracket by its marked $(E,E)$ pairs. This is all we need to finish the proof of the Main Theorem.

\sip

The main equations  \eqref{7:MC for m geq 2} involve  Lie brackets with the double bracket $\be_2$. Our first step is to show  that $\be_2$ commutes with {\it any} special $p$-bracket,  so that among the bracket terms only $\frac12[\be_2,\be_2]_\cyc$ involves $\be_2$.
This important result follows from the observation (proven  below) that our key double derivations $E$ and $D$ are {\it compatible with the double bracket $\be_2$}\, in the sense discussed in the next subsection.

\subsection{On double derivations compatible with a double bracket}\label{7: subsec on double derivations compatible with a double bracket}
Let $B$ be a graded unital associative algebra, let
$b:B^{\otimes2}\to B^{\otimes2}$ be a double bracket of degree zero,
and let $X:B\to B^{\otimes2}$ be a homogeneous associative double
derivation of degree $q$. All bimodule actions are outer. As in (\ref{2: tau_n^A})
we denote
$$
\Ba{rccc}
\tau^B_2: & B^{\ot 2} &\lon & B^{\ot 2} \\
       & b_1\ot b_2 & \lon & (-1)^{|b_1||b_2|}b_2\ot b_{1}
\Ea
$$ 
and  set $\tau^B_{12}=\tau_2^B\otimes\id$,
$\tau^B_{23}=
\id\otimes\tau^B_2$, and
$\tau^B_3=\tau^B_{12}\tau^B_{23}$.

\sip
We call a double derivation $X$ \emph{$b$-compatible} if
\Beq\label{7: compatibility}
 \underbrace{(X\otimes\id)b}_{=:C_0(X)}
 =\underbrace{\tau^B_{23}(b\otimes\id)
                  \tau^B_{23}(X\otimes\id)}_{=:C_1(X)}
    +\underbrace{(\id\otimes b)
                  \tau^B_{12}(\id\otimes X)}_{=:C_2(X)}.
\Eeq
This is an equality of maps $B^{\ot 2}\to B^{\ot 3}$.
Graded skew-symmetry of $b$ gives the equivalent second-output identity
$$
 (\id\otimes X)b
 =\tau^B_{12}(\id\otimes b)(X\otimes\id)
  +(b\otimes\id)(\id\otimes X).
$$
It is useful to have a pictorial incarnation of the above {\it compatibility}\, condition
by representing the double bracket $b$  and the derivation $X$ as the following ribbon corollas
(cf.\ (\ref{2: Ass and Dlie(2,2) corollas}))
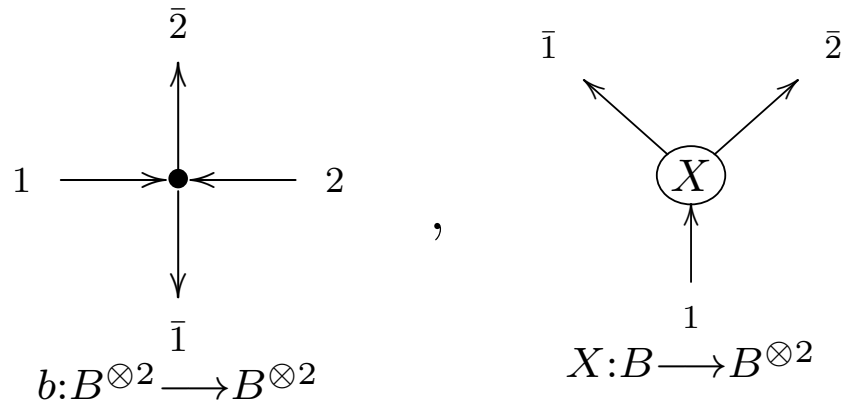
$$
\Ba{c}
\resizebox{22mm}{!}{\xy
  \POS (0,0)*{\bullet}="b"
  \POS (-9,0)*{}="i1"
  \POS (9,0)*{}="i2"
  \POS (0,9)*{}="o2"
  \POS (0,-9)*{}="o1"
  \POS (-12,0)*{\scriptstyle1}
  \POS (12,0)*{\scriptstyle2}
  \POS (0,12)*{\scriptstyle\bar2}
  \POS (0,-12)*{\scriptstyle\bar1}
  \ar@{->} "i1";"b"
  \ar@{->} "i2";"b"
  \ar@{->} "b";"o2"
  \ar@{->} "b";"o1"
\endxy}\\
\scriptstyle b:B^{\otimes2}\longrightarrow B^{\otimes2}
\Ea
\ \ \ , \ \ \ 
\Ba{c}
\resizebox{20mm}{!}{\xy
  \POS (0,0)*+[o][F-]{X}="X"
  \POS (0,-9)*{}="i"
  \POS (-9,8)*{}="o1"
  \POS (9,8)*{}="o2"
  \POS (0,-12)*{\scriptstyle1}
  \POS (-12,11)*{\scriptstyle\bar1}
  \POS (12,11)*{\scriptstyle\bar2}
  \ar@{->} "i";"X"
  \ar@{->} "X";"o1"
  \ar@{->} "X";"o2"
\endxy}\\
\scriptstyle X:B\longrightarrow B^{\otimes2}
\Ea
$$
Then the compatibility equation \eqref{7: compatibility} takes the form
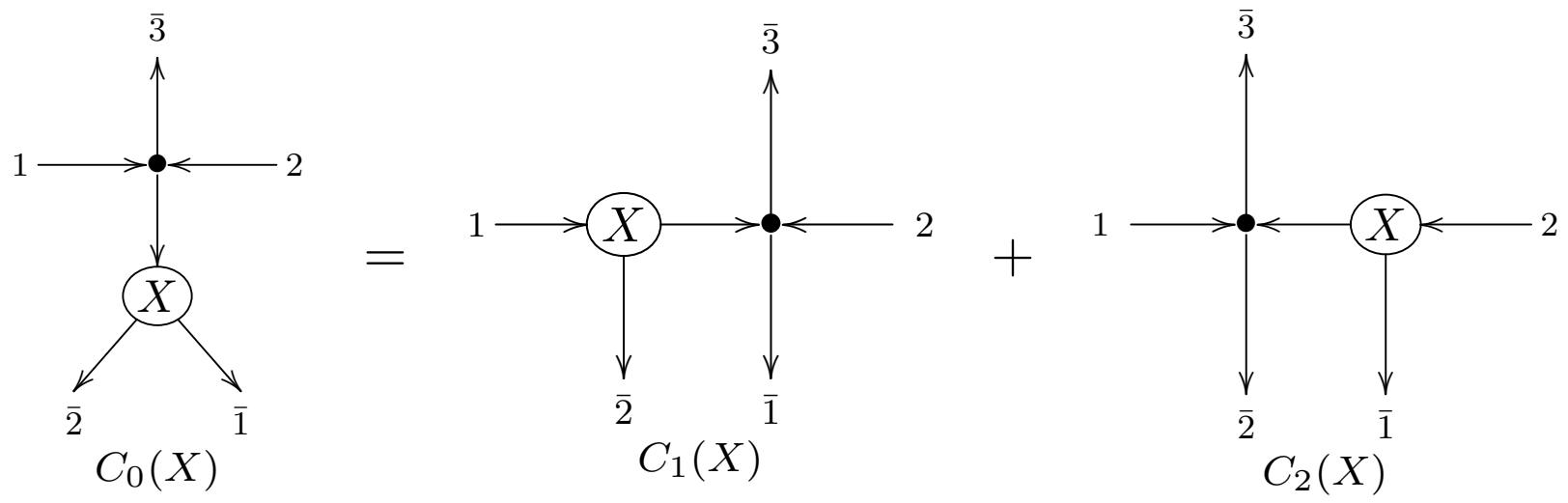
\Beq\label{7: compatibility relation}
\Ba{c}
 \resizebox{20mm}{!}{\xy
  \POS (-10,5)*{}="i1"
  \POS (0,14)*{}="o3"
  \POS (10,5)*{}="i2"
  \POS (7,-14)*{}="o1"
  \POS (-7,-14)*{}="o2"
  \POS (0,5)*{\bullet}="b"
  \POS (0,-6)*+[o][F-]{X}="X"
  \POS (-11.5,5)*{\scriptstyle1}
  \POS (11.5,5)*{\scriptstyle2}
  \POS (0,16.5)*{\scriptstyle\bar3}
  \POS (7,-16.5)*{\scriptstyle\bar1}
  \POS (-7,-16.5)*{\scriptstyle\bar2}
  \ar@{->} "i1";"b"
  \ar@{->} "i2";"b"
  \ar@{->} "b";"X"
  \ar@{->} "b";"o3"
  \ar@{->} "X";"o1"
  \ar@{->} "X";"o2"
\endxy}\\
\scriptstyle C_0(X) 
\Ea
\ = \
\Ba{c}
\resizebox{32mm}{!}{\xy
  \POS (-17,0)*{}="i1"
  \POS (4.5,12)*{}="o3"
  \POS (14,0)*{}="i2"
  \POS (4.5,-12)*{}="o1"
  \POS (-7,-12)*{}="o2"
  \POS (4.5,0)*{\bullet}="b"
  \POS (-7,0)*+[o][F-]{X}="X"
  \POS (-18.5,0)*{\scriptstyle1}
  \POS (16.5,0)*{\scriptstyle2}
  \POS (4.5,14.5)*{\scriptstyle\bar3}
  \POS (4.5,-14.5)*{\scriptstyle\bar1}
  \POS (-7,-14.5)*{\scriptstyle\bar2}
  \ar@{->} "i1";"X"
  \ar@{->} "X";"b"
  \ar@{->} "X";"o2"
  \ar@{->} "i2";"b"
  \ar@{->} "b";"o1"
  \ar@{->} "b";"o3"
\endxy}\\
\scriptstyle C_1(X)
\Ea
\ + \
\Ba{c}
\resizebox{32mm}{!}{\xy
  \POS (-14,0)*{}="i1"
  \POS (-4.5,14)*{}="o3"
  \POS (19,0)*{}="i2"
  \POS (7,-14)*{}="o1"
  \POS (-4.5,-14)*{}="o2"
  \POS (-4.5,0)*{\bullet}="b"
  \POS (7,0)*+[o][F-]{X}="X"
  \POS (-16.5,0)*{\scriptstyle1}
  \POS (20.5,0)*{\scriptstyle2}
  \POS (-4.5,16.5)*{\scriptstyle\bar3}
  \POS (7,-16.5)*{\scriptstyle\bar1}
  \POS (-4.5,-16.5)*{\scriptstyle\bar2}
  \ar@{->} "i2";"X"
  \ar@{->} "X";"b"
  \ar@{->} "X";"o1"
  \ar@{->} "i1";"b"
  \ar@{->} "b";"o2"
  \ar@{->} "b";"o3"
\endxy}\\
 \scriptstyle C_2(X)
\Ea
\Eeq

\subsubsection{\bf Checking compatibility of $\be_2$ with $D$ and $E$} Now we assume $B=\hA$ and $b=\beta_2$.  As 
$$
\beta_2(1,x)=\beta_2(x,1)=\beta_2(\eta,x)=\beta_2(x,\eta)=0\ \ \forall x\in \hA
$$ 
and $D(\eta)=1\ot 1$, $D(a)=0$ for any $a\in A$, we immediately conclude, in the notation of 
(\ref{7: compatibility relation}) that
$$
 C_0(D)(x,y)=C_1(D)(x,y)=C_2(D)(x,y)=0
 \ \ \ \ \forall\ x,y\in A\cup\{\eta\}.
$$
so that the compatibility condition between $D$ and $\beta_2$ is trivially satisfied.
Since $E(\eta)=0$, we conclude
$$
C_i(E)(x,\eta)=C_i(E)(\eta,x)=0\ \ \  (i=0,1,2)                    $$
for any $x\in \hA$.
 It remains to check the case when both inputs $a$ and $b$ belong to $A$.
Setting
$$
\beta_2(a,b)= \sum u\ot v, 
$$
we obtain
\[
\begin{aligned}
C_0(E)(a,b)&=\sum\bigl(u\otimes1\otimes v-1\otimes u\otimes v\bigr),\\
C_1(E)(a,b)&=\sum u\otimes1\otimes v,\\
C_2(E)(a,b)&=-\sum1\otimes u\otimes v.
\end{aligned}
\]
so that $C_0(E)=C_1(E)+C_2(E)$, and the compatibility of $\be_2$ and $E$ is proven.

\subsection{Proposition}\label{7: Prop on binary-central} {\it For any $p\geq 3$ and any special $p$-bracket $\cM_p(\bfX)$ one has
$$
 [\be_2,\cM_p(\bfX)]_{\cyc}=0.
$$
}

\newcommand{\BCProofRzero}[1]{\vcenter{\hbox{\resizebox{#1}{!}{\fontsize{17.28}{18}\selectfont$\xy
  \POS (-17,22)*+[o][F-]{X_{i+1}}="K1"
  \POS (17,22)*+[o][F-]{X_{i-1}}="K2"
  \POS (-17,1)*{\bullet}="m1"
  \POS (0,32)*{\bullet}="m2"
  \POS (17,1)*{\bullet}="m3"
  \POS (-29,32)*{}="k1"
  \POS (29,32)*{}="k2"
  \POS (27,-31)*{}="a"
  \POS (-27,-31)*{}="c"
  \POS (-30,1)*{}="o1"
  \POS (0,43)*{}="o2"
  \POS (30,1)*{}="o3"
  \POS (0,-47)*{}="o4"
  \POS (-19,-8)*{}="tl"
  \POS (19,-8)*{}="tr"
  \POS (19,-39)*{}="br"
  \POS (-19,-39)*{}="bl"
  \ar@{--} "tl";"tr"
  \ar@{--} "tr";"br"
  \ar@{--} "br";"bl"
  \ar@{--} "bl";"tl"
  \ar "k1";"K1"
  \ar "k2";"K2"
  \ar "K1";"m1"
  \ar "K1";"m2"
  \ar "K2";"m2"
  \ar "K2";"m3"
  \ar "m1";"o1"
  \ar "m2";"o2"
  \ar "m3";"o3"
  \POS (0,-16)*+[o][F-]{X_i}="Q"
  \POS (0,-30)*{\bbu}="b"
  \POS (3.5,-34)*{b}
  \POS (8,-28)*{\scriptscriptstyle 1_b}
  \POS (-8,-28)*{\scriptscriptstyle 2_b}
  \ar "a";"b"
  \ar "c";"b"
  \ar "b";"Q"
  \ar "Q";"m1"
  \ar "Q";"m3"
  \ar "b";"o4"
  \POS (-33,35)*{\scriptstyle 1}
  \POS (33,35)*{\scriptstyle 2}
  \POS (31,-33)*{\scriptstyle 3}
  \POS (-31,-33)*{\scriptstyle 4}
  \POS (-34,1)*{\scriptstyle \bar 1}
  \POS (0,47)*{\scriptstyle \bar 2}
  \POS (34,1)*{\scriptstyle \bar 3}
  \POS (0,-51)*{\scriptstyle \bar 4}
\endxy$}}}}

\newcommand{\BCProofRone}[1]{\vcenter{\hbox{\resizebox{#1}{!}{\fontsize{17.28}{18}\selectfont$\xy
  \POS (-17,22)*+[o][F-]{X_{i+1}}="K1"
  \POS (17,22)*+[o][F-]{X_{i-1}}="K2"
  \POS (-17,1)*{\bullet}="m1"
  \POS (0,32)*{\bullet}="m2"
  \POS (17,1)*{\bullet}="m3"
  \POS (-29,32)*{}="k1"
  \POS (29,32)*{}="k2"
  \POS (27,-31)*{}="a"
  \POS (-27,-31)*{}="c"
  \POS (-30,1)*{}="o1"
  \POS (0,43)*{}="o2"
  \POS (30,1)*{}="o3"
  \POS (0,-47)*{}="o4"
  \POS (-19,-8)*{}="tl"
  \POS (19,-8)*{}="tr"
  \POS (19,-39)*{}="br"
  \POS (-19,-39)*{}="bl"
  \ar@{--} "tl";"tr"
  \ar@{--} "tr";"br"
  \ar@{--} "br";"bl"
  \ar@{--} "bl";"tl"
  \ar "k1";"K1"
  \ar "k2";"K2"
  \ar "K1";"m1"
  \ar "K1";"m2"
  \ar "K2";"m2"
  \ar "K2";"m3"
  \ar "m1";"o1"
  \ar "m2";"o2"
  \ar "m3";"o3"
  \POS (9,-23)*+[o][F-]{X_i}="Q"
  \POS (-9,-23)*{\bbu}="b"
  \POS (-4,-18)*{b}
  \POS (0,-20)*{\scriptscriptstyle 1_b}
  \POS (-18,-25)*{\scriptscriptstyle 2_b}
  \ar "a";"Q"
  \ar "c";"b"
  \ar "Q";"b"
  \ar "b";"m1"
  \ar "Q";"m3"
  \ar "b";"o4"
  \POS (-33,35)*{\scriptstyle 1}
  \POS (33,35)*{\scriptstyle 2}
  \POS (31,-33)*{\scriptstyle 3}
  \POS (-31,-33)*{\scriptstyle 4}
  \POS (-34,1)*{\scriptstyle \bar 1}
  \POS (0,47)*{\scriptstyle \bar 2}
  \POS (34,1)*{\scriptstyle \bar 3}
  \POS (0,-51)*{\scriptstyle \bar 4}
\endxy$}}}}

\newcommand{\BCProofRtwo}[1]{\vcenter{\hbox{\resizebox{#1}{!}{\fontsize{17.28}{18}\selectfont$\xy
  \POS (-17,22)*+[o][F-]{X_{i+1}}="K1"
  \POS (17,22)*+[o][F-]{X_{i-1}}="K2"
  \POS (-17,1)*{\bullet}="m1"
  \POS (0,32)*{\bullet}="m2"
  \POS (17,1)*{\bullet}="m3"
  \POS (-29,32)*{}="k1"
  \POS (29,32)*{}="k2"
  \POS (27,-31)*{}="a"
  \POS (-27,-31)*{}="c"
  \POS (-30,1)*{}="o1"
  \POS (0,43)*{}="o2"
  \POS (30,1)*{}="o3"
  \POS (0,-47)*{}="o4"
  \POS (-19,-8)*{}="tl"
  \POS (19,-8)*{}="tr"
  \POS (19,-39)*{}="br"
  \POS (-19,-39)*{}="bl"
  \ar@{--} "tl";"tr"
  \ar@{--} "tr";"br"
  \ar@{--} "br";"bl"
  \ar@{--} "bl";"tl"
  \ar "k1";"K1"
  \ar "k2";"K2"
  \ar "K1";"m1"
  \ar "K1";"m2"
  \ar "K2";"m2"
  \ar "K2";"m3"
  \ar "m1";"o1"
  \ar "m2";"o2"
  \ar "m3";"o3"
  \POS (-9,-23)*+[o][F-]{X_i}="Q"
  \POS (9,-23)*{\bbu}="b"
  \POS (4,-18)*{b}
  \POS (18,-25)*{\scriptscriptstyle 1_b}
  \POS (0,-20)*{\scriptscriptstyle 2_b}
  \ar "a";"b"
  \ar "c";"Q"
  \ar "Q";"b"
  \ar "Q";"m1"
  \ar "b";"m3"
  \ar "b";"o4"
  \POS (-33,35)*{\scriptstyle 1}
  \POS (33,35)*{\scriptstyle 2}
  \POS (31,-33)*{\scriptstyle 3}
  \POS (-31,-33)*{\scriptstyle 4}
  \POS (-34,1)*{\scriptstyle \bar 1}
  \POS (0,47)*{\scriptstyle \bar 2}
  \POS (34,1)*{\scriptstyle \bar 3}
  \POS (0,-51)*{\scriptstyle \bar 4}
\endxy$}}}}

\newcommand{\BCProofFone}[1]{\vcenter{\hbox{\resizebox{#1}{!}{\fontsize{17.28}{18}\selectfont$\xy
  \POS (-17,22)*+[o][F-]{X_{i+1}}="K1"
  \POS (17,22)*+[o][F-]{X_{i-1}}="K2"
  \POS (-17,1)*{\bullet}="m1"
  \POS (0,32)*{\bullet}="m2"
  \POS (17,1)*{\bullet}="m3"
  \POS (-29,32)*{}="k1"
  \POS (29,32)*{}="k2"
  \POS (27,-31)*{}="a"
  \POS (-27,-31)*{}="c"
  \POS (-30,1)*{}="o1"
  \POS (0,43)*{}="o2"
  \POS (30,1)*{}="o3"
  \POS (0,-47)*{}="o4"
  \POS (-19,-8)*{}="tl"
  \POS (19,-8)*{}="tr"
  \POS (19,-39)*{}="br"
  \POS (-19,-39)*{}="bl"
  \ar@{--} "tl";"tr"
  \ar@{--} "tr";"br"
  \ar@{--} "br";"bl"
  \ar@{--} "bl";"tl"
  \ar "k1";"K1"
  \ar "k2";"K2"
  \ar "K1";"m1"
  \ar "K1";"m2"
  \ar "K2";"m2"
  \ar "K2";"m3"
  \ar "m1";"o1"
  \ar "m2";"o2"
  \ar "m3";"o3"
  \POS (9,-23)*+[o][F-]{X_i}="Q"
  \POS (-9,-23)*{\bbu}="b"
  \POS (-4,-18)*{b}
  \POS (0,-20)*{\scriptscriptstyle 2_b}
  \POS (-18,-25)*{\scriptscriptstyle 1_b}
  \ar "a";"Q"
  \ar "c";"b"
  \ar "Q";"b"
  \ar "b";"m1"
  \ar "Q";"m3"
  \ar "b";"o4"
  \POS (-33,35)*{\scriptstyle 2}
  \POS (33,35)*{\scriptstyle 3}
  \POS (31,-33)*{\scriptstyle 4}
  \POS (-31,-33)*{\scriptstyle 1}
  \POS (-34,1)*{\scriptstyle \bar 2}
  \POS (0,47)*{\scriptstyle \bar 3}
  \POS (34,1)*{\scriptstyle \bar 4}
  \POS (0,-51)*{\scriptstyle \bar 1}
\endxy$}}}}

\newcommand{\BCProofFtwo}[1]{\vcenter{\hbox{\resizebox{#1}{!}{\fontsize{17.28}{18}\selectfont$\xy
  \POS (-17,22)*+[o][F-]{X_{i+1}}="K1"
  \POS (17,22)*+[o][F-]{X_{i-1}}="K2"
  \POS (-17,1)*{\bullet}="m1"
  \POS (0,32)*{\bullet}="m2"
  \POS (17,1)*{\bullet}="m3"
  \POS (-29,32)*{}="k1"
  \POS (29,32)*{}="k2"
  \POS (27,-31)*{}="a"
  \POS (-27,-31)*{}="c"
  \POS (-30,1)*{}="o1"
  \POS (0,43)*{}="o2"
  \POS (30,1)*{}="o3"
  \POS (0,-47)*{}="o4"
  \POS (-19,-8)*{}="tl"
  \POS (19,-8)*{}="tr"
  \POS (19,-39)*{}="br"
  \POS (-19,-39)*{}="bl"
  \ar@{--} "tl";"tr"
  \ar@{--} "tr";"br"
  \ar@{--} "br";"bl"
  \ar@{--} "bl";"tl"
  \ar "k1";"K1"
  \ar "k2";"K2"
  \ar "K1";"m1"
  \ar "K1";"m2"
  \ar "K2";"m2"
  \ar "K2";"m3"
  \ar "m1";"o1"
  \ar "m2";"o2"
  \ar "m3";"o3"
  \POS (-9,-23)*+[o][F-]{X_i}="Q"
  \POS (9,-23)*{\bbu}="b"
  \POS (4,-18)*{b}
  \POS (18,-25)*{\scriptscriptstyle 1_b}
  \POS (0,-20)*{\scriptscriptstyle 2_b}
  \ar "a";"b"
  \ar "c";"Q"
  \ar "Q";"b"
  \ar "Q";"m1"
  \ar "b";"m3"
  \ar "b";"o4"
  \POS (-33,35)*{\scriptstyle 3}
  \POS (33,35)*{\scriptstyle 4}
  \POS (31,-33)*{\scriptstyle 1}
  \POS (-31,-33)*{\scriptstyle 2}
  \POS (-34,1)*{\scriptstyle \bar 3}
  \POS (0,47)*{\scriptstyle \bar 4}
  \POS (34,1)*{\scriptstyle \bar 1}
  \POS (0,-51)*{\scriptstyle \bar 2}
\endxy$}}}}

\begin{proof}
The proof uses only the fact that each letter $X_i \in \{D,E\}$ in the word $\bfX$
is a double derivation which is compatible with the double bracket $\be_2$ on $\hA$, that is, each $X_i$ satisfies the compatibility condition  (\ref{7: compatibility relation}). 

\sip

If we put $g:=\cM_p(\bfX)$, then, by definition of the Lie bracket,
$$
 [\be_2,g]_{\cyc}=(-1)^{|g|}\cyc^\hA_{p+1}\bigl(
 \Comp_{2,p}(\be_2,g)-(-1)^{p-1}\Comp_{p,2}(g,\be_2)\bigr).
$$
Hence the Proposition is proven once we show
\Beq\label{7: cyc equality for beta_2 and C}
\cyc^\hA_{p+1}\bigl(
 \Comp_{2,p}(\be_2,g)\bigr)= (-1)^{p-1}\cyc^\hA_{p+1}\bigl(\Comp_{p,2}(g,\be_2)\bigr)
\Eeq
where 
$$
 \Comp_{2,p}(\be_2,g)
 =(\be_2\ot\id^{\otimes(p-1)})\circ(\id\otimes g), \ 
 \Comp_{p,2}(g,\be_2)
 =(g\ot\id)\circ (\id^{\ot^{(p-1)}}\ot \be_2).
$$

\sip

As in the proof of Lemma~{\ref{6: Lemma on [  ]_cyc of special X}}, we fix $X_i$, and write the cyclic word $\bfX$ as a rooted word $\bfX_i' X_i$ putting $X_i$ in last place using
cyclic rotation, where 
$$\bfX_i'=\underbrace{X_{i+1}\ldots X_{i-1}}_{p-1 \ \text{letters}}, \ \ \ p\geq 3.
$$
Consider the composition 
$R_0=\Comp_{p,2}(M_p(\bfX_i' X_i),\be_2)$, one output of $\be_2$ becomes the input of $X_i$, and then we apply compatibility \eqref{7: compatibility relation} inside the dashed frame  (in pictures below we assume $p=3$ for visual simplicity, for general $p$, only the unchanged chain $X_{i+1}\ldots X_{i-1}$ becomes longer),
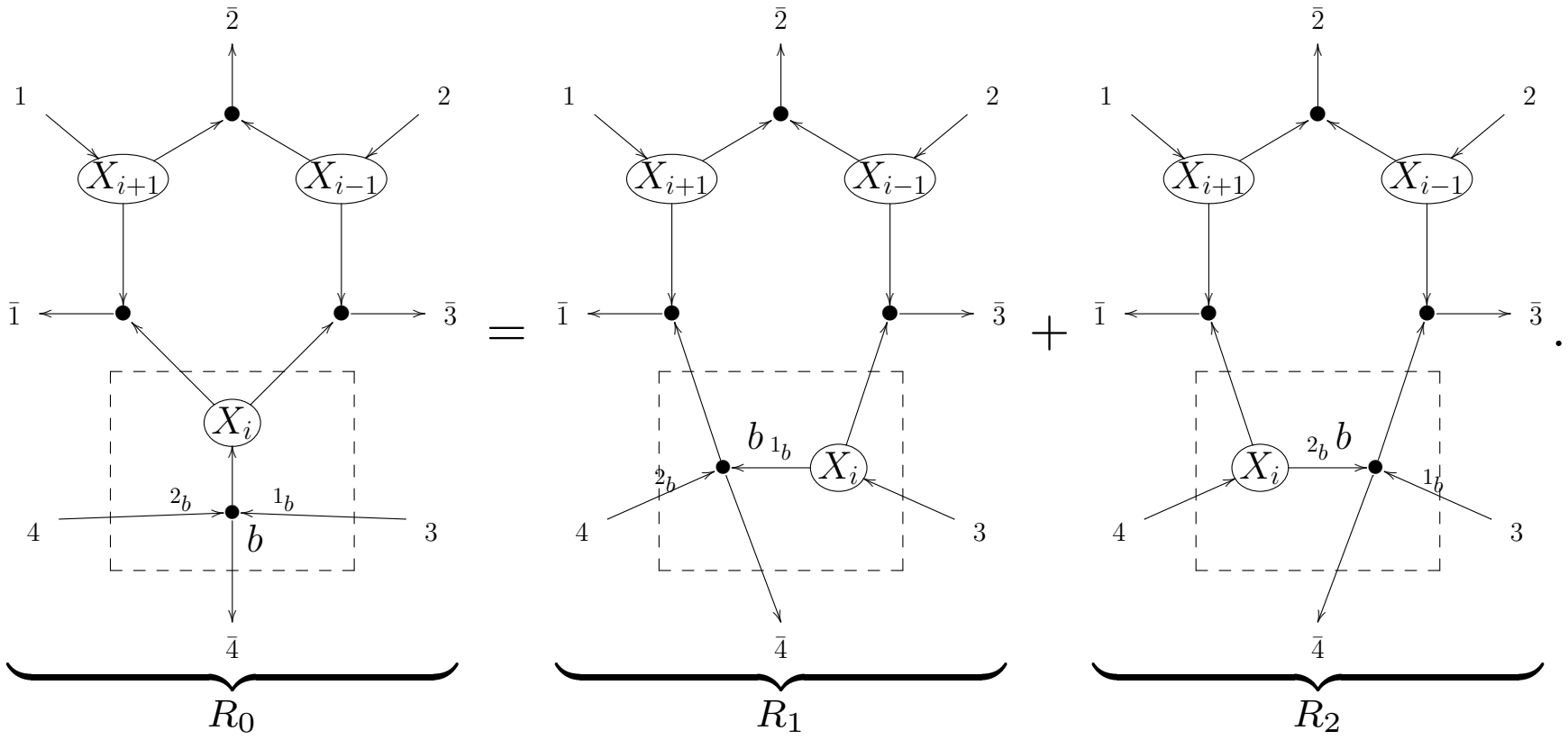
\Beq\label{7: attached compatibility}
 \underbrace{\BCProofRzero{33mm}}_{R_0}
 \;=\;
 \underbrace{\BCProofRone{33mm}}_{R_1}
 \;+\;
 \underbrace{\BCProofRtwo{33mm}}_{R_2}.
\Eeq
Consider next the forward insertion $F_0=\Comp_{2,p}(\beta_2,M_p(X_i\bfX_i'))$  given pictorially by
$$
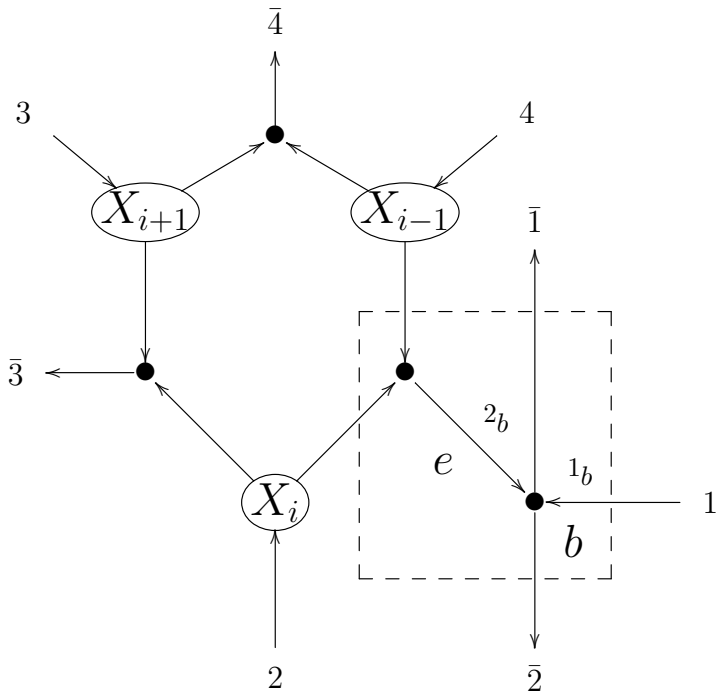
\resizebox{47mm}{!}{\fontsize{17.28}{18}\selectfont \xy
  \POS (-17,22)*+[o][F-]{X_{i+1}}="K1"
  \POS (17,22)*+[o][F-]{X_{i-1}}="K2"
  \POS (0,-16)*+[o][F-]{X_i}="Q"
  \POS (-17,1)*{\bullet}="m3"
  \POS (0,32)*{\bullet}="m4"
  \POS (17,1)*{\bullet}="m"
  \POS (34,-16)*{\bullet}="b"
  \POS (39,-21)*{b}
  \POS (11,9)*{}="tl"
  \POS (44,9)*{}="tr"
  \POS (44,-26)*{}="br"
  \POS (11,-26)*{}="bl"
  \ar@{--} "tl";"tr"
  \ar@{--} "tr";"br"
  \ar@{--} "br";"bl"
  \ar@{--} "bl";"tl"
  \POS (53,-16)*{}="a"
  \POS (0,-35)*{}="c"
  \POS (-29,32)*{}="k1"
  \POS (29,32)*{}="k2"
  \ar "a";"b"
  \ar "c";"Q"
  \ar "k1";"K1"
  \ar "k2";"K2"
  \ar "Q";"m3"
  \ar "K1";"m3"
  \ar "K1";"m4"
  \ar "K2";"m4"
  \ar "K2";"m"
  \ar "Q";"m"
  \ar "m";"b"
  \POS (22,-11)*{e}
  \POS (29,-5)*{\scriptscriptstyle 2_b}
  \POS (40,-12)*{\scriptscriptstyle 1_b}
  \POS (34,17)*{}="o1"
  \POS (34,-35)*{}="o2"
  \POS (-30,1)*{}="o3"
  \POS (0,43)*{}="o4"
  \ar "b";"o1"
  \ar "b";"o2"
  \ar "m3";"o3"
  \ar "m4";"o4"
  \POS (57,-16)*{\scriptstyle 1}
  \POS (0,-39)*{\scriptstyle 2}
  \POS (-33,35)*{\scriptstyle 3}
  \POS (33,35)*{\scriptstyle 4}
  \POS (34,21)*{\scriptstyle\bar1}
  \POS (34,-39)*{\scriptstyle\bar2}
  \POS (-34,1)*{\scriptstyle\bar3}
  \POS (0,47)*{\scriptstyle\bar4}
\endxy}
$$
and apply the Leibniz rule to $e$ (see the second relation in
(\ref{3: DPois relations in graphs})). Its branch acting on $X_i''$
is $F_2$ below. The branch $F_1$ acting on $X_i'$ comes from the
adjacent rooted insertion
$\Comp_{2,p}(\be_2,M_p(\bfX_i'X_i))$.
For the fixed marked letter $X_i$, these two selected branches are
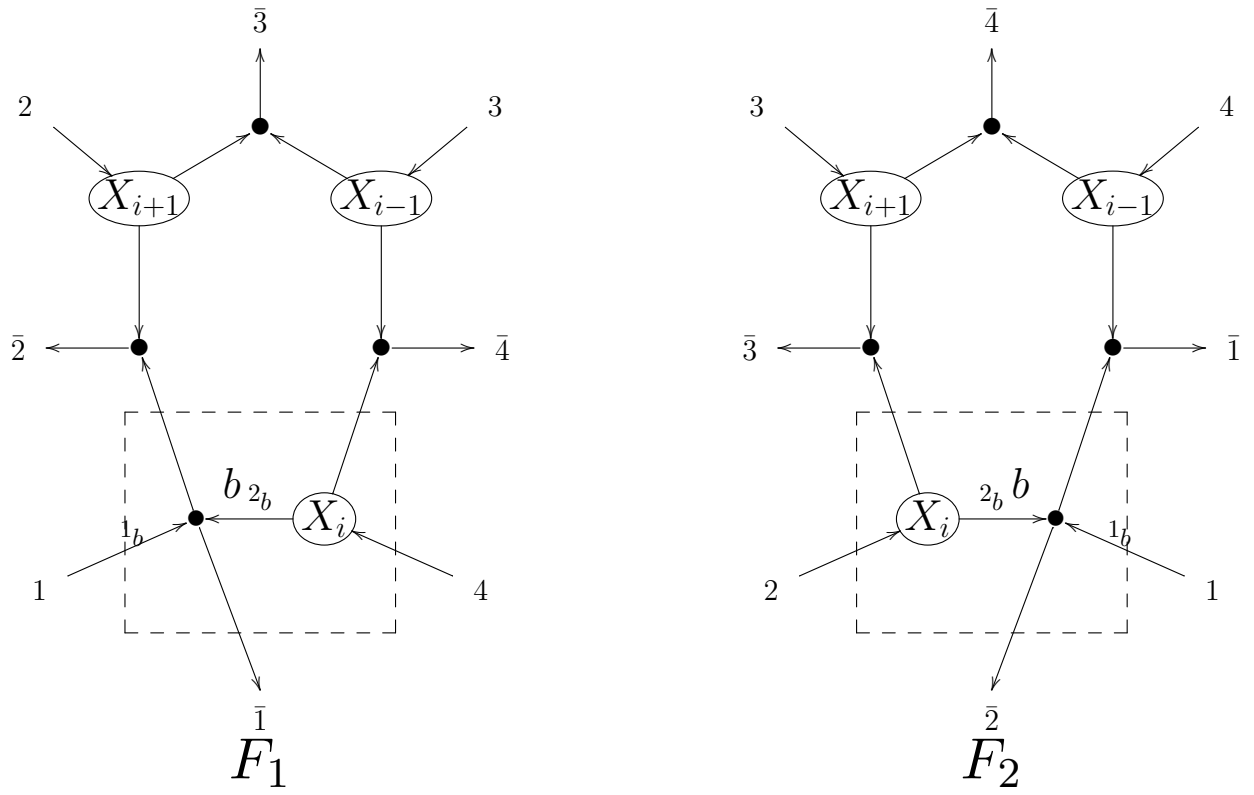
\Beq\label{7: forward branch pictures}
 \begin{array}{c@{\qquad\qquad}c}
  \BCProofFone{33mm}&\BCProofFtwo{33mm}\\[3pt]
  F_1&F_2
 \end{array}
\Eeq
 They are precisely the two graphs on the right of
\eqref{7: attached compatibility}, with the roots moved.
It is now clear that after the cyclic (skew)symmetrization we get the equality
(\ref{7: cyc equality for beta_2 and C}) which proves the Proposition.
\end{proof}

\subsubsection{\bf Remark}
The above Proposition implies that the series of equations (\ref{7:MC for m geq 2}) we want to solve for $m\geq 3$ contains $\be_2$ only in the form $\frac12[\be_2,\be_2]_{cyc}$ as the second summand in the case $m=3$. By the very definition of a quasi-Poisson structure (\ref{4: quasi-P eqn in terms of cM_3}), that summand  is equal to the {\it universal}\, special bracket $\frac{\tau}{12} \cM_3(E,E,E)$ on $\hA$, {\it universal}\, in the sense that $\cM_3(E,E,E)$ has one and the same form for any given quasi-Poisson algebra $A$. Thus all the higher operations $\{\be_m\}_{m\geq 3}$ we shall construct below  by solving the main equations (\ref{7:MC for m geq 2})  must have one and the same form for any initial double quasi-Poisson algebra $A$. Our construction  is universal.

\subsection{The initial steps (cf.\ \S {\ref{5: subsec on initial step be_3}})}\label{7: initial steps}
By Lemma {\ref{5:  Lemma dbe_2=0}}, the $m=2$ equation in (\ref{7:MC for m geq 2})
is satisfied,
$$
d_{\Hom}\be_2=0.
$$
The next equation, for $m=3$, reads
$$
d_{\Hom}\be_3= -\frac{1}{2}[\be_2,\be_2]_\cyc =-\frac{\tau}{12} \cM_3(E,E,E).
$$
By Proposition {\ref{6: Prop on d versis delta}} it is solved immediately by
$$
\beta_3=\frac{\tau}{12}\cM_3(\SD,E,E).
$$
The next $m=4$ equation reads 
$$
d_{\Hom}\be_4= - [\be_2,\be_3]_\cyc\equiv 0.
$$
So $\be_4=0$ is a solution. From now on we continue solving the main equations (\ref{7:MC for m geq 2}) under the assumption that all $\be_{2n}=0$, $n\geq 2$.
The next $m=5$ equation reads 
$$
d_{\Hom}\be_5= - \frac12[\be_3,\be_3]_\cyc \equiv 
-\frac{\tau^2}{144}
\left(
\mathcal M_5(DDEEE)+\mathcal M_5(DEDEE)
\right).
$$
where we used formula (\ref{6: explicit EE sum}). Using Proposition  {\ref{6: Prop on d versis delta}}, it is not hard to see that
$$
\be_5=\frac{\tau^2}{720}
       \bigl(\cM_5(\SD,\SD,\SD,E,E)+3\cM_5(\SD,\SD,E,\SD,E)\bigr)
$$
solves the required equation.

\subsection{The general case} A special bracket 
$$
\cM_{2n+1}(X_1X_2...X_{2n+1}). \ \ \ X_i\in \{D,E\},
$$
of degree $2-(2n+1)=1-2n$ must contain precisely two letters $E$. Hence we can look for solutions of (\ref{7:MC for m geq 2}) with $m=2n+1\geq 3$
using the following ansatz 
\Beq\label{7 ansatzs be_2n+1}
\be_{2n+1}=\sum_{k=0}^{n-1} \lambda_{n,k}\cM_{2n+1}\bigl(\SD^{2n-1-k}E\SD^{k}E\bigr)
\Eeq
for some numbers $\lambda_{n,k}\in \K$.

\sip

If $p+q$ and $s+t$ are odd integers, then formula (\ref{6: rooted EE contribution})
gives (with $N=p+q+s+t+3$)
$$
\begin{aligned}
&\bigl[
\mathcal M_{p+q+2}(D^pED^qE),
\mathcal M_{s+t+2}(D^sED^tE)
\bigr]_{\mathrm{cyc}}\\
={}&  \cM_{N}(D^pED^{q+s}E D^tE) +  \cM_{N}(D^pED^{q+t}E D^sE)  + \cM_{N}(D^qED^{p+s}E D^t E)\\ 
& +  \cM_{N}(D^qED^{t+p}E D^sE) +  \cM_{N}(D^sED^{t+p}E D^qE) + \cM_{N}(D^sED^{t+q}E D^pE)\\                         
&+ \cM_{N}(D^tED^{s+p}E D^qE) +\cM_{N}(D^tED^{s+q}E D^pE).\\
\end{aligned}
$$
Indeed, all root coefficients are $+1$.

\sip

Consider a formal derivation $H$ of degree $-1$ which acts on cyclic operations by
$$
H \Bigl(\cM_{2n+1}(X_1X_2...X_{2n+1})\Bigr)= \sum_{i=1}^{2n+1} (-1)^{|X_1|+...+|X_{i-1}}\cM_{2n+1}(X_1X_2...H(X_i)...X_{2n+1})
$$
with
$$
H(D)=0, \ \ \  \ H(E)= -D.
$$
It is easy to see that
$$
{(d_{\Hom}H+Hd_{\Hom})\cM_{2n+1}}(X_1X_2...X_{2n+1})=(2n+1)  \cM_{2n+1}(X_1X_2...X_{2n+1}),
$$
and that
$$ 
H\Bigl(\cM_{2n+1}\bigl(\SD^{2n-1-k}E\SD^{k}E\bigr)\Bigr)=0\ \ \ \forall n\geq 1, k\in \{0,...,n-1\}. 
$$
Applying $H$ to the above Lie bracket, we obtain the identity
$$
\begin{aligned}
&H\Bigl[
\mathcal M_{p+q+2}(D^pED^qE),
\mathcal M_{s+t+2}(D^sED^tE)
\Bigr]_{\mathrm{cyc}}
\\[2pt]
&=-2\Bigl(
 \mathcal M_N(D^{p+s+1}ED^{q+t}E)
+\mathcal M_N(D^{p+t+1}ED^{q+s}E)
\\[-1pt]
&\hspace{38mm}
+\mathcal M_N(D^{q+s+1}ED^{p+t}E)
+\mathcal M_N(D^{q+t+1}ED^{p+s}E)
\Bigr).
\end{aligned}
$$
Thus, for $n\geq 2$, a special bracket $\be_{2n+1}$ satisfies the main equation 
$$
d_{\Hom}\be_{2n+1}=-\frac{1}{2}\sum_{n=p+q\atop p,q\geq 1} \bigl[\be_{2p+1}, \be_{2q+1}\bigr]
$$
 only if
 $$
(2n+1) \be_{2n+1} = H(d_{\Hom}\be_{2n+1})= -\frac{1}{2}\sum_{n=p+q\atop p,q\geq 1} H \bigl[\be_{2p+1}, \be_{2q+1}\bigr]
 $$
Substituting into both sides of this equality the ansatz (\ref{7 ansatzs be_2n+1}), we obtain
$$
(2n+1){ \sum_{k=0}^{n-1}\lambda_{n,k}
 \cM_{2n+1}\bigl(\SD^{2n-1-k}E\SD^kE\bigr)}
= \hspace{100mm}
$$
\Beqrn          
&=& -\frac{1}{2}
\sum_{\substack{p+q=n\\p,q\geq1}}
\sum_{k=0}^{p-1}\sum_{l=0}^{q-1}
\la_{p,k}\la_{q,l}\,
H\Bigl[
 \cM_{2p+1}\bigl(\SD^{2p-1-k}E\SD^kE\bigr),
 \cM_{2q+1}\bigl(\SD^{2q-1-l}E\SD^lE\bigr)
\Bigr]_\cyc\\
&=&
\sum_{\substack{p+q=n\\p,q\geq1}}
\sum_{k=0}^{p-1}\sum_{l=0}^{q-1}
\la_{p,k}\la_{q,l}\,
\Bigl(
 \cM_{2n+1}\bigl(\SD^{2n-1-k-l}E\SD^{k+l}E\bigr)
 +\cM_{2n+1}\bigl(\SD^{2n-2-k-l}E\SD^{k+l+1}E\bigr)\\
&&
+\cM_{2n+1}\bigl(\SD^{2p-k+l}E\SD^{2q-1+k-l}E\bigr)
+\cM_{2n+1}\bigl(\SD^{2p-1-k+l}E\SD^{2q+k-l}E\bigr)\Bigr)
\Bigr).
\Eeqrn
Thus, for $n\geq 2$,
\Beqr
(2n+1)\lambda_{n,i}
&=&\sum_{\substack{p+q=n\\p,q\ge1}}
\sum_{k=0}^{p-1}\sum_{l=0}^{q-1}
\lambda_{p,k}\lambda_{q,l}\Bigl(
\epsilon_{n,i}(k+l)
+\epsilon_{n,i}(k+l+1)\label{7: la_n,i}
\\
&&+\epsilon_{n,i}(2q-1+k-l)
+\epsilon_{n,i}(2q+k-l)
\Bigr)\nonumber
\Eeqr
where 
$$
\epsilon_{n,i}(r)
:=
\begin{cases}
1,&r=i\ \text{or}\ r=2n-1-i,\\
0,&\text{otherwise}.
\end{cases}.
$$
Consider a polynomial in two commuting formal variables 
\[
S_n(i):=x^{2n-1-i}y^i+x^iy^{2n-1-i},
\ \ \ \ \ 0\le i\le 2n-1.
\]
It is easy to check that
$$
\sum_{i=0}^{n-1}\epsilon_{n,i}(r)S_n(i)=S_n(r).
$$
Setting
$$
P_n(x,y):=
\sum_{i=0}^{n-1}\la_{n,i}(x^{2n-1-i}y^i + x^i y^{2n-1-i})
$$
and multiplying both sides of (\ref{7: la_n,i}) by $S_n(i)$ and summing up
over $i$ from $0$ to $n-1$, we obtain
\Beqrn
(2n+1)P_n
&=&
\sum_{\substack{p+q=n\\p,q\ge1}}
\sum_{k=0}^{p-1}\sum_{l=0}^{q-1}
\lambda_{p,k}\lambda_{q,l}\Bigl(
S_n(k+l)+S_n(k+l+1)
\\
&& \ \ \ \ \ \ \ \ \ \ \ \ 
+S_n(2q-1+k-l)+S_n(2q+k-l)
\Bigr)\\
&=&\sum_{\substack{p+q=n\\p,q\ge1}}
\sum_{k=0}^{p-1}\sum_{l=0}^{q-1}
\lambda_{p,k}\lambda_{q,l}(x+y)\bigl(x^{2p-1-k}y^k+x^ky^{2p-1-k}\bigr)\\
&&\hspace{40mm}  \times\bigl(x^{2q-1-l}y^l+x^ly^{2q-1-l}\bigr)\\
&=& 
(x+y)\sum_{\substack{p+q=n\\p,q\ge1}}
P_p(x,y)P_q(x,y).
\Eeqrn
As $
P_n(x,0)=\la_{n,0}x^{2n-1}$, 
setting $y=0$ in the above equality of polynomials, we obtain immediately
a series of conditions on the parameters $\la_{n,0}$,
\Beq\label{7: la_n,0}
(2n+1)\la_{n,0}=\sum_{p=1}^{n-1}\la_{p,0}\la_{n-p,0},\ \ \ n\geq 2,
\Eeq
with $\la_{1,0}=\frac{\tau}{12}$.
This recursion can be solved with the help of Bernoulli numbers,
\[
\la_{n,0}=\frac{(-1)^{n+1}B_{2n}}{(2n)!}\tau^n.
\]
It remains to find $\la_{n,i}$ with $i\in \{1,..., n-1\}$.
Notice that 
$$
P_1(x,y)=\la_{1,0}(x+y).
$$
Then 
$$
P_2(x,y)=\frac{1}{5}(x+y)(P_1(x,y))^2= \frac{\tau^2}{720}(x+y)^3=\la_{2,0}(x+y)^3.
$$
Assume by induction that for all $1\leq k\leq n-1$ one has
$$
P_k(x,y)=\la_{k,0}(x+y)^{2k-1}.
$$
Then using the above equality for $(2n+1)P_n$ and equation (\ref{7: la_n,0}), one concludes
that
$$
P_n(x,y)=\la_{n,0}(x+y)^{2n-1} \ \ \ \forall n\geq 1.
$$
Hence
$$
\la_{n,i}=\binom{2n-1}{i}\lambda_{n,0}=\binom{2n-1}{i}
 \frac{(-1)^{n+1}B_{2n}}{(2n)!}\tau^n
 =\binom{2n-1}{i}\frac{|B_{2n}|}{(2n)!}\tau^n.
 \ \ \ \ \  0\le i\le n-1.
$$

The preceding argument determines a unique formal candidate,
\Beq\label{7: Main eqn for be_2n+1}
\displaystyle
 \beta_{2n+1}
 =\frac{\tau^n|B_{2n}|}{(2n)!}
    \sum_{k=0}^{n-1}\binom{2n-1}{k}
       \cM_{2n+1}\bigl(\SD^{2n-1-k},E,\SD^{k},E\bigr)\ \ \  \forall n\ge1.
\Eeq

Since applying $H$ gave necessary conditions only, we must still verify the original equations (\ref{7:MC for m geq 2}) for all $m=2n+1\geq 3$ under the assumption that $\be_{2n}=0$ for all $n\geq 2$ and that $[\be_2,\be_{2n+1}]_\cyc=0$ for all $n\geq 2$.

\sip

Put
$$
\Phi_n:=
\sum_{\substack{p+q=n\\p,q\ge1}}
[\beta_{2p+1},\beta_{2q+1}]_{\mathrm{cyc}},
\ \ \ \  n\geq 2,
$$
where all $\be_{2k+1}$ in the right hand side  are given by (\ref{7: Main eqn for be_2n+1}). Our construction guarantees the equality
$$
\beta_{2n+1}=-\frac{1}{2(2n+1)}H \Phi_n
$$
for all $n\geq 2$.
Consequently, as $\Phi_n$ has arity $2n+1$, we have an implication
$$
d_{\Hom}\Phi_n=0
\quad\Longrightarrow\quad
d_{\Hom}\beta_{2n+1}
=-\frac{1}{2(2n+1)}d_{\Hom}H\Phi_n
=-\frac12\Phi_n.
$$
Thus the Main Theorem is finally proven once we show that $d_{\Hom}\Phi_n=0$ for all $n\geq 2$. We have shown in \S {\ref{7: initial steps}} that ${ d_{\Hom}\Phi_2=0}$ (in fact, we have shown a stronger statement: $\Phi_2$ is $d_{\Hom}$-exact). Assume by induction that for some $N\geq 3$ we have
$$
d_{\Hom}\Phi_n=0
$$
for every \(2\le n<N\). By the above implication, all the corresponding lower equations
$$
d_{\Hom}\beta_{2n+1} +\frac12\sum_{\substack{p+q=n\\p,q\ge1}}
[\beta_{2p+1},\beta_{2q+1}]_{\mathrm{cyc}}=0
$$
hold true for all $n$ in that range. Recall also the initial equation
\[
d_{\Hom}\beta_3=-\frac12 [\be_2,\be_2]=:- C,
\]
where $C$ was shown earlier to be central in the Lie algebra of special brackets.
Then
\Beqrn
d_{\Hom}\Phi_N &=& 2\sum_{\substack{p+q=N\\p,q\ge1}} [d_{\Hom}\beta_{2p+1},\beta_{2q+1}]_{\mathrm{cyc}}\\
&=&
-2[C,\beta_{2N-1}]_{\mathrm{cyc}}
-
\sum_{\substack{a+b+c=N\\a,b,c\ge1}}
\bigl[
[\beta_{2a+1},\beta_{2b+1}]_{\mathrm{cyc}},
\beta_{2c+1}
\bigr]_{\mathrm{cyc}}
=0.
\Eeqrn
The first term vanishes by centrality. The triple sum vanishes by graded Jacobi: summing over all ordered triples allows us to group its terms into the three cyclically permuted Jacobi terms, with the same signs.

\sip

 Therefore the displayed formula (\ref{7: Main eqn for be_2n+1}) solves all the required equations, and the
Main Theorem is proved.

\bip

{\Large
\section{\bf From double quasi-Poisson structures to graded Poisson structures on representation spaces}
\label{8: section on Me}
\label{rep:section}
}

\mip

\subsection{Reminder: representation spaces and induced brackets}
\label{8: subsec reminder on A_N} Let $(A,d)$ be a dg unital associative $\K$-algebra. For each $N\geq 1$,
there is \cite{VdB} an associated  {\it dg commutative}\, algebra $A_N$  
generated by symbols $a_{ij}$, $1\leq i,j\leq N$, linearly in
$a\in A$, subject to the conditions: $|a_{ij}|=|a|$ and 
$$
 (ab)_{ij}=\sum_{k=1}^N a_{ik}b_{kj},\qquad
 1_{ij}=\delta_{ij}.
$$
Its differential $d_N$  is given by
$
d_N(a_{ij}):= (da)_{ij}.
$
There is a universal representation
$$
\rho_N:A\to\mathrm{Mat}_N(A_N), \ \ \ \  a\mapsto\sa=(a_{ij}).
$$
The group $\GL_N(\K)$ acts on $A_N$ by algebra automorphisms,
$$
g\cdot a_{ij} =\sum_{k,l=1}^N (g^{-1})_{i,k} a_{kl} g_{l,j}, \ \ \ \ i, j\in\{1, 2, . . . , N\},
$$
for all $g =(g_{k,l})\in \GL_N(\K)$ and $a\in A$. This action induces an action of the Lie algebra $\fg\fl_N(\K)$ on $A_N$ by derivations,
\Beq\label{8: iota action of gl_N}
\Ba{rccc}
 \iota_N: & \mathfrak{gl}_N(\K) &\lon &{\Der}(A_N)\\
 & \se &\lon &   \iota_N(\se): \sa \rar  [\sa,\se].
 \Ea
\Eeq

Every double bracket $b_2=\{\!\{-,-\}\!\}$ on $A$ induces \cite{VdB} an associated graded skew-symmetric $\GL_N(\K)$-invariant biderivation $\nu_2\equiv \{-,-\}$ of
$A_N$ given on the generators by
\Beq\label{8: pi on A_N from double bracket}
\{a_{ij},b_{uv}\}
 =\sum\{\!\{a,b\}\!\}'_{uj}\{\!\{a,b\}\!\}''_{iv},
\Eeq
If  $b_2$ is double Poisson, then  $\nu_2$ is Poisson \cite[Propositions~7.5.1--7.5.2]{VdB}.
If $b_2$ is double quasi-Poisson with parameter $\tau$ as in
\eqref{4: quasi-double P eq}, then $\nu_2$ is an ordinary quasi-Poisson
bracket for the $\mathfrak g=\mathfrak{gl}_N(\K)$-action, that is,  $\{-,-\}$ satisfies, for any $f,g,h\in A_N$, the equation \cite[Proposition~7.12.1 and Theorem~7.12.2]{VdB}
$$
\begin{aligned}
 &\{f,\{g,h\}\}
 +(-1)^{|h|(|f|+|g|)}\{h,\{f,g\}\}
 +(-1)^{|f|(|g|+|h|)}\{g,\{h,f\}\}\\
 &\hspace{22mm}=\frac{\tau}{4}\,\iota_N^{\wedge 3}(\phi^{\text{Cartan}}_{\fg\fl_N(\K)})(f\otimes g\otimes h).
\end{aligned}
$$
The  Cartan trivector \cite{AKSM} of the quadratic Lie algebra
$\fg\fl_N(\K)$, equipped with the trace pairing $\langle X,Y\rangle=\operatorname{tr}(XY)$, is given explicitly by
$$
 \phi_{\fg\fl_N(\K)}^{\text{Cartan}}=-\frac13\sum_{i,j,k=1}^N
 \se_{ij}\wedge \se_{jk}\wedge \se_{ki} \, ,
$$
where $\se_{ij}$ form the basis of matrix units  in $\fg\fl_N(\K)$.

\subsection{Transform of the Lie algebra $\Br(A)$ of $m$-brackets} Let $b_m\in\Br_m(A)$ be a homogeneous $m$-bracket, i.e.\ it has
the cyclic skew-symmetry and double Leibniz property of Section~3.
 Write
$
b_m(a_1,\ldots,a_m)=\sum_\al b_\al^{(1)}\otimes\cdots\otimes b_\al^{(m)}
$
and set 
$$ 
 B_m\bigl((a_1)_{i_1j_1},\ldots,(a_m)_{i_mj_m}\bigr)
 :=\sum_\al (b_\al^{(1)})_{i_mj_1}(b_\al^{(2)})_{i_1j_2}
                  \cdots(b_\al^{(m)})_{i_{m-1}j_m}.
$$
This formula extends uniquely to a linear map
$$
 B_m: A_N^{\ot m} \lon A_N, \ \ \ \ |B_m|=|b_m|,
$$
 which is a derivation of $A_N$ in each input. Finally we define the {\it transform}\, of the $m$-bracket $b_m$
 as the linear map
 \Beq\label{8: rho_N(b_m)}
 \rho_N(b_m)=: \frac1m\mathrm{Alt}_{\bS_m}(B_m): \wedge^m A_N \lon A_N
 \Eeq
which is a derivation of $A_N$ in each input. Here $\mathrm{Alt}$ is the standard (unnormalized) graded alternating sum over permutations in $\bS_m$ (equivalently, one obtains the graded alternating
sum over cyclic cosets $S_m/\Z_m$, as $b_m$ is cyclically (skew-)invariant). For $m=2$, this is exactly \eqref{8: pi on A_N from double bracket}.

\sip

The above formulae give us a degree zero linear map of graded vector spaces
$$
\rho_N: \Br(A)=
\bigoplus_{m\ge1}\operatorname{Br}_m(A)[-m]
\lon \caL(A_N)=
\bigoplus_{m\ge1}
\Hom_{\K}
\left(\wedge^m A_N,A_N\right)[-m].
$$
The left hand side is a degree $-1$ Lie algebra with Lie bracket $[\ ,\ ]_\cyc$ given by (\ref{2: Lie_cyc bracket on A}), the right hand side is a degree $-1$ Lie algebra with respect to the Schouten bracket $[\ ,\ ]_\sS$
given, for homogeneous maps $f,g$ of arities $p,q$, respectively, by
$$
[f,g]_\sS
=
f\circ g
-
(-1)^{(|f|+p-1)(|g|+q-1)}
g\circ f.
$$
where
$$
f\circ g
:=
(-1)^{(p-1)|g|}
\sum_{\sigma\in\operatorname{Sh}(p-1,q)}
\operatorname{sgn}(\sigma)\,
f\circ
\bigl(\mathrm{id}_{A_N}^{\ot (p-1)}\ot g\bigr)
\circ\tau_\sigma.
$$
and $\tau_\sigma$ is the standard graded permutation map
$$
\tau_\sigma(a_1\otimes\cdots\otimes a_{p+q-1})
=
(-1)^{\text{Koszul}}\,
{ a_{\sigma(1)}\otimes\cdots\otimes a_{\sigma(p+q-1)}}.
$$

 \subsubsection{\bf Proposition \cite{VdB,Y,Pr}}\label{8: Prop on rho_N as Lie morphism}
{\it The representation-space transform
\[
 \rho_N:
 \bigl(\Br(A),[\ ,\ ]_{\cyc}\bigr)
 \longrightarrow
 \bigl(\mathcal L(A_N),[\ ,\ ]_\sS\bigr)
\]
is a morphism of graded Lie algebras.
Its image lies in the Lie subalgebra
\Beq\label{8: PDer(A_N)}
\mathrm{PDer}(A_N)=
\bigoplus_{m\ge1}
\mathrm{PDer}\left(\wedge^m A_N,A_N\right)[-m].
\Eeq
of polyderivations of $A_N$.}

\sip

In particular,
if $b_2:=\{\!\{-,-\}\!\}$ is a degree zero double bracket on $A$, then
$\rho_N(b_2)$ is precisely the polyderivational bracket $\nu_2\in \Hom(\wedge^2 A_N,A_N)$ given by  formula (\ref{8: pi on A_N from double bracket}), and one has
$$
\rho_N([b_2,b_2]_\cyc )=[\nu_2,\nu_2]_\sS,
$$
so that if $b_2$ is a  double (quasi-) Poisson structure on $A$, then $\nu_2$ is an ordinary (quasi-) Poisson structure on $A_N$.

 \subsubsection{\bf Double $\Lie_\infty$ induces $\Lie_\infty$} 
Assume that the graded algebra $A$  has a {\it polyderivational}\,
$\DLie_\infty$-algebra structure, that is, $A$ is equipped with  a family of cyclically (skew-)symmetric $m$-brackets
$$
{ \{\mu_m:A^{\otimes m}\to A^{\otimes m}\}_{m\geq1},\quad \mu_1=d,\quad |\mu_m|=2-m}
$$
which satisfy the double higher Jacobi identities, and the double Leibniz rule (see \S\S {\ref{2: subsect on DLie_infty}} and  {\ref{3: subsec on deriv DLie_infty}}). Their transform gives us a collection of linear operations
$$
\{\ell_m:= \rho_N(\mu_m): \wedge^m A_N \lon A_N[2-m],\ \ \ell_1=d_N\}_{m\geq 1}
$$
which make $A_N$ into a $\Lie_\infty$-algebra \cite{VdB,Y} 
and, together
with its graded commutative multiplication, into a homotopy Poisson algebra with strict product.

\subsection{Transform of double derivations} Let 
$$
\Ba{rccc}
X: & A &\lon &  A\ot A\\
  & a  & \lon & X(a)=\sum X'(a) \ot X''(a)
\Ea
$$
be a homogeneous double derivation of a graded algebra $A$. Its {\it transform}\, $\rho_N(X)$  is defined to be the matrix
$\sX=(X_{ij})$ of {\it derivations}\, of the graded commutative algebra $A_N$ given by \cite{VdB}
\Beq\label{8: transform of double-derivation}
 X_{ij}(a_{uv})
 =\sum X(a)'_{uj}X(a)''_{iv}.
\Eeq
This construction extends to the $m$-brackets $\cM_m(X_1,X_2,...,X_m)$
on $A$ as follows (see \S 7.4 in \cite{VdB} and Lemma 5.2 in \cite{F})
\Beq\label{9: rho_N of cM_p}
 \rho_N\bigl(\cM_m(X_1\cdots X_m)\bigr)
 =\text{tr}(\sX_1\wedge\cdots\wedge\sX_m).
\Eeq
The $m$ cyclic summands in $\mathcal M_m(\bfX)$ cancel the
factor $1/m$ in \eqref{8: rho_N(b_m)}. Here the right hand side stands for the map
$$
\text{tr}(\sX_1\wedge\cdots\wedge\sX_m)
=\sum_{i_1,\ldots,i_m=1}^{N}
 (X_1)_{i_1i_2}\wedge\cdots\wedge(X_m)_{i_mi_1}: \wedge^m A_N\rar A_N
$$
Its explicit evaluation on homogeneous $f_1,\ldots,f_m\in A_N$ is given by
{
\begin{equation}\label{rep:wedge-explicit}
\begin{split}
 &\operatorname{tr}(\mathbf X_1\wedge\cdots\wedge\mathbf X_m)
       (f_1,\ldots,f_m)\\
 &\quad =
 \sum_{i_1,\ldots,i_m=1}^{N}\ \sum_{\sigma\in S_m}
 (-1)^{|\sigma|+\epsilon_\sigma+\kappa_\sigma}
 (X_1)_{i_1i_2}(f_{\sigma(1)})\cdots
 (X_m)_{i_mi_1}(f_{\sigma(m)}),
\end{split}
\end{equation}
where $|\sigma|$ denotes the parity of $\sigma$ and
\[
 \epsilon_\sigma=
 \sum_{\substack{r<s\\\sigma(r)>\sigma(s)}}
 |f_{\sigma(r)}|\,|f_{\sigma(s)}|,
 \qquad
 \kappa_\sigma=\sum_{r<s}|X_s|\,|f_{\sigma(r)}|.
\]
}

\subsection{The Chevalley--Eilenberg dg algebra of a $\mathfrak{gl}_N$-action}
Let $B$ be a unital associative $\K$-algebra concentrated in degree zero, and let a finite-dimensional Lie algebra
$\mathfrak g$ act on $B$ by derivations,
i.e. via a Lie algebra homomorphism
\[
 \iota:\mathfrak g\longrightarrow\operatorname{Der}(B).
\]
Choose a basis $\{e_\alpha\}$ of $\mathfrak g$, write
$[e_\alpha,e_\beta]=\sum_\gamma C_{\alpha\beta}^{\gamma}e_\gamma$,
and denote the dual basis  of the degree shifted dual vector space $\fg^*[-1]$ by  $\theta^\alpha$; note that $|\theta^\al|=1$.

\sip

The \emph{Chevalley--Eilenberg dg algebra} of the $\fg$-action $\iota$ is the graded
associative algebra
\[
 C^\bullet(\mathfrak g,B)
 :=B\ot_\K{ \left(\odot^\bu\bigl(\mathfrak g^*[-1]\bigr)\right)} \simeq B\ot_\K \K[\theta^\al]
\]
{equipped with the differential $Q$ of degree $+1$, defined on generators by}
$$ 
 Q(b)=-\sum_\alpha\theta^\al\iota(e_\al)(b),\
       b\in B,\ \ \ \ 
 Q(\theta^\ga)=\frac12\sum_{\al,\be}
 C_{\al\be}^{\ga}\theta^\al\theta^\be,
$$ 
The Jacobi identity and the action property imply $Q^2=0$.
This complex computes the cohomology of $\fg$ with coefficients in the module $B$
$$
H^\bullet(C^\bullet(\mathfrak g,B),Q)
=
H^\bullet(\mathfrak g,B),
$$
The zero-th cohomology is the subalgebra of $\fg$-invariants
$
H^0(\mathfrak g,B)=B^{\mathfrak g}$. 
{ If $B$ is a rational locally finite $\mathrm{GL}_N$-module
(over a field of characteristic zero), complete reducibility gives
\[
H^\bullet(\mathfrak{gl}_N,B)
\simeq B^{\mathrm{GL}_N}\otimes
\Lambda(z_1,z_3,\ldots,z_{2N-1}),
\qquad |z_{2k-1}|=2k-1.
\]
This factorization requires the stated semisimplicity hypothesis and
does not hold for an arbitrary $\mathfrak{gl}_N$-module.

\subsubsection{\bf The $CE$-extension of $A_N$} Let us apply the above general construction to the algebra $A_N$ 
of \S\,{\ref{8: subsec reminder on A_N}}, with $A$ concentrated in degree zero, i.e.\ we assume from now on that $B=A_N$, $\fg=
\mathfrak{gl}_N(\K)$ and the action $\iota$ is given by (\ref{8: iota action of gl_N}). As above, write $\sa=(a_{ij})$ for the universal matrix of $a\in A$.

\sip

  If $e_{ij}$ stand for the
standard matrix units basis of $\mathfrak{gl}_N(\K)$, then
$$
 [e_{ij},e_{kl}]=\delta_{jk}e_{il}-\delta_{li}e_{kj}.
$$
Let $\theta_{ij}$ denote their dual odd generators, and let us assemble them into the matrix
$$
 \Theta=(\theta_{ij})
$$
Then we obtain a dg associative algebra
$$
\hA_N:= C^\bullet(\mathfrak{gl}_N,A_N)
 =A_N\otimes \K[\theta_{ij}],\ \ \ \ |\theta_{ij}|=1,
$$
with the differential $Q$ given on the generators by
$$
 Q(\sa)=\Theta\sa-\sa\Theta,\ \ \ \ \ 
 Q(\Theta)=\Theta^2.
$$
There is a universal representation of the dg algebra $(\hA,d)$ introduced in \S {\ref{5: subsec on def of hA}}
$$
\Ba{rccc}
\wh\rho_N: & \hA  & \lon &   \mathrm{Mat}_N(\hA_N)\\
        & a    &  \lon &   \sa=(a_{ij}) \\
        & \eta &  \lon &  \Theta=(\theta_{ij})
\Ea
$$
The map $\wh\rho_N$ respects the differentials in $\hA$ and in $\hA_N$,
$$
\wh{\rho}_N\circ d= Q \circ \wh{\rho}_N.
$$
The differential $Q$ on $\hA_N$ induces the standard Hom-complex
 differential on the space of polyderivations, 
\Beqrn
(Q_{{\Hom}}\al)(f_1,\ldots,f_m)
 &=&Q\bigl(\al(f_1,\ldots,f_m)\bigr)\\
 && -(-1)^{|\al|}\sum_{k=1}^m
 { (-1)^{|f_1|+\cdots+|f_{k-1}|}}
 \al(f_1,\ldots,Q(f_k),\ldots,f_m);
\Eeqrn
equivalently, in the Schouten Lie algebra,
$$
 Q_{\mathrm{Hom}}\al=[Q,\al]_{\sS} \ \ \ \ \ \forall \al \in \mathrm{PDer}_m(\hA_N)
$$

Recall that if $(A, \{\!\{-,-\}\!\}$ is a double quasi-Poisson algebra, then 
$\hA$ comes equipped with the double bracket $\be_2$  which is defined 
in (\ref{5: be_2}), and which satisfies the equation
$$
[\be_2,\be_2]_\cyc = \frac{\tau}{6}\cM_3(E,E,E) 
$$
In the following subsections we apply the general transfer constructions discussed in \S\S\,8.1-8.3 to the derivational $\DLie_\infty$-structure on $\hA$ described by Main Theorem {\ref{5: Main Theorem}}.


\subsection{Special brackets as matrix traces}
Recall that a homogeneous double derivation
$X:\widehat A\to\widehat A\otimes\widehat A$ induces the matrix
$\sX=(X_{ij})$ of ordinary derivations of $\wh A_N$,
determined on matrix-coordinate generators by (\ref{8: transform of double-derivation}).
For the distinguished derivations $D$ and $E$ on $\hA$, 
we have  (cf.\ \cite{VdB}),
$$
 D_{ij}=\frac{\partial}{\partial\theta_{ji}},
 \ \ \  E_{ij}=\iota(e_{ji}),\ \ \ E_{ij}(\theta_{kl})=0,  \ \ \ \ |D_{ij}|=-1,\ |E_{ij}|=0.
$$
By general formula (\ref{9: rho_N of cM_p}), we have, for any $n\geq 1$,
\Beq\label{8: nu_2n+1}
 \nu_{2n+1}:= \wh\rho_N(\beta_{2n+1})  =\frac{\tau^n|B_{2n}|}{(2n)!}
 \sum_{k=0}^{n-1}\binom{2n-1}{k}
 \operatorname{tr}\bigl(\sD^{\wedge(2n-1-k)}\wedge\sE
 \wedge\sD^{\wedge k}\wedge\sE\bigr).
\Eeq
Powers here mean the indicated matrix exterior products, not
iterates of derivations; their evaluation is \eqref{rep:wedge-explicit}.
The internal degree is $1-2n$ and the total degree is $2$.
For example,
\begin{align}
 \nu_3&=\frac{\tau}{12}\operatorname{tr}(\sD\wedge\sE\wedge\sE),
 \nonumber\\
 \nu_5&=\frac{\tau^2}{720}\operatorname{tr}
 \bigl(\sD^{\wedge3}\wedge\sE^{\wedge2}
 +3\sD^{\wedge2}\wedge\sE\wedge\sD\wedge\sE\bigr),\nonumber\\
 \nu_7&=\frac{\tau^3}{30240}\operatorname{tr}
 \bigl(\sD^{\wedge5}\wedge\sE^{\wedge2}
 +5\sD^{\wedge4}\wedge\sE\wedge\sD\wedge\sE
 +10\sD^{\wedge3}\wedge\sE\wedge\sD^{\wedge2}\wedge\sE\bigr).
 \nonumber
\end{align}
Proposition {\ref{6: Prop on d versis delta}} implies
\Beqrn
 Q_{\Hom}\text{tr}(\sD^{\wedge p}\wedge\sE\wedge\sD^{\wedge q}\wedge\sE)
 &=&-\sum_{i=0}^{p-1}(-1)^i\text{tr}\bigl(\sD^{\wedge i}\wedge\sE
\wedge\sD^{\wedge(p-1-i)}\wedge\sE\wedge\sD^{\wedge q}\wedge\sE\bigr)\\
&&-\sum_{j=0}^{q-1}(-1)^{p+j}\text{tr}\bigl(
\sD^{\wedge p}\wedge\sE\wedge\sD^{\wedge j}\wedge\sE
\wedge\sD^{\wedge(q-1-j)}\wedge\sE\bigr).
\Eeqrn
In particular, we have
$$ 
Q_{\mathrm{Hom}}\text{tr}(\sD\wedge\sE\wedge\sE)
 =-\text{tr}(\sE\wedge\sE\wedge\sE),
$$ 
so that 
$$
{ Q_\Hom\nu_3=-\frac{\tau}{12}\operatorname{tr}(\mathbf E^{\wedge3})=-\frac12[\nu_2,\nu_2]_{\mathsf S}},
$$
as expected. More generally, Corollary {\ref{5: Corollary about beta_hbar}} implies that {\it the formal power series
\Beq\label{8: nu_hbar}
{ \nu_\hbar:=Q+\hbar\nu_2+\sum_{n\geq1}\hbar^{2n}\nu_{2n+1}} \in { \mathrm{PDer}(\widehat A_N)[[\hbar]]}
\Eeq
with 
\Beq\label{8: nu_n geq 1}
{ \nu_1=Q,\qquad \nu_2:=\wh\rho_N(\be_2)}, \ \  \nu_{2n+1} =\wh\rho_N(\be_{2n+1}) 
\Eeq
is a Maurer-Cartan element,
$$
[\nu_\hbar,\nu_\hbar]_\sS=0.
$$
of the formal parameter extension $\mathrm{PDer}(\widehat A_N)[[\hbar]]$ of the Schouten Lie algebra (\ref{8: PDer(A_N)}) of polyderivations of $\widehat A_N$ (cf. \cite{Me}).} 

\sip


\subsection{A general result about ordinary quasi-Poisson algebras}
The operations (\ref{8: nu_n geq 1}) constructed above  make the graded vector space $\hA_N$ into a Poisson$_\infty$ algebra of a  special type --- the one in which the (graded commutative) multiplication remains strict, and the operations $\nu_{n\geq 1}$ induce a structure of (polyderivational) $\Lie_\infty$ algebra on $\hA_N.$   The diagram of implications which leads to 
Poisson$_\infty$-structure (\ref{8: nu_n geq 1}) on $\wh A_N$ is given by 
$$
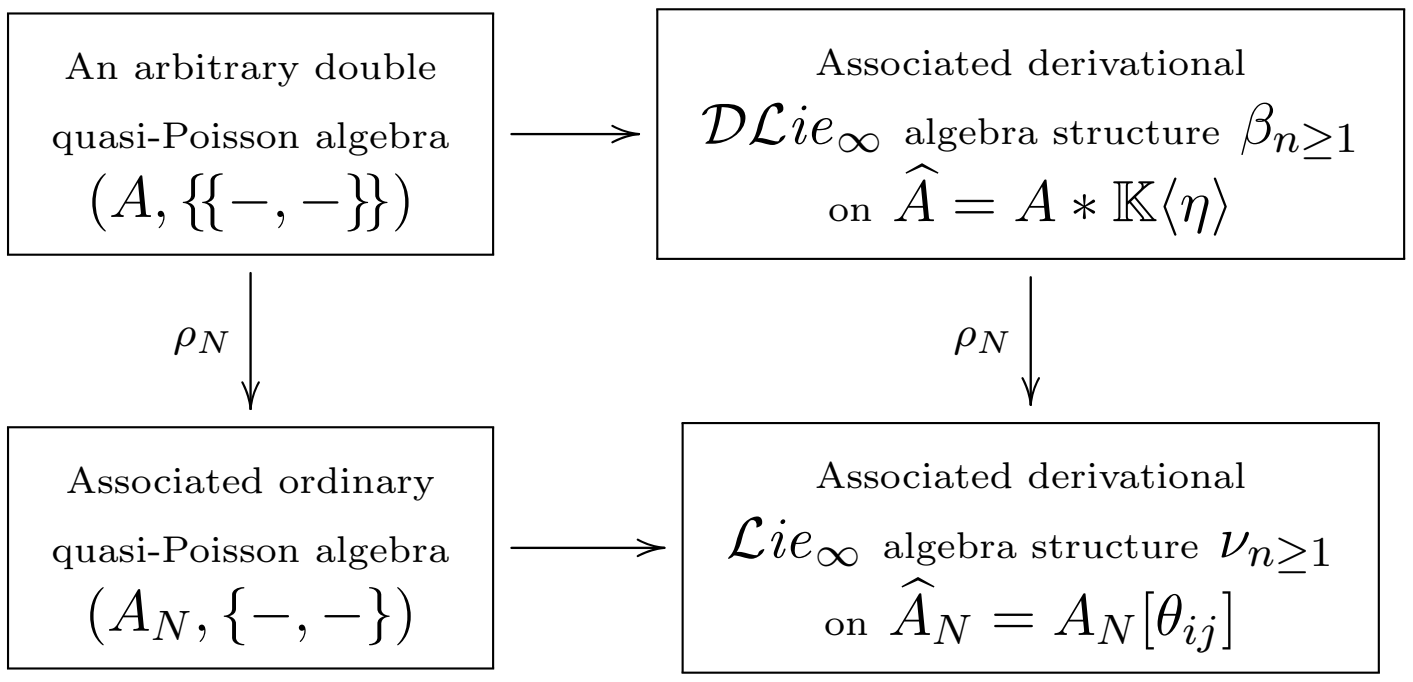
\xymatrix{
 &\boxed{ \mbox{$\Ba{c} 
  \text{\tiny An arbitrary double}\\
 \text{\tiny quasi-Poisson algebra}\\
  (A, \{\!\{-,-\}\!\})
 \Ea$}}
\ar[d]_{\rho_N}\ar[r] &
\boxed{ \mbox{$\Ba{c} 
  \text{\tiny Associated derivational}\\
 \DLie_\infty\  \text{\tiny algebra structure}\  \be_{n\geq 1} \\
\text{\tiny on}\ \hA=A*\K\langle\eta\rangle
 \Ea$}}
\ar[d]_{\rho_N}  \\
 & 
 \boxed{ \mbox{$\Ba{c} 
  \text{\tiny Associated ordinary}\\
 \text{\tiny quasi-Poisson algebra}\\
  (A_N, \{-,-\})
 \Ea$}}
  \ar[r]  & 
 \boxed{ \mbox{$\Ba{c} 
  \text{\tiny Associated derivational}\\
 \Lie_\infty\  \text{\tiny algebra structure}\  \nu_{n\geq 1} \\
\text{\tiny on}\ \hA_N=A_N[\theta_{ij}]
 \Ea$}}
 }
$$
As it stands, the bottom line association is proven above  to work only for those  quasi-Poisson $\fg\fl_N(\K)$-structures $\{- ,- \}$  on $A_N$ which are induced from some {\it double}\, quasi-Poisson $\{\!\{-,-\}\!\}$, and not {\it every}\, quasi-Poisson $\fg\fl_N(\K)$-structure $(B, \{- ,- \})$ arises in this way.

\sip

{ We claim, however, that the formula (\ref{8: nu_hbar}) applies to an arbitrary quasi-Poisson $\mathfrak{gl}_N(\K)$-algebra $(B,\{-,-\})$, i.e. we have a universal diagram.}
$$
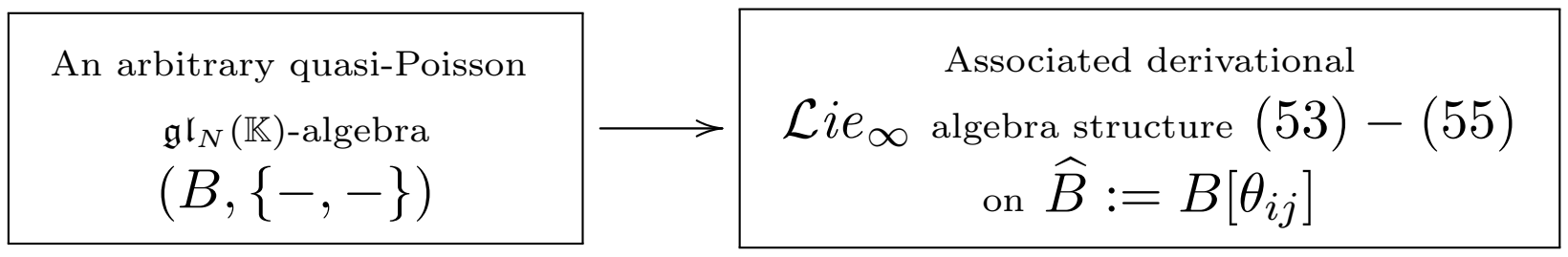
\xymatrix{
 &\boxed{ \mbox{$\Ba{c} 
  \text{\tiny An arbitrary quasi-Poisson }\\
 \text{\tiny  $\fg\fl_N(\K)$-algebra}\\
  (B, \{-,-\})
 \Ea$}}
\ar[r] &
\boxed{ \mbox{$\Ba{c} 
  \text{\tiny Associated derivational}\\
 \Lie_\infty\  \text{\tiny algebra structure}\  (\ref{8: nu_2n+1})-(\ref{8: nu_n geq 1}) \\
\text{\tiny on}\ \wh{B}:=B[\theta_{ij}]
 \Ea$}}
 }
$$

{ Indeed, let $(B,\alpha_2)$ be an ordinary quasi-Poisson $\mathfrak{gl}_N(\K)$-algebra. This means that} 
\Bi
\item[(i)] there is a morphism of Lie algebras
$$
\iota: \fg\fl_N(\K) \lon \Der(B),
$$
\item[(ii)] $B$ is a unital commutative algebra (concentrated in degree zero for simplicity of signs) equipped with a  biderivation $\al_2=\{-,-\}\in{\mathrm{PDer}_2(B)}$ such that
$$
\frac{1}{2}[\al_2,\al_2]_\sS=\frac{\tau}4\iota^{\wedge 3}\left( \phi_{\fg\fl_N(\K)}^{\text{Cartan}}\right)=-\frac{\tau}{12}\sum_{i,j,k=1}^N
 \iota(e_{ij})\wedge \iota(e_{jk})\wedge \iota(e_{ki})
$$
where $e_{ij}$ are the standard matrix units of $\fg\fl_N(\K)$;
\item[(iii)] { the biderivation $\alpha_2$ is $\mathfrak{gl}_N(\K)$-invariant, i.e.}
$$
[\iota(e), \al_2]_\sS=0,\ \ \ \ \forall e\in \fg\fl_N(\K).
$$

\Ei

Consider a dg commutative algebra 
$$
\wh B :=B[\theta_{ij}]
$$
which is the graded-commutative extension of $B$ by freely adjoined odd generators $\{\theta_{ij}\}_{i,j\in[N]}$, of degree $|\theta_{ij}|=1$.
{The differential $\widehat d$ on $\widehat B$ is defined on generators by}
\Beq\label{8: wh d}
\wh d(b):=-\sum_{i,j=1}^N \theta_{ij}\iota(e_{ij})(b), \ \  \  \wh d(\theta_{ij})=\sum_{k=1}^{N}\theta_{ik}\theta_{kj}.
\Eeq
{Extend the bracket $\alpha_2$ on $B$ to a derivational bracket}
$\mu_2$ on $\wh B$ by setting on the generators:
\Beq\label{8: mu_2}
\mu_2(b_1,b_2):=\al_2(b_1,b_2), \ \ \ { \mu_2(\theta_{ij},-):=0},
\Eeq
for all $b_1,b_2\in B$ and all $\theta_{ij}$. We define matrices  of derivations of $\wh B$ in the direct analogy to the case of $A_N$ considered above,
$$
 \sD:=\bigl(D_{ij}=\frac{\partial}{\partial\theta_{ji}}\bigr),
 \ \ \  \sE:=\bigl(E_{ij}=\iota(e_{ji})\bigr),\ \ \ E_{ij}(\theta_{kl})=0,  \ \ \ \ |D_{ij}|=-1,\ |E_{ij}|=0.
$$

\subsubsection{\bf Theorem}\label{8: Theorem about ordinary quasi-P}
{\it For any quasi-Poisson $\fg\fl_N(\K)$-algebra $(B, \al_2)$ the associated formal power series 
$$
{ \mu_\hbar:=\mu_1+\hbar\mu_2+
       \sum_{n\geq1}\hbar^{2n}\mu_{2n+1}} \in \mathrm{PDer}(\widehat B)[[\hbar]]
$$
{ with $\mu_1=\widehat d$, $\mu_2$} as in (\ref{8: mu_2}) and $\mu_{2n+1}:= \nu_{2n+1}$ as in (\ref{8: nu_2n+1})
is a Maurer-Cartan element,
$$
[\mu_\hbar,\mu_\hbar]_\sS=0.
$$
of the formal parameter extension $\mathrm{PDer}(\widehat B)[[\hbar]]$ of the Schouten Lie algebra of polyderivations of $\wh B$.}

\begin{proof} {The theorem is proved once we show}
$$
[\mu_1,\mu_2]=0, \ \ \ 
[\mu_1,\mu_3] + \frac{1}{2}[\mu_2,\mu_2]=0, \ \ \ [\mu_2,\mu_{2n+1}]=0\ \forall n\geq 1.
$$
The first equation is equivalent to the equality of maps
$$
{ \widehat d(\mu_2(x,y))=\mu_2(\widehat d x,y)+(-1)^{|x|}\mu_2(x,\widehat d y),\quad x,y\in\widehat B.}
$$
It is satisfied because $\mu_2(\theta_{ij},-)=0$ and
$[\iota(e_{ij}),\mu_2]_{\mathsf S}=0$.  The second equation follows
from the quasi-Poisson identity, which gives
$$
\frac{1}{2}[\mu_2,\mu_2]=\frac{\tau}{12}\operatorname{tr}(\sE^{\wedge3})
$$
and $\mu_3=\nu_3$ satisfies, by the explicit calculation following
\eqref{8: nu_2n+1} and Proposition~{\ref{6: Prop on d versis delta}},
\[
[\mu_1,\mu_3]_{\mathsf S}
=\widehat d_{\Hom}\nu_3
=-\frac{\tau}{12}\operatorname{tr}(\sE^{\wedge3}).
\]
It remains to check the third condition: $[\mu_2,\mu_{2n+1}]=0$ for any $n\geq 1$. We have
$$
 [\mu_2,D_{ij}]_{\sS}=0,
 \qquad
 [\mu_2,E_{ij}]_{\mathsf S}=0
 \ \ \ \ \forall \ 1\leq i,j\leq N.
 $$
The Schouten bracket is a graded derivation with respect to the
exterior product.  Therefore the above two equalities imply
$$
 { \left[\mu_2,\text{tr}(\sX_1\wedge\cdots\wedge\sX_m)\right]_{\mathsf S}=0}
 \ \ \ \ \ 
 \text{whenever each }\sX_i\in\{\sD,\sE\}.
$$
which proves the third condition and completes the proof.
\end{proof}

\subsubsection{\bf Corollary} {\it Given an arbitrary quasi-Poisson $\fg\fl_N(\K)$-algebra
  $(B,\al_2)$, its differential graded extension { $(\widehat B:=B[\theta_{ij}],\mu_2,\wh d)$} as in 
(\ref{8: wh d})-(\ref{8: mu_2}) comes equipped with a polyderivational  $\Lie_\infty$-algebra structure 
$$
\{\mu_n: \wedge^n \wh B \rar \wh B[2-n]\}_{n\geq 1}
$$
{ such that $\mu_1=\widehat d$, $\mu_2|_{B\ot B}=\alpha_2$}, $\mu_{2n}=0$ for any $n\geq 2$ and $\mu_{2n+1}=\nu_{2n+1}$ as in (\ref{8: nu_2n+1}). These operations make $\wh B$ into a Poisson$_\infty$-algebra with multiplication remaining strict.}

\subsubsection{\bf Remark}
Theorem~{\ref{8: Theorem about ordinary quasi-P}} gives a new proof of
the existence part of \cite[Theorem~2.11]{Me} for quasi-Poisson
$\mathfrak{gl}_N$-algebras, with explicit higher operations. For the gauge uniqueness of the universal higher Jacobiators
with fixed initial Jacobiator, see \cite[\S\,2.13]{Me}.
For $N=2$ and trivial central action, compare \eqref{8: nu_2n+1}
with the $\mathfrak{sl}_2$ example of \cite[\S\,2.14]{Me}.

\bip

{\large\section{\bf A closed formula for all higher double \\$\Lie_\infty$ operations and examples}
}

\mip

\subsection{A simple universal formula for $\be_{2n+1}$ computed on generators}
Recall the general form (see Main Theorem {\ref{5: Main Theorem}})
\Beq\label{9: beta_2n+1}
\beta_{2n+1}=\frac{\tau^n|B_{2n}|}{(2n)!}
 \sum_{k=0}^{n-1}\binom{2n-1}{k}
 \cM_{2n+1}(D^{2n-1-k}ED^kE),\qquad n\ge1.
\Eeq
of our basic polyderivational double $\Lie_\infty$ operation, where (see \S {\ref{4: subsec on double der}})
$$
 \cM_{2n+1}( X_1\cdots X_{2n+1})
 :=\cyc^{\hA}_{2n+1}\bigl(M_{2n+1}(X_1,\ldots,X_{2n+1})\bigr).
$$
and the rooted composition is given by, for  any $w_1\ot...\ot w_{2n+1}\in \hA^{\ot 2n+1}$ 
\Beq\label{9: M_2n+1}
M_{2n+1}(X_1,\ldots,X_{2n+1})(w_1\ot \ldots \ot w_{2n+1})=\sum
 (-1)^{\var}\,
 u_{2n+1} v_1\otimes u_1v_2\otimes\cdots\otimes u_{2n}v_{2n+1},
\Eeq
where we set $X_i(w_i)=\sum u_i\otimes v_i$. The sign exponent
\Beq\label{9: signs}
 \var=\sum_{i<j}|w_i||X_j| +
 |u_{2n+1}|\sum_{i=1}^{2n}(|u_i|+|v_i|)
               +\sum_{i=1}^{2n}|u_i||v_i|.
\Eeq
follows from the standard Koszul rule.

\sip

 The letters inside the multibracket $\cM_p$
are cyclically ordered, and hence can be represented pictorially as follows
$$
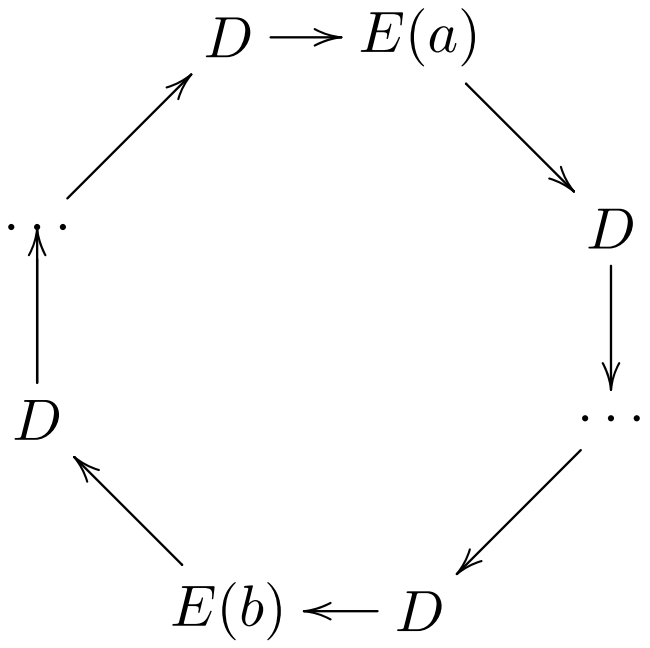
\xygraph{
  !{0;/r3pc/:}
  [u]  *+{\cdots}="1"
  [ur] *+{D}="2"
  [r]  *+{E(a)}="3"
  [dr] *+{D}="4"
  [d]  *+{\cdots}="5"
  [dl] *+{D}="6"
  [l]  *+{E(b)}="7"
  [ul] *+{D}="8"
  :[u] "1"-@1{->}"2" "2"-@1{->}"3" "3"-@1{->}"4"
       "4"-@1{->}"5" "5"-@1{->}"6" "6"-@1{->}"7"
       "7"-@1{->}"8" "8"-@1{-}"1"
}
$$
When applied to the generators of $\hA$, the map $\beta_{2n+1}$ vanishes identically unless, up to cyclic permutation, the input tuple
has the form
$$
(\eta^{\times p},a,\eta^{\times q},b):=(\underbrace{\eta,\ldots, \eta}_{p\ \text{times}},a, \underbrace{\eta,\ldots, \eta}_{q\ \text{times}}, b)\in \hA^{2n+1}
$$
for some $a,b\in A$ and $p>q\geq 0$, $p+q=2n-1$. For $a\in A$, write
\[
 a^{(i)}=1^{\otimes(i-1)}\otimes a\otimes1^{\otimes (2n+1-i)}
 \in A^{\otimes 2n+1}.
\]
The multiplication in $A^{\otimes 2n+1}$ is componentwise.

\begin{proposition}[Universal formula]\label{thm:finite}
Let  $n\ge1$, and $p+q=2n-1$ with $p>q\ge0$. For every
$a,b\in A$ one has
\Beq\label{9: univ formula for beta_2n+1}
 \beta_{2n+1}(\eta^{\times p},a,\eta^{\times q},b)
 = \frac{\tau^nB_{2n}}{(2n)!}\binom{2n-1}{q} \left(a^{(p+2)}-a^{(p+1)}\right)\left(b^{(1)}-b^{(2n+1)}\right).
\Eeq
This formula holds true for all unital associative algebras $A$ concentrated in degree zero  and all
$\tau\in\K$.
\end{proposition}
\begin{proof}
By \eqref{3: D on hA}, the $D$ letters must be applied to the ghost variables $\eta$ and
the $E$ letters to the two ordinary inputs. Since their two cyclic
gaps sum to the odd number $2n-1$, their lengths are unequal. The
condition $p>q$ identifies the unique summand $k=q$ in \eqref{9: beta_2n+1}:
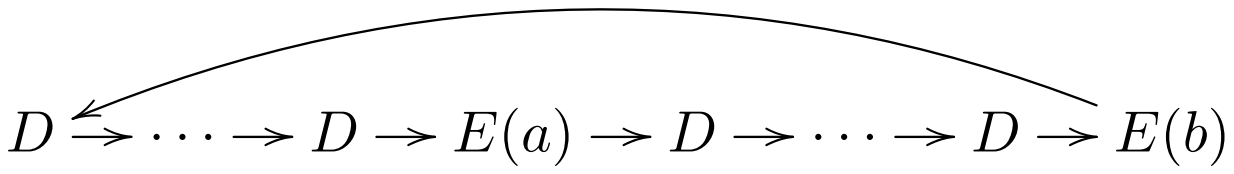
\begin{center}
$\xymatrix@C=11pt{D\ar[r]&\cdots\ar[r]&D\ar[r]&E(a)
\ar[r]&D\ar[r]
&\cdots\ar[r]&D\ar[r]&E(b)\ar@/_2pc/[lllllll]}$

\small The leftmost block of  $D$'s has length $p$, 

the one to the right  has length $q$;

when $q=0$ the two $E$ vertices are adjacent.
\end{center}
If we write $E(a)=\sum a'\otimes a''$, $E(b)=\sum b'\otimes b''$, then,
for $q\ge1$ the unsigned rooted output $M_{2n+1}$ is
\[
 \sum b'\otimes1^{\otimes(p-1)}\otimes a''\otimes a'
             \otimes1^{\otimes(q-1)}\otimes b''.
\]
For $q=0$ it is
$\sum b'\otimes1^{\otimes(p-1)}\otimes a''\otimes a'b''$.
Both cases are represented by
$$
\sum (a'')^{(p+1)}(a')^{(p+2)}(b')^{(1)}(b'')^{(2n+1)}
   =(a^{(p+2)}-a^{(p+1)})(b^{(1)}-b^{(2n+1)}).
$$
In the last equality we used the identity  $E(a)=a\ot 1-1\ot a$ and similarly
for $b$. In the case $p+2=2n+1$,  the product in that slot is
$a'b''$, not $b''a'$. The common sign factor in (\ref{9: M_2n+1}) is given by
$$
 (-1)^\var=(-1)^{\binom{2n-1}{2}}=(-1)^{n-1}.
$$
As $(-1)^{n-1}|B_{2n}|=B_{2n}$, the proof of the Proposition is completed.
\end{proof}

\subsection{The Massuyeau--Turaev double quasi-Poisson structure}
Let $\Sigma$ be a compact
connected oriented surface with nonempty boundary. Choose
$*\in\partial\Sigma$ and let $A=\K[\pi_1(\Sigma,*)]$. When we write $\al\be$ for the product of two loops based at $*$, we assume that $\al$ is traversed first and $\be$ is traversed second.
Choose a nearby point $\bullet$
preceding $*$ in the induced boundary orientation and a short boundary
path $\nu_{\bullet *}$ with inverse $\nu_{*\bullet}$.
Represent $a,b\in\pi_1(\Sigma,*)$ by transverse loops $\alpha$ at
$\bullet$ and $\beta$ at $*$, so that
$a=[\nu_{*\bullet}\alpha\nu_{\bullet *}]$ and $b=[\beta]$.
At a simple transverse crossing $p$ as in the following picture,
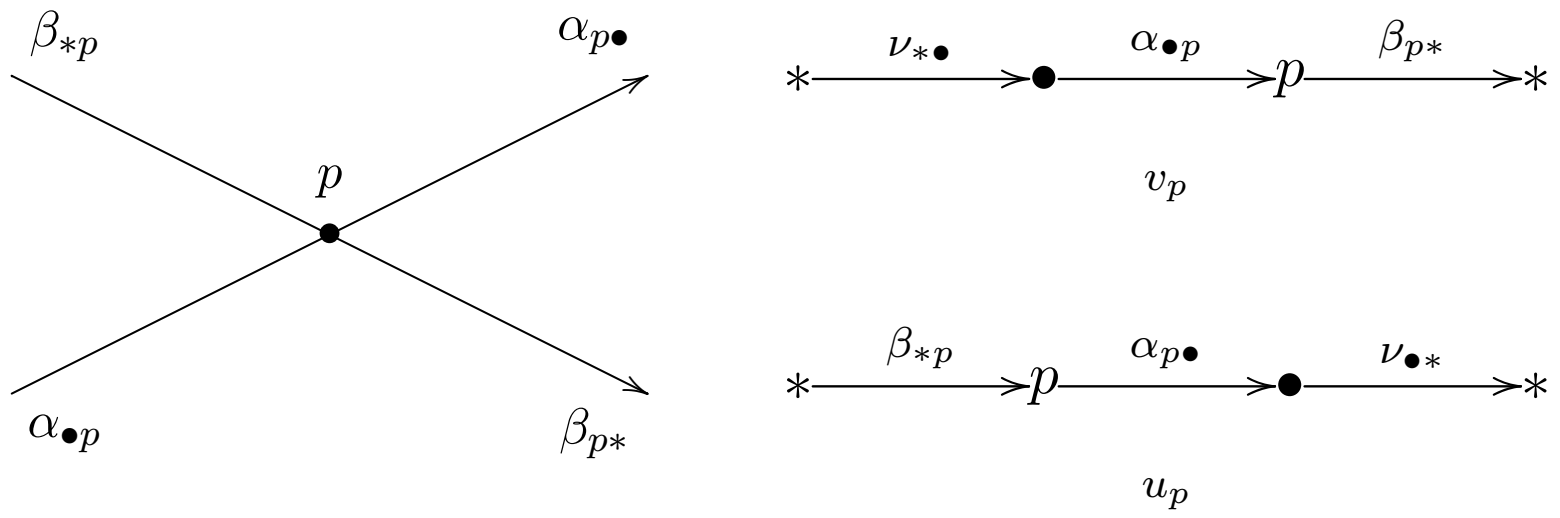
\begin{figure}[htbp]
\centering
\resizebox{.29\linewidth}{!}{$\displaystyle \xy
 (-24,-12)*{}="a0"; (24,12)*{}="a1";
 (-24,12)*{}="b0"; (24,-12)*{}="b1";
 (0,0)*{\bullet}="p";
 (-20,-15)*{\alpha_{\bullet p}}; (20,15)*{\alpha_{p\bullet}};
 (-20,15)*{\beta_{*p}}; (20,-15)*{\beta_{p*}};
 (0,4)*{p};
 \ar "a0";"a1" \ar "b0";"b1"
\endxy$}
\qquad
\resizebox{.35\linewidth}{!}{$\displaystyle \xy
 (-24,10)*{*}="s"; (-8,10)*{\bullet}="b"; (8,10)*{p}="p"; (24,10)*{*}="t";
 (0,3)*{\scriptstyle v_p};
 (-24,-10)*{*}="s2"; (-8,-10)*{p}="p2"; (8,-10)*{\bullet}="b2"; (24,-10)*{*}="t2";
 (0,-17)*{\scriptstyle u_p};
 \ar "s";"b"^{\nu_{*\bullet}}
 \ar "b";"p"^{\alpha_{\bullet p}}
 \ar "p";"t"^{\beta_{p*}}
 \ar "s2";"p2"^{\beta_{*p}}
 \ar "p2";"b2"^{\alpha_{p\bullet}}
 \ar "b2";"t2"^{\nu_{\bullet *}}
\endxy$}
\end{figure}

let $\varepsilon_p$ be the sign of
the ordered pair of positive tangent vectors of $\alpha,\beta$.
Write $\alpha_{\bullet p}$ and $\alpha_{p\bullet}$ for the initial and
terminal segments and use analogous notation for $\beta$, and
put
$$
 u_p=[\beta_{*p}\alpha_{p\bullet}\nu_{\bullet *}],\qquad
 v_p=[\nu_{*\bullet}\alpha_{\bullet p}\beta_{p*}].
$$
Massuyeau and Turaev proved in \cite{MT} that the double bracket on $A=\K[\pi_1(\Sigma,*)]$ given explicitly by
\Beq\label{9: MT}
 \{\!\{a,b\}\!\}_{\rm MT}:=2\sum_p\varepsilon_p u_p\otimes v_p
 +1\otimes ab+ba\otimes1-a\otimes b-b\otimes a.
\Eeq
makes the group algebra $A$ into a double quasi-Poisson algebra with parameter $\tau=4$ in the notation of our Main Theorem {\ref{5: Main Theorem}}.
We next consider concrete examples (cf.\ \cite[Sections~7--9]{MT} and \cite[Theorem~3.5]{F}, where the bracket is divided by two) to illustrate the nontrivial polyderivational double $\Lie_\infty$-structures on $\hA=A*\K\langle\eta\rangle$.}

\subsection{\bf Annulus}
For the annulus $A=\K[z^{\pm1}]$ with its peripheral generator $z$,  the Massuyeau-Turaev bracket reads
\cite{MT}
\[
\{\!\{z,z\}\!\}_{\mathrm{MT}}=z^2\otimes1-1\otimes z^2.
\]
The associated derivational $\DLie_\infty$-structure on $\hA=\K[z^{\pm 1}]*\K\langle\eta\rangle$ has the following higher operations
\[
 \beta_{2n+1}(\eta^{\times p},z^r,\eta^{\times q},z^s)= \frac{4^n B_{2n}}{(2n)!}\binom{2n-1}{q}
          \left((z^{(p+2)})^r-(z^{(p+1)})^r\right)\left((z^{(1)})^s-
          (z^{(2n+1)})^s\right).
\]
for any $n\geq1$, $p>q\geq0$ with $p+q=2n-1$, and any integers $r,s$. In particular, the value for $r=s=1$, $q=0$ is nonzero for every $n\geq1$.

\subsection{\bf Pair of pants and once-bordered torus}\label{9: MT brackets for two surfaces}
Both surfaces $\Sigma$ have group algebras $A$ isomorphic to the group algebra $\K[F(x,y)]$ of the free group on two generators. 
For the choice of generators depicted in
\cite[Figure~1]{MT}, the Massuyeau--Turaev double
quasi-Poisson bracket for the once-bordered torus is given by \cite[\S\,8.3]{MT}
(cf.\ also \cite[Theorem~3.5]{F})
\begin{align*}
P^{\Sigma_{1,1}}_{\mathrm{MT}}(x,x)\equiv  \{\!\{x,x\}\!\}_{\mathrm{MT}} &=x^2\otimes1-1\otimes x^2,\\
P^{\Sigma_{1,1}}_{\mathrm{MT}}(y,y)\equiv \{\!\{y,y\}\!\}_{\mathrm{MT}} &=1\otimes y^2-y^2\otimes1,\\
P^{\Sigma_{1,1}}_{\mathrm{MT}}(x,y)\equiv  \{\!\{x,y\}\!\}_{\mathrm{MT}} &=yx\otimes1+1\otimes xy-x\otimes y+y\otimes x.
\end{align*}
while for  the pair of pants one has \cite[\S\,8.3]{MT}
\Beqrn
P^{\Sigma_{0,3}}_{\mathrm{MT}}(x,x)\equiv \{\!\{x,x\}\!\}_{\mathrm{MT}}&=&x^2\otimes1-1\otimes x^2, \nonumber\\
P^{\Sigma_{0,3}}_{\mathrm{MT}}(y,y)\equiv   \{\!\{y,y\}\!\}_{\mathrm{MT}}&=&y^2\otimes1-1\otimes y^2,\\
P^{\Sigma_{0,3}}_{\mathrm{MT}}(x,y) \equiv  \{\!\{x,y\}\!\}_{\mathrm{MT}}&=&yx\otimes1+1\otimes xy-x\otimes y-y\otimes x,
\Eeqrn

Denote
\Beq\label{9: P_MT}
P_{\rm \Sigma, MT}:=
\begin{cases}
P^{\Sigma_{0,3}}_{\mathrm{MT}}  &\text{for}\ \ \Sigma=\Sigma_{0,3} ,\\[2mm]
P^{\Sigma_{1,1}}_{\mathrm{MT}} &\text{for}\ \Sigma=\Sigma_{1,1}.
\end{cases}
\Eeq

For both surfaces the higher brackets are given by
\eqref{9: univ formula for beta_2n+1} with $\tau=4$; only the binary brackets differ. To prove strictification and compare the resulting
structures after completion, we first establish a cohomology vanishing result.

\subsection{Vanishing cohomology of the dg Lie algebras of brackets for free algebras}
\label{9: Br cohomology and KKS}
We work in this subsection with the completed associative algebra  $A=\K\langle\!\langle X,Y\rangle\!\rangle$.
 We use in the next Lemma  its completed
ghost extension as in  \S{\ref{5: subsec on def of hA}},
\[
 \hA=\K\langle\!\langle X,Y,\eta\rangle\!\rangle,\qquad
 dz=[\eta,z]\ (z=X,Y),\qquad d\eta=\eta^2,
\]
where \(|X|=|Y|=0\) and \(|\eta|=1\).
All brackets are continuous and tensor products are completed in total
word length. 


\subsubsection{\bf Lemma}\label{9: lemma higher Br vanishing}
\normalfont
{\it In the internal grading one has
\[
 H^k(\Br_m(\hA),d_\Hom)=0\qquad (m\geq2,\ k<0).
\]
In particular, setting
\(\Br(\hA)^{\geq3}=\prod_{m\geq3}\Br_m(\hA)[1-m]\), one has
\begin{equation}\label{9: higher Br vanishing}
 H^1(\Br(\hA)^{\geq3},d_\Hom)
 =\prod_{m\geq3}H^{2-m}(\Br_m(\hA),d_\Hom)=0.
\end{equation}
The same holds for the uncompleted free algebra \(\K\langle X,Y,\eta\rangle\).}

\begin{proof} We have to show that $H^{k}(\Br_m(\hA),d_\Hom)=0$ for $m\geq2$ and $k<0$.

\sip

Let $V$ be the 3 dimensional vector space with the basis $X$, $Y$ and $\eta$,
By freeness, a bracket is
determined by its values on tuples of generators. Consider the vector space
$$
 \cC_m=\Hom_{\K}(V^{\ot m},\hA^{\widehat\otimes m}).
$$
 We have an isomorphism   $\Br_m(\hA)=\mathcal C_m^{\Z_m}$
where the cyclic $\Z_m$-symmetry condition on the linear maps $F\in\cC_m $ is
given by $$
F=(-1)^{m-1}\tau_m F\tau_m^{-1},
$$
with $\tau_m$ standing for the appropriate graded cyclic permutation. The space $\cC_m$ is topologically spanned by the following {\it elementary maps}, also called {\it matrices},
\Beq\label{9: F_e}
 F_e=\begin{bmatrix}
 v_1&v_2&\cdots&v_m\\
 w_1&w_2&\cdots&w_m
 \end{bmatrix},
 \qquad |F_e|=\sum_{j=1}^m(|w_j|-|v_j|),
\Eeq
which send, for any $v_i\in \{X,Y,\eta\}$, the element  \(v_1\otimes\cdots\otimes v_m\) to
\(w_1\otimes\cdots\otimes w_m\) and every other basis tensor of $V^{\ot m}$ to zero. Thus in the above matrix representation of a map it is always assumed that each $v_i$ is a single generator and each $w_i$ is a word, possibly
the empty word \(1\).  Set
\(r_i=\sum_{j<i}|v_j|\) and \(t_i=\sum_{j<i}|w_j|\). The generator $\rho$ acts on $F_e$ by moving the last column to the front as follows
\[
 \rho F_e=(-1)^{m-1+|v_m|r_m+|w_m|t_m}
 \begin{bmatrix}
 v_m&v_1&\cdots&v_{m-1}\\
 w_m&w_1&\cdots&w_{m-1}
 \end{bmatrix}.
\]
We keep a fixed first column when computing signs. 
The space $\Br_m(\hA)$ is topologically spanned by the cyclic sums $\sum_{k=0}^{m-1}\rho^k F_e$ as $F_e$ ranges over the elementary maps in $\cC_m$.

\sip

The differential $d$ in the free algebra $\hA$ acts on the generators by
$$
dX=\eta X- X\eta =[\eta,X],\ \ \ \  dY=\eta Y - Y\eta=[\eta,Y],\ \ \ \ d\eta=\eta^2.
$$

By definition,
$$
(d_{\Hom}F)(v_1,...,v_m)
=dF(v_1,...,v_m)-\sum_{i=1}^m(-1)^{|F|+r_i}
F(v_1,\ldots,dv_i,\ldots,v_m),
$$
where $r_i:= \sum_{j<i}|v_j|$.

\sip

For \(W=w_1\otimes\cdots\otimes w_m \in \hA^{\ot m}\) and $x\in \hA$, let us denote 
\[
\begin{aligned}
x^{(i)}W
:={}&(-1)^{|x|\sum_{j<i}|w_j|}
w_1\otimes\cdots\otimes x w_i\otimes\cdots\otimes w_m,\\
Wx^{(i)}
:={}&(-1)^{|x|\sum_{j>i}|w_j|}
w_1\otimes\cdots\otimes w_i\ x\otimes\cdots\otimes w_m.
\end{aligned}
\]
Cyclicity and the Leibniz rule in the last slot imply the following Leibniz rule in the $i$-th slot (with $m+1$ interpreted as $1$):
\Beqrn
F(v_1,\ldots,\underbrace{xy}_{i},\ldots,v_m)\hspace{-2mm}
&=&\hspace{-2mm}(-1)^{|x|(|F|+r_i)}
x^{(i+1)}F(v_1,\ldots,y,\ldots,v_m)\\
\hspace{-2mm}&&\hspace{-2mm} +(-1)^{|y|s_i}
F(v_1,\ldots,x,\ldots,v_m)y^{(i)},
\Eeqrn
where $s_i:=\sum_{j>i}|v_j|$.
Then we can write for $v_i\in \{X,Y\}$,
\Beqrn
F(v_1,\ldots,dv_i,\ldots,v_m)\hspace{-2mm}
&=&\hspace{-2mm}(-1)^{|F|+r_i}
\eta^{(i+1)}F(v_1,\ldots,v_i,\ldots,v_m) +F(v_1,\ldots,\eta,\ldots,v_m)v_i^{(i)}\\
\hspace{-2mm}&&\hspace{-2mm}-v_i^{(i+1)}F(v_1,\ldots,\eta,\ldots,v_m)-(-1)^{s_i}
F(v_1,\ldots,v_i,\ldots,v_m)\eta^{(i)}.
\Eeqrn
The signs come from rotating the $i$-th input to the last slot, applying the Leibniz rule and then rotating back.
$$
F(v_1,\ldots,\underbrace{d\eta}_{i},\ldots,v_m)=(-1)^{|F|+r_i}
\eta^{(i+1)}F(v_1,\ldots,\eta,\ldots,v_m)
+(-1)^{s_i}
F(v_1,\ldots,\eta,\ldots,v_m)\eta^{(i)}.
$$
Combining all these formulae and setting, for any $m\geq 1$,
$$
\Ba{rccc}
d_0: & \hA^{\ot m} &\lon & \hA^{\ot m} \\
     &  x_1\ot ...\ot x_m &\lon &\displaystyle  
     \sum_{i=1}^m (-1)^{\sum_{j<i}|x_j|} x_1\ot ... \ot \underbrace{(dx_i - [\eta, x_i])}_{i\text{-th slot}}\ot ... \ot x_m
\Ea
$$
we obtain an important formula
\Beqrn
(d_{\Hom}F)(v_1,...,v_m))
\hspace{-2mm}&=&\hspace{-2mm}d_0F(v_1,..,v_m) +\hspace{-2mm}\sum_{\substack{1\leq i\leq m\\v_i\ne\eta}}
(-1)^{|F|+r_i}\Big(
v_i^{(i+1)}F(v_1,..., \eta,...,v_m)\\
\hspace{-2mm}&&\hspace{-2mm}  - F(v_1,...,\eta,..., v_m)v_i^{(i)}
\Big)\\
\hspace{-2mm}&=:&\hspace{-2mm} (d_0+\p) F(v_1,...,v_m).
\Eeqrn
The differential $d_0$ on $\hA$ acts on its generators as follows
$$
d_0 X=d_0Y=0 \ \ \text{and} \ \ d_0\eta=-\eta^2.
$$
Then $A$ is a subcomplex of $(\hA,d_0)$ with zero differential, and the inclusion
$A\hook \hA$ is a quasi-isomorphism. Hence
$$
H^\bu(\hA^{\wh{\ot} m}, d_0)=\left\{\Ba{ll} A^{\wh{\ot} m} & \text{if} \ \bu=0  \\
                                         0 & \text{otherwise} \Ea\right.
$$

Consider the monomorphism of complexes
\Beq\label{9: map_m}
\bigl(\Hom_{\K}(V^{\otimes m},A^{\widehat\otimes m})^{\Z_m}, d_\Hom=d_0+\p\bigr)\hook \bigl(\Hom_{\K}(V^{\otimes m},\hA^{\widehat\otimes m})^{\Z_m}, d_\Hom=d_0+\p \bigr)
\Eeq
and the  finite filtration $\cF_0 \supset \cF_1\supset \ldots \supset \cF_m\supset 0$
 of both sides defined by
$$
\cF_p=\{\text{maps $F$ which vanish on words $v_1\ot...\ot v_m\in V^{\ot m}$ with at least $p$ letters $\eta$}\}
$$ 
The differential $d_0+\p$ respects this filtrations, and induces on the associated graded complexes the differential $d_0$. The induced morphism
of associated graded complexes
$$
\bigl(\text{gr}\,\Hom_{\K}(V^{\otimes m},A^{\widehat\otimes m})^{\Z_m}, d_0\bigr)\hook \bigl(\text{gr}\,\Hom_{\K}(V^{\otimes m},\hA^{\widehat\otimes m})^{\Z_m}, d_0\bigr)
$$
is a quasi-isomorphism. Hence, by the classical Comparison Theorem of Spectral Sequences, the monomorphism (\ref{9: map_m}) is a quasi-isomorphism.

\sip

It therefore suffices to show that for any $m\geq 2$ and $k<0$
\Beq\label{9: H 2-m =0}
H^{k}\bigl(\Hom_{\K}(V^{\otimes m},A^{\widehat\otimes m})^{\Z_m}, \p\bigr)=0.
\Eeq
For $v_i\in \{X,Y\}$ set
$$
 \p^{(i)} F(v_1,\ldots,v_m):=
v_i^{(i+1)}F(v_1,\ldots,\eta,\ldots,v_m)-
F(v_1,\ldots,\eta,\ldots,v_m)v_i^{(i)}.
$$ 
For $i=m$, we understand $(i+1)$ cyclically, i.e. $(m+1)\equiv (1)$; hence
$$
\p^{(m)}F(v_1,\ldots,v_m)
=v_m^{(1)}F(v_1,\ldots,v_{m-1},\eta) - F(v_1,\ldots,v_{m-1},\eta)v_m^{(m)}.
$$
The differential $\p$ can be split as follows
$$
(\partial F)(v_1,\ldots,v_m)\hspace{-0.5mm}
=\hspace{-2mm}\underbrace{\sum_{i:v_i=X}(-1)^{|F|+r_i}  \p^{(i)} F(v_1,\ldots,v_m)}_{\p_X F(v_1,...,v_m)} +
\hspace{-2mm}\underbrace{\sum_{i:v_i=Y}(-1)^{|F|+r_i}  \p^{(i)} F(v_1,\ldots,v_m)}_{\p_Y F(v_1,...,v_m)}
$$

Since taking invariants is exact in characteristic zero by Maschke's theorem, we may omit cyclic symmetry $\Z_m$ 
and work instead with the   complex for any $m\geq 1$,
$$
(\tilde{C}^\bu_m, \p=\p_X+\p_Y):=\bigl( \Hom_{\K}(V^{\otimes m},A^{\widehat\otimes m}), \p\bigr).
$$ 
The displayed formulae for the  differentials $\p_X$ and $\p_Y$ apply to ordered maps and give,
$$
\p_X^2=\p_Y^2=\p_X\p_Y+\p_Y\p_X=0.
$$

Consider a filtration of $(\tilde{C}_m^\bu, \p)$
 by the minimal number of letters $Y$ in the input tuples on which a map has nonzero values:
\Beq\label{9: Filtrs by number of Y}
\cF^p \tilde{C}_m^\bullet
:=\{F:F(v_1\ot\ldots\ot v_m)=0\ 
\text{if}\ \# \{i: v_i=Y\} < p\}.
\Eeq
Since
$$
\partial_X\cF^p\subseteq\mathcal F^p,
\ \ \ \ \
\partial_Y\cF^p\subseteq\mathcal F^{p+1},
$$
the associated graded complex is
$
(\mathrm{gr}_{\cF}\tilde{C}_m^\bullet,\partial_X)
$.
It is spanned by elementary maps (cf.\ (\ref{9: F_e})) of the form  
\[
F_e=\begin{bmatrix}
v_1&\cdots&v_m\\
w_1&\cdots&w_m
\end{bmatrix},
\]
Recall that $\p_X$ is defined as a sum
\[
\partial_X=\sum_{i}\p_X^{(i)}.
\]
The operators act on elementary maps $F_e$ (suppressing the unchanged columns) 
as follows\footnote{Given a matrix $
F=F_e=
\begin{bmatrix}
a_1&\cdots&\eta&\cdots&a_m\\
w_1&\cdots&w_i&\cdots&w_m
\end{bmatrix}$, one should not confuse $(\partial_X^{(i)}F)$ as a linear combination of matrices  with its evaluation. The latter is given, by definition,  by $
(\partial_X^{(i)}F)(v_1,\ldots,v_m)
=\delta_{v_i,X}(-1)^{|F_e|+r_i}\Big(
X^{(i+1)}F(v_1,\ldots,\eta,\ldots,v_m)-F(v_1,\ldots,\eta,\ldots,v_m)X^{(i)}
\Big)$. In particular, it is \(\partial_X^{(i)}F\) that is evaluated at \(v_i=X\), whereas \(F\) itself is evaluated at \(\eta\).
Consequently, we have a rule:
$(\partial_X^{(i)}F)(v_1,\ldots,v_m)\neq0 \implies v_i=X$ while
$\partial_X^{(i)}
\begin{bmatrix}
a_1&\cdots&a_m\\
w_1&\cdots&w_m
\end{bmatrix}\neq0 \implies a_i=\eta
$.
}
 
\Beq\label{9: p^(i) for i<m}
\p_X^{(i)}
\begin{bmatrix}
\eta&v_{i+1}\\
u&w
\end{bmatrix}
=(-1)^{|F_e|+r_i}
\left(
\begin{bmatrix}
X&v_{i+1}\\
u&Xw
\end{bmatrix}
-
\begin{bmatrix}
X&v_{i+1}\\
uX&w
\end{bmatrix}
\right) \ \ \  \ i\leq m-1
\Eeq
\Beq\label{9: p^(i) for i=m}
\partial_X^{(m)}
\begin{bmatrix}
v_1&\cdots&\eta\\
w_1&\cdots&w_m
\end{bmatrix}
=
\begin{bmatrix}
v_1&\cdots&X\\
w_1&\cdots&w_mX
\end{bmatrix}
-
\begin{bmatrix}
v_1&\cdots&X\\
Xw_1&\cdots&w_m
\end{bmatrix} \ \ \ \ \ i=m
\Eeq
Of course, $\partial_X^{(i)}F_e=0$ whenever $v_i\neq\eta$ (for any $i<m$) and 
$\partial_X^{(m)}F_e=0$ whenever $v_m\neq\eta$. 
In particular, for \(m=1\) this gives
\[
\partial_X
\begin{bmatrix}\eta\\w\end{bmatrix}
=
\begin{bmatrix}X\\wX\end{bmatrix}
-
\begin{bmatrix}X\\Xw\end{bmatrix}.
\]
We want to show that
$$
H^{<0}(\tilde{C}^\bu_m,\p_X)=0, \ \ m\geq 2.
$$

Following a suggestion of ChatGPT, we decompose $\mathrm{gr}_{\cF}\tilde{C}_m^\bu$ into the direct sum of three $\p_X$-subcomplexes,
\[
\mathrm{gr}_{\cF}\tilde{C}_m^\bu=A^\bu_m \oplus B^\bu_m \oplus D^\bu_m,
\]
where
\Bi
\item[-] $A^\bu_m$ is spanned by elementary maps with no $Y$ in any input or output, i.e.\   $v_i\neq Y$ and $w_i$ does not contain $Y$.
\item[-] $B^\bu_m$ is spanned by elementary maps with $v_m=Y$.
\item[-] $D^\bu_m$ is spanned by remaining elementary maps.
\Ei

\sip

{\sc Claim 1}. {\it The complex
\[
B_m^\bullet:=\operatorname{span}\left\{
\begin{bmatrix}
v_1&\cdots&v_{m-1}&Y\\
w_1&\cdots&w_{m-1}&w_m
\end{bmatrix}
\right\}
\]
has cohomology concentrated in degree zero for any $m\geq 1$}.

\sip

{\sc Proof  of Claim 1}. We prove this claim by induction on \(m\). The claim is obvious for $m=1$.
\sip

Consider for $m\geq 2$ the increasing filtration of $B^\bu_m$ given by
\Beq\label{9: F_p filtr}
\cF_p=\operatorname{span}\{F_e: ||F_e||\leq p\}.
\Eeq
where
$||F_e||=-\sum_{i=2}^{m}\operatorname{length}(w_i)$,
and let $(\cE_rB_m^\bu,\delta_r)_{r\geq 0}$ denote its spectral sequence.
The  differential $\delta_0$  on the initial page $\cE_0B_m^\bu$  is given by
$$
\delta_0
\begin{bmatrix}
\eta&v_2&\cdots&Y\\
w_1&w_2&\cdots&w_m
\end{bmatrix}
=
(-1)^s
\begin{bmatrix}
X&v_2&\cdots&Y\\
w_1X&w_2&\cdots&w_m
\end{bmatrix},
$$
where \(s=\sum_{j=2}^{m-1}|v_j|\), and vanishes on all other elementary maps.
Thus $(\cE_0B_m^\bu,\delta_0)$ splits into a direct sum of contractible two-term complexes and the trivial complex spanned by elementary maps whose {\it first column} is of the form 
\[
\begin{bmatrix}Y\\u\end{bmatrix},
\quad u\text{ arbitrary},
\qquad\text{or}\qquad
\begin{bmatrix}X\\u\end{bmatrix},
\quad u=1\text{ or }u\text{ ends in }Y.
\]
The differential $\delta_1$ on the next page $\cE_1B_m^\bu$ is given by
\[
\delta_1=\sum_{i=2}^{m-1}\partial_X^{(i)}.
\]
It leaves the first column unchanged. Hence, for each fixed surviving first column, deleting that column gives an isomorphism of complexes
$$
\begin{bmatrix}
a&v_2&\cdots&Y\\
u&w_2&\cdots&w_m
\end{bmatrix}
\longmapsto
\begin{bmatrix}
v_2&\cdots&Y\\
w_2&\cdots&w_m
\end{bmatrix}.
$$
Consequently,
$$
(\cE_1(B_m),\delta_1)
\simeq
\bigoplus_{\substack{a=Y,\ u\ \mathrm{arbitrary}\\
\text{or }a=X,\ u\ \text{does not end in}\ X}}
(B_{m-1},\partial_X).
$$
By the induction hypothesis, $\cE_2(B_m)$ is concentrated in degree zero.  The filtration is finite at each fixed value of $\sum_i\mathrm{length}(w_i)-|F_e|$.
The claim follows. $\square$

\sip

{\sc Claim $1'$}.{\it For every $m\geq1$ and every $j\in[m]$, the complex
$$
B_{m,j}^\bullet
:=\operatorname{span}\{F_e:v_j=Y\}
$$
has cohomology concentrated in degree zero.}

\sip

We again argue by induction on $m$, the case $m=1$ being clear. For $m\ge2$ we use the filtration
$$
\|F_e\|_j=-\sum_{i\neq j+1}\operatorname{length}(w_i),
$$
where \(j+1\) is understood cyclically.
Since \(v_j=Y\), the associated graded differential only adds the letter $X$ to the end of the word $w_{j+1}$. We then proceed by deleting the \((j+1)\)-st column, preserving the order of all remaining columns.

\sip

{\sc Claim 2}. {\it The complex
$$
D_m^\bullet:=\operatorname{span}\left\{
\begin{bmatrix}
v_1&\cdots&v_{m-1}&{\color{blue}v_m}\\
w_1&\cdots&w_{m-1}&w_m
\end{bmatrix}
\;\Big|\;v_m\ne Y,\ Y\text{ occurs in the matrix}\right\},
$$
has cohomology concentrated in degree zero for any $m\geq 1$}.

\sip

{\sc Proof of Claim 2}.
Decompose $D_m^\bullet$ according to the positions of the input letters $Y$ and their multiplicities in each output word (these data are respected by $\p_X$).

\sip 

If some \(v_j=Y\), the corresponding summand is a direct summand of \(B_{m,j}^\bullet\). Hence {\sc Claim $1'$} applies.

\sip

Otherwise, some output word \(w_j\) contains \(Y\). Write uniquely
$$
w_j=X^aYu,
$$
splitting at its first occurrence of $Y$. Following ChatGPT's suggestion\footnote{The author's original argument was based on a rather tedious  induction procedure very similar to the one used in the proof of {\sc Claim 1}. ChatGPT's suggestion to split the $j$-th column gives another -- both beautiful and very short --- argument proving {\sc Claim 2}.}  we
replace the $j$-th column by two consecutive columns as follows:
$$
\begin{bmatrix}
v_j\\
X^aYu
\end{bmatrix}
\longmapsto
\begin{bmatrix}
Y&v_j\\
X^a&u
\end{bmatrix}.
$$
All other columns remain unchanged and retain their original order.
This is an isomorphism onto a direct summand of \(B_{m+1,j}^\bullet\). Indeed,
\Bi
\item[-] adding the letter $X$ at the beginning of the word $X^aYu$ corresponds to adding $X$ to $X^a$,
\item[-] adding the letter $X$ to the end of $X^aYu$ corresponds to adding $X$ to the end of $u$,
\item[-] all signs remain unchanged since the newly inserted input $Y$ has degree zero.
\Ei    
Thus {\sc Claim $1'$} applies again, completing the proof of {\sc Claim 2}. $\Box$

\sip

{\sc Claim 3}. {\it The cohomology of the complex $(A^\bu_m,\p_X)$ is concentrated in degrees $0$ and $-1$ withis given, for every $m\geq 1$, by
$$
H^k(A_m^\bullet,\partial_X)\simeq\K[[X]]
$$
For \(m\geq2\) the differential induced by \(\partial_Y\) on the first
page of the filtration (\ref{9: Filtrs by number of Y}) by the number of input letters \(Y\) is injective on $H^{-1}(A_m^\bu,\p_X)$.
}

\sip

{\sc Proof of Claim 3.}
Let $Z_m\subset A_m^\bullet$ be spanned by elementary maps $F_e$ with $v_m=X$
and put \(U_m=A_m^\bullet/Z_m\). The formulae (\ref{9: p^(i) for i<m})-(\ref{9: p^(i) for i=m}) applied to such elementary maps from $Z_m$ say that the complex  $Z_m$ can be identified (by replacing $v_m=X$ with $v_m=Y$)
with the direct summand of the complex $B_m^\bu$ which has no letters $Y$ other than in $v_m$. Therefore, by {\sc Claim 1} above, 
$H(Z_m)$ is concentrated in degree zero.

\sip

The quotient complex $U_m^\bullet=A_m^\bullet/Z_m^\bullet$ is spanned by the following elementary maps,
$$
F_e=
\begin{bmatrix}
v_1&\cdots&v_{m-1}&\eta\\
w_1&\cdots&w_{m-1}&w_m
\end{bmatrix},
\ \ \ \  v_i\in\{X,\eta\},\ \ \ \ \ w_i=X^{a_i}.
$$
In the quotient, $\partial_X^{(m)}=0$. For $m\geq 2$
consider the increasing filtration (\ref{9: Filtrs by number of Y}) of $U_m$,
and let $(\cE_r U_m, \delta_r)$ the the associated spectral sequence,
The associated graded differential $\delta_0$ is given by
$$
\delta_0
\begin{bmatrix}
\eta&v_2&\cdots&\eta\\
w_1&w_2&\cdots&w_m
\end{bmatrix}
=
(-1)^{|F_e|+1}
\begin{bmatrix}
X&v_2&\cdots&\eta\\
w_1X&w_2&\cdots&w_m
\end{bmatrix}.
$$
Since every nonempty word \(w_1\) ends in \(X\), all elementary maps $F_e$ form contractible pairs except those whose {\it first column}\, is
\[
\begin{bmatrix}X\\1\end{bmatrix}.
\]
Thus the next page $\cE_1 U_m$  is spanned by matrices
\[
\begin{bmatrix}
X&v_2&\cdots&v_{m-1}&\eta\\
1&w_2&\cdots&w_{m-1}&w_m
\end{bmatrix},
\]
with differential
\[
\delta_1=\sum_{i=2}^{m-1}\partial_X^{(i)}.
\]
Deleting the first column gives an isomorphism of complexes
\[
(\mathcal E_1 U_m^\bullet,\delta_1)
\simeq (U_{m-1}^\bullet,\partial_X).
\]
For \(m=1\), the complex $U_1^\bullet$ is concentrated in degree \(-1\), with zero differential, and is spanned by
\[
\begin{bmatrix}\eta\\X^a\end{bmatrix},
\qquad a\geq0.
\]
Hence, by induction, the second page $\cE_2 U_m$ is concentrated in degree \(-1\), and the spectral sequence degenerates. The filtration is finite at each fixed value of $\sum_i\mathrm{length}(w_i)-|F_e|$.
We conclude by induction that
\[
H^k(U_m^\bullet,\partial_X)=
\begin{cases}
\mathbb K[[X]],&k=-1,\\
0,&k\neq-1,
\end{cases}
\]
with representatives
$$
\begin{bmatrix}
X&\cdots&X&\eta\\
1&\cdots&1&f(X)
\end{bmatrix}.
$$
Every such a representative lifts to a cohomology class in $H^{-1}(A^\bu)$  represented by the following $\p_X$-cycle
$$
\sum_{i=1}^m
\begin{bmatrix}
X&\cdots&\overbrace{\eta}^{i\text{th column}} &\dots &X\\
1&\cdots&1    & \cdots   &f(X)
\end{bmatrix}
$$
Hence the connecting morphism $H^{-1}(U^\bu_m)\rar H^0(Z_m)$ is equal to zero. Thus
{\sc Claim 3} is proven $\Box$.

\sip

{\sc Conclusion of the proof of Lemma~{\ref{9: lemma higher Br vanishing}}.}
For the filtration \eqref{9: Filtrs by number of Y} by input letters $Y$ the next page of the spectral sequence 
is $E_1=H(A_m^\bullet\oplus B_m^\bullet\oplus D_m^\bullet,\partial_X)$ with the differential  $d_1=[\partial_Y]$. By Claims~1--3 the only term of negative
total degree is
\[
 E_1^{0,-1}=H^{-1}(A_m^\bullet,\partial_X)\simeq\K[[X]] .
\]
For \(m\ge2\), Claim~3 gives an {\it injection}\,
\(d_1:E_1^{0,-1}\to E_1^{1,-1}\).
Hence \(E_2^{p,q}=0\) for \(p+q<0\). Since the filtration is finite,
\(H^k(\widetilde C_m^\bullet,\partial)=0\) for \(k<0\).
By \eqref{9: map_m} and exactness of cyclic invariants in characteristic zero,
\[
 H^k(\Br_m(\hA),d_\Hom)
 \simeq H^k(\widetilde C_m^\bullet,\partial)^{\Z_m}
 =0\qquad(m\ge2,\ k<0).
\]
The proof of Lemma~{\ref{9: lemma higher Br vanishing}} is completed. 
\end{proof}

\subsection{\bf Application to the two surfaces}
\label{9: application to the two surfaces}
Let $\Sigma$ be a compact connected oriented surface with nonempty boundary, and put
$$
\pi=\pi_1(\Sigma,*),\ \ \ \ \  H=H_1(\Sigma;\K).
$$
Consider the complete Hopf algebras
\[
\widehat{\K\pi}
=\varprojlim_n\K\pi/I^n,\qquad
\widehat T(H)=\prod_{n\geq0}H^{\otimes n},
\]
where $I$ is the augmentation ideal. Their coproducts are determined by
$$
\Delta(g)=g\otimes g,\qquad g\in\pi,
$$
and
$$
\Delta(h)=h\otimes1+1\otimes h,\qquad h\in H,
$$
respectively.

\subsubsection{\bf Group-like and special expansions \cite{Ma,Ma2}}
 A {\it group-like expansion of $\pi$} is, by definition,  a group homomorphism
$$
\theta: \pi\longrightarrow
\exp\bigl(\widehat{\mathfrak{Lie}}(H)\bigr)
\subset\widehat T(H)^\times
$$
such that
$$
\theta(g)=1+[g]+\text{terms of degree }\geq2,
$$
where $[g]\in H$ is the homology class of $g$.
It extends uniquely to a continuous filtered Hopf algebra isomorphism
$$
\theta\colon\widehat{\K\pi}
\xrightarrow{\sim}\widehat T(H)
$$
inducing the canonical identification on associated graded algebras.

\sip

Let \(\Sigma=\Sigma_{0,n+1}\) be a genus-zero surface with \(n+1\) boundary components. Choose standard generators $x_1,\ldots,x_n$ of $\pi_1(\Sigma_{0,n+1})$ such that
$$
\zeta^{-1}=x_1\cdots x_n,
$$
where \(\zeta\) is the distinguished boundary loop with the induced orientation. Put $X_i=[x_i]$. A group-like expansion \(\theta\) is called {\it special}\, and  denoted by $\theta_{\rm spec}$ if it satisfies the following two conditions :

\Bi
\item[(i)] for every $i$ there exists $u_i\in\widehat{\mathfrak{Lie}}(H)$ such that
$$
   \theta_{\rm spec}(x_i)=e^{u_i}e^{X_i}e^{-u_i};
$$
\item[(ii)] the boundary condition
$$
   \theta_{\rm spec}(x_1\cdots x_n)=e^{X_1+\cdots+X_n}.
$$
\Ei
In particular, for the pair of pants ($n=2$), these conditions become
$$
\begin{aligned}
\theta_{\rm spec}(x)&=e^u e^X e^{-u},\\
\theta_{\rm spec}(y)&=e^v e^Y e^{-v},\\
\theta_{\rm spec }(xy)&=e^{X+Y},
\end{aligned}
\ \ \ \ 
u,v\in\widehat{\mathfrak{Lie}}(X,Y).
$$
These are precisely the conditions associated with the first Kashiwara–Vergne equation.

\subsubsection{\bf Symplectic expansion for the once-bordered torus \cite{Ma2,Ka,Ku}}
Let $\Sigma=\Sigma_{1,1}$ be a surface of genus $1$ with one boundary component. Choose a symplectic system of generators
$x,y\in \pi_1(\Sigma_{1,1})$
such that
$$
\zeta^{-1}=xyx^{-1}y^{-1}.
$$
Put $X=[x]$, $Y=[y]$, and
\[
\omega=[X,Y]\in H^{\otimes2}.
\]
A group-like expansion $\theta$ is called symplectic and denoted by $\theta_{\rm sympl}$\ if
$$
\theta_{\rm sympl}(\zeta)=e^{-\omega}.
$$
or, equivalently, $
\theta_{\rm sympl}(xyx^{-1}y^{-1})=e^{[X,Y]}$. 

\sip

Both special and symplectic expansions are particular cases
of the general notion of a special expansion for surfaces
of arbitrary genus with boundary
\cite[Definition~6.5 and Remark~6.8]{AKKNh}.

\subsubsection{\bf What expansions do to 
Massuyeau–Turaev's double quasi-Poisson brackets?}
The expansions for $\Sigma_{0,3}$ and $\Sigma_{1,1}$ identify both completed group algebras with the same completed Hopf algebra
$$
A:=\widehat T(H)\simeq \K\langle\!\langle X,Y\rangle\!\rangle,
$$
and this algebra has two classical {\it strict double Poisson structures}  given on generators by \cite{VdB, AKKN}
\[
\begin{aligned}
P_{\rm KKS}(X,X)&=1\otimes X-X\otimes1,\\
P_{\rm KKS}(Y,Y)&=1\otimes Y-Y\otimes1,\\
P_{\rm KKS}(X,Y)&=P_{\rm KKS}(Y,X)=0.
\end{aligned}
\]
and 
\[
\begin{aligned}
P_{\rm sympl}(X,X)&=P_{\rm sympl}(Y,Y)=0,\\
P_{\rm sympl}(X,Y)&=-1\otimes1,\\
P_{\rm sympl}(Y,X)&=1\otimes1.
\end{aligned}
\]

Denote
\[
P_{\rm \Sigma, strict}:=
\begin{cases}
-2P_{\rm KKS},&\text{for}\ \ \Sigma=\Sigma_{0,3} ,\\[2mm]
-2P_{\rm sympl},&\text{for}\ \Sigma=\Sigma_{1,1}, 
\end{cases} \ \ \ \ 
\theta_{\rm \Sigma}:=
\begin{cases}
\theta_{\rm spec},&\text{for}\ \ \Sigma=\Sigma_{0,3},\\[2mm]
\theta_{\rm sympl},&\text{for}\ \Sigma=\Sigma_{1,1}, \ \ \ 
\end{cases}
\]

Let us transport Massuyeau–Turaev's double quasi-Poisson brackets (\ref{9: P_MT})  on $\widehat{\K\pi}$ to $A$ by setting, for any $a,b\in A$,
$$
P^\theta_{\Sigma, \rm MT}(a,b)
:=(\theta_\Sigma\widehat\otimes\theta_\Sigma)
P_{\Sigma,\rm MT}\bigl(\theta_\Sigma^{-1}(a),\theta_\Sigma^{-1}(b)\bigr)
$$
$P^\theta_{\Sigma, \rm MT}$  remains a double quasi-Poisson bracket, with the same parameter $\tau=4$.
Following \cite{MTFox,KK,Ma},
we consider the odd Bernoulli series and the operator  \cite{KK2,MTFox, Ma} 
$$
f(z)=\frac1z-\frac12\coth\frac z2
=-\sum_{n\geq1}\frac{B_{2n}}{(2n)!}z^{2n-1}, \ \ \ 
\Psi=(S\otimes\mathrm{id})\Delta.
$$
Here $S$ denotes the antipode. Combining Massuyeau's Theorem 5.2 in \cite{Ma}, formula (6.6) in \cite{KK},  Massuyeau–Turaev's Theorem 10.4 in \cite{MT} and their skew-symmetrization formula (7.2.1) gives the following result for both surfaces, $\Sigma\in \Sigma_{0,3}, \Sigma_{1,1}$,
$$
P^\theta_{\Sigma, \rm MT}(a,b)= P_{\rm \Sigma, strict}(a,b) + 2\Psi\bigl(a f(Z_\Sigma)b\bigr)
$$
where
\Beq\label{9: Z_Sigma}
Z_{\Sigma}:=
\begin{cases}
X+Y,&\text{for}\ \ \Sigma=\Sigma_{0,3} ,\\[2mm]
[X,Y],&\text{for}\ \Sigma=\Sigma_{1,1}, 
\end{cases} 
\Eeq
Setting
$$
\Psi_{\Sigma}(a,b):=\Psi(a f(Z_\Sigma)b),
$$
we obtain the formal power series decomposition
\Beqr
\Psi_\Sigma(a,b)&=&-\sum_{n\geq1}\frac{B_{2n}}{(2n)!}\sum_{k=0}^{2n-1}(-1)^k
\binom{2n-1}{k}\Big(Z_\Sigma ^k\otimes a Z_\Sigma^{2n-1-k}b .\label{9: Psi(a,b)}\\
&&-bZ_\Sigma^k\otimes aZ^{2n-1-k}-Z_\Sigma ^k a\otimes Z_\Sigma^{2n-1-k}b
+bZ^ka\otimes Z^{2n-1-k}\Big)\nonumber
\Eeqr

See also \cite[Theorem~6.11 and Remark~6.12]{AKKNh}
for the corresponding decomposition of the double bracket
in arbitrary genus.

\subsubsection{\bf Extension to $\hA$} Let us extend the brackets
$P^\theta_{\Sigma, \rm MT}$, $P_{\rm \Sigma, strict}$ and $\Psi_{\Sigma}$ to the ghost extension
of $A$  (as in \S {\ref{5: subsec on def of hA}})
$$
\hA=\K\langle\langle X,Y,\eta  \rangle\rangle
$$
by the Leibniz rule,  setting
$$
P^\theta_{\Sigma, \rm MT}(-, \eta)=P^\theta_{\Sigma, \rm MT}(\eta,-)=0, \ \ \ P_{\Sigma, \rm strict}(\eta,-)= P_{\Sigma, \rm strict}(-,\eta)=0
$$
and 
$$
\Psi_{\Sigma}(-,\eta)=\Psi_{\Sigma}(\eta,-)=0.
$$
Then, in the notation of Main Theorem {\ref{5: Main Theorem}},
$$
\be_2=P^\theta_{\Sigma, \rm MT},
$$
and hence there is an associated $\DPois_\infty$-algebra
$$
(\hA,d,\mu, P_{\Sigma, \rm MT}^{\theta},\beta_3,\beta_5,\ldots)
$$
whose higher homotopies $\be_{2n+1}$ are given for both surfaces $\Sigma=\Sigma_{0,3}$ and $\Sigma=\Sigma_{1,1}$ by the same formula (\ref{5: Main Theorem eqn}) with $\tau=4$. Here $\mu$ stands for the standard associative multiplication operation on $\hA$.

\sip

The trivially extended brackets $P_{\Sigma, \rm strict}$ give $\hA$  a {\it strict dg double Poisson structure}\, for both surfaces
$$
(\hA,d,\mu, P_{\Sigma, \rm strict},0,0,\ldots),
$$
as $d_\Hom P_{\Sigma, \rm strict}\equiv[d,P_{\Sigma, \rm strict}]_\cyc=0$ (this is very easy to check).

\sip

Thus we have two homotopy double Poisson structures on $\hA$, one of which is strict.

\subsubsection{\bf Strictification Theorem}\label{9: strictification} {\it There are two isomorphisms of $\DPois_\infty$-algebras
$$
(\hA,d,
\mu, \be_2\equiv P_{\Sigma_{0,3},\rm MT}^{\theta},\beta_3,\beta_5,\ldots)
\ \rightsquigarrow\
(\hA,d,\mu,P_{\rm KKS},0,0,\ldots),
$$
and
$$
(\hA,d,\mu, \be_2\equiv P_{\Sigma_{1,1},\rm MT}^{\theta},\beta_3,\beta_5,\ldots)
\ \rightsquigarrow\
(\hA,d,\mu,P_{\rm sympl},0,0,\ldots),
$$
both preserving  the strict multiplication  $\mu$.
}

\sip

No ordinary algebra isomorphism can accomplish this strictification. It is genuinely a homotopical phenomenon.

\begin{proof} First we observe that the 2-bracket  (\ref{9: Psi(a,b)})
$$
2\Psi(a,b)=  P_{\Sigma, \rm MT}^{\theta}(a,b) -  P_{\Sigma, \rm strict}(a,b), \ \ \ \forall a,b\in \{X,Y,\eta\},
$$
comparing the strict double {\it quasi}-Poisson structure  $P_{\Sigma, \rm MT}^{\theta}$ to the strict double Poisson structure $P_{\Sigma, \rm strict}$ is $d_\Hom$-exact as a continuous  element of $\Br_2(\hA)$. Indeed, for $b\in \{X,Y\}$ consider the difference of two elementary maps
\[
E_{k,b}:=
\begin{bmatrix}
\eta&b\\
Z_\Sigma^k&Z_\Sigma^{2n-1-k} b
\end{bmatrix}
-
\begin{bmatrix}
\eta&b\\
bZ_\Sigma^k&Z_\Sigma^{2n-1-k}
\end{bmatrix}.
\]
Since \(|E_{k,b}|=-1\) and \(r_1=0\), the sign is $
(-1)^{|E_{k,b}|+r_1}=-1$, and,  by formula in Lemma {\ref{9: lemma higher Br vanishing}},  the differential $d_\Hom$ applied to this sum gives the following result, for $a,b\in \{X,Y\}$,
\Beqrn
(\partial_X+\partial_Y)E_{k,b}(a,b)
&=&-Z_\Sigma^k\otimes aZ_\Sigma^{2n-1-k} b
+bZ_\Sigma^k\otimes aZ_\Sigma^{2n-1-k}\\
&& +Z_\Sigma^ka\otimes Z_\Sigma^{2n-1-k} b - bZ_\Sigma^ka\otimes Z_\Sigma^{2n-1-k}.
\Eeqrn
which is precisely the negative of the four-term expression in parenthesis in (\ref{9: Psi(a,b)}). Hence, defining the degree $-1$ double bracket $\Ga_2\in \Br_2(\hA)$ on the generators by the formulae
\Bi
\item[-] For \(a,b\in\{X,Y\}\), we set
$$
\Gamma_2(a,b)=0,\qquad \Gamma_2(\eta,\eta)=0.
$$
\item[-] The remaining values are given explicitly by
$$
\begin{aligned}
\Gamma_2(\eta,b)
={}&\sum_{n\geq1}\frac{B_{2n}}{(2n)!}
\sum_{k=0}^{2n-1}(-1)^k
\binom{2n-1}{k}\\
&\quad\times\Big(
Z_{\Sigma}^k\otimes Z_{\Sigma}^{2n-1-k}b
-bZ_{\Sigma}^k\otimes Z_{\Sigma}^{2n-1-k}
\Big),
\end{aligned}
$$
and
$$
\begin{aligned}
\Gamma_2(b,\eta)
={}&-\sum_{n\geq1}\frac{B_{2n}}{(2n)!}
\sum_{k=0}^{2n-1}(-1)^k
\binom{2n-1}{k}\\
&\quad\times\Big(
Z_{\Sigma}^k\otimes bZ_{\Sigma}^{2n-1-k}
-Z_{\Sigma}^kb\otimes Z_{\Sigma}^{2n-1-k}
\Big).
\end{aligned}
$$
\Ei
we obtain the required equality
$$
(d_\Hom \Ga_2)(a,b)= 2\Psi_\Sigma(a,b)= P_{\Sigma, \rm MT}^{\theta}(a,b) -  P_{\Sigma, \rm strict}(a,b), \ \ \forall\ a,b\in \{X,Y,Z\} 
$$

Next we want to  prove by induction the existence of higher brackets
$$
\Ga_m\in \Br_m(\hA),\ \ \ |\Ga_m|=1-m
$$
such that the formal power series
$$
\Ga_\hbar=\sum_{m\ge2}\hbar^{m-1}\Gamma_m
$$ 
satisfies the equation
\Beq\label{9: Strictification gauge hbar}
\exp(\ad_{\Gamma_\hbar})(d+\beta_\hbar)
                        =d+\hbar P_{\Sigma, \rm strict}.
\Eeq
which implies the gauge equivalence of the Bernoulli homotopy $\DPois_\infty$-structure and the strict one for both surfaces.

\sip

Since $[\Ga_2,d]_\cyc\equiv -d_\Hom\Ga_2=P_{\Sigma, \rm strict}-\be_2$,
 equation (\ref{9: Strictification gauge hbar}) holds true modulo terms of 
order $\geq 2$ in $\hbar$. Assume inductively that, for some $m\geq 2$, we have chosen
$\Gamma_2,\ldots,\Gamma_m$ so that
\eqref{9: Strictification gauge hbar} holds modulo $\hbar^m$.
Put $\Gamma_{\le m}=\sum_{j=2}^{m}\hbar^{j-1}\Gamma_j$ and write
\[
 R_m:=\exp(\ad_{\Gamma_{\le m}})(d+\beta_\hbar)
    =d +\hbar P_{\Sigma, \rm strict}+\hbar^m C_{m+1}+O(\hbar^{m+1}).
\]
By Theorem~{\ref{3: closure of brackets}}, the bracket of
an $i$-bracket and a $j$-bracket has arity $i+j-1$. Thus arity
minus one is additive, just as the exponent of $\hbar$ is.
It follows that $C_{m+1}\in\Br_{m+1}(\hA)$. Its external degree is two,
so its internal degree is $1-m$. For example, the first such
coefficient is
$$
 C_3=\beta_3+[\Gamma_2,\beta_2]
                 -\tfrac12[\Gamma_2,Q\Gamma_2]
     =\beta_3+\tfrac12[\Gamma_2,\beta_2+P].
$$
We claim that $d_\Hom C_{m+1}=0$. Indeed,
$[d+\beta_\hbar,d+\beta_\hbar]=0$ by
Corollary~{\ref{5: Corollary about beta_hbar}}. The exponential
is a Lie algebra automorphism, whence $[R_m,R_m]=0$.
Also 
$$
[d+\hbar P_{\Sigma, \rm strict},d+\hbar P_{\Sigma, \rm strict}]=0
$$ since $d_\Hom P_{\Sigma, \rm strict}=0$ and $[P_{\Sigma, \rm strict},P_{\Sigma, \rm strict}]=0$.
Subtracting the two identities gives
$$
 \begin{aligned}
 0&=\tfrac12\bigl([R_m,R_m]-[d+\hbar P_{\Sigma, \rm strict},d+\hbar P_{\Sigma, \rm strict}]\bigr)\\
  &=\hbar^m[d,C_{m+1}]+O(\hbar^{m+1}).
 \end{aligned}
$$
This proves the claim.

\sip

Since $1-m<0$, Lemma~{\ref{9: lemma higher Br vanishing}} gives
$H^{1-m}(\Br_{m+1}(\hA),d_\Hom)=0$. We can therefore choose
$$
 \Gamma_{m+1}\in\Br_{m+1}(\hA),\ \ \ \
 |\Gamma_{m+1}|=-m,\ \ \ \  d_\Hom\Gamma_{m+1}=C_{m+1}.
$$
Set $\Gamma_{\le m+1}=\Gamma_{\le m}+\hbar^m\Gamma_{m+1}$.
In the exponential the only new term of order $m$ is
$\hbar^m[\Gamma_{m+1},d]$. Every other term involving the new
bracket contains at least one further power of $\hbar$. Hence
$$
 \begin{aligned}
 \exp(\ad_{\Gamma_{\le m+1}})(d+\beta_\hbar)
  &\equiv R_m+\hbar^m[\Gamma_{m+1},d]\\
  &\equiv d+\hbar P_{\Sigma, \rm strict}+\hbar^m(C_{m+1}-Q\Gamma_{m+1})\\
  &\equiv d+\hbar P_{\Sigma, \rm strict}\pmod{\hbar^{m+1}} .
 \end{aligned}
$$
This completes the induction. Since the exponential
is well defined in the arity completion, we can set
$\hbar=1$ in \eqref{9: Strictification gauge hbar}.
As all the brackets $\Gamma_m$ are polyderivational,
the resulting gauge transformation defines a
$\DLie_\infty$-isomorphism of polyderivational
$\DLie_\infty$-algebras,
and hence an $\DPois_\infty$-isomorphism \cite{LV} of the associated
$\DPois_\infty$-algebras. Theorem is proven.
\end{proof}

\subsection{Comparison of the two surfaces}\label{9: comparison} We compare the strict brackets $P_{\Sigma_{0,3},\rm strict}=-2P_{\rm KKS}$
and $P_{\Sigma_{1,1},\rm strict}=-2P_{\rm sympl}$ in the same complex
$(\Br_2(\hA),d_{\Hom})$.

\subsubsection{\bf Proposition} $
[P_{\Sigma_{1,1},\rm strict}]\neq 0 \ \text{in}\ \ H^0(\Br_2(\hA))$.

\begin{proof}
Assume the contrary, $P_{\Sigma_{1,1},\rm strict}=d_\Hom \ga_2$ for some degree $-1$ bracket $\ga_2\in \Br_2(\hA)$. Since $\ga_2(X,Y)=0$ for degree reasons, we have
\Beqrn
(d_{\Hom}\ga_2)(X,Y)&=&\ga_2(\eta,Y)(X\otimes1) -(1\otimes X)\ga_2(\eta,Y)\\
&& +\ga_2(X,\eta)(1\otimes Y)-(Y\otimes1)\ga_2(X,\eta).
\Eeqrn
Consider the augmentation
$$
\pi:\K\langle\!\langle X,Y\rangle\!\rangle
\lon \K, \ \ \ \  \pi(X)=\pi(Y)=0.
$$
Clearly, $(\pi\wh\ot\pi)(d_{\Hom}\ga_2)(X,Y)=0$.
On the other hand,
$
(\pi\otimes\pi)P_{\Sigma_{1,1},\rm strict}(X,Y)=2\neq0$, 
a contradiction proving the Proposition.
\end{proof}

\subsubsection{\bf Proposition} $
[P_{\Sigma_{0,3},\rm strict}]\neq 0 \ \text{in}\ \ H^0(\Br_2(\hA))$.

\begin{proof}
Assume the contrary,  $P_{\Sigma_{0,3}, \rm strict}=d_{\Hom}\ga_2$, where  $|\ga_2|=-1$. Put
$a=X-Y$.
Since $\ga_2(a,a)=0$ for degree reasons, we have
\Beqrn
(d_{\Hom}\ga_2)(a,a)
&=&\ga_2(\eta,a)(a\ot 1) -(1\ot a)\ga_2(\eta,a)\\
&& +\ga_2(a,\eta)(1\ot a)
 -(a\ot 1)\ga_2(a,\eta).
\Eeqrn
Consider the algebra epimorphism
$$
\pi:\K\langle\!\langle X,Y\rangle\!\rangle
\longrightarrow\K[[X]],
\qquad \pi(X)=\pi(Y)=X.
$$
As $\pi(a)=0$, we obtain
$
(\pi\wh\ot\pi)(d_{\Hom}\ga_2)(a,a)=0$.
On the other hand,
$$
P_{\Sigma_{0,3}, \rm strict}(a,a)=-2P_{\rm KKS}(a,a)=-2 
\bigl(1\ot (X+Y)-(X+Y)\ot 1\bigr),
$$
so that 
$(\pi\wh\ot \pi) P_{\Sigma_{0,3},\rm strict}(a,a)
=-4(1\otimes X-X\otimes1)\neq 0
$,
a contradiction proving the Proposition.
\end{proof}

The above arguments imply the following

\subsubsection{\bf Proposition}   {\it The two cohomology classes are linearly independent:
$$
\K[P_{\Sigma_{0,3}, \rm strict}]\oplus\K[P_{\Sigma_{1,1}, \rm strict}]
\hookrightarrow H^0(\Br_2(\hA),d_{\Hom}).
$$
}
\begin{proof}Evaluation at $(X,Y)$ followed by the augmentation detects the
torus class and annihilates the class of the pair of pants.
Evaluation at $(X-Y,X-Y)$ followed by $Y\mapsto X$ detects the
latter class and annihilates the former.\end{proof}

\mip

In particular, neither of the two Bernoulli homotopy double Poisson structures (\ref{5: Main Theorem eqn}) associated with surfaces $\Sigma_{0,3}$ and $\Sigma_{1,1}$  is homotopy equivalent  to the trivial one.

\bip
\appendix

\newcommand{\gr}{\mathrm{gr}}

\section{Quasi-isomorphism theorem}\label{app:quasi-iso}

The proof is a specialization of the proof of Claim I in [Me2, §2.3.5]. The absence of sources and co-operadic vertices considerably simplifies the argument.

\mip

Recall that the symbol $\DP_\infty$ stands for the minimal resolution of the properad $\DP$ of double Poisson algebras \cite{LV}.
The properad $\PDLie_\infty$ controls polyderivational double $\Lie_\infty$ algebras; it is a quotient of $\PDLie_\infty$  by the differential ideal described in full details in \S 3.
\mip

In this appendix we prove Theorem {\ref{3: Theorem on qis of two properads}} using two auxiliary complexes. The first is the standard minimal resolution $\cA ss_\infty=\{\cA ss_\infty(n)\}_{n\geq 2}$ of the operad $\cA ss$ of associative algebras. The second is its almost acyclic extension $\cA ss_\infty^{+}$ which was denoted in \cite{Me2} by $\cA ss_\infty^{\wedge, +}$.
By definition, $\cA ss_\infty^{+}=\{\cA ss_\infty^{+}(n)\}_{n\geq 1}$  is a dg free right module over the dg operad $\cA ss_\infty$ generated by $(0,n)$-corollas 
 $$
  \underbrace{\Ba{c}\resizebox{20mm}{!}
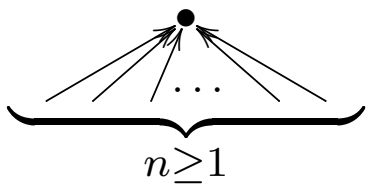
{\xy
(1,-6)*{\ldots},
(-13,-7)*{},
(-8,-7)*{},
(-3,-7)*{},
(7,-7)*{},
(13,-7)*{},
 (0,0)*{\bu}="a",
(0,7)*{}="0",
(-12,-7)*{}="b_1",
(-8,-7)*{}="b_2",
(-3,-7)*{}="b_3",
(8,-7)*{}="b_4",
(12,-7)*{}="b_5",
%
\ar @{<-} "a";"b_2" <0pt>
\ar @{<-} "a";"b_3" <0pt>
\ar @{<-} "a";"b_1" <0pt>
\ar @{<-} "a";"b_4" <0pt>
\ar @{<-} "a";"b_5" <0pt>
\endxy}\Ea}_{n\geq 1}
$$
whose incoming legs are totally ordered from  left to right; each such corolla is assigned the cohomological degree $2-n$. The differential $\delta^+$ acts as usual on the generator of $\cA ss_\infty$, and as follows on $(0,n)$-vertices, 
$$
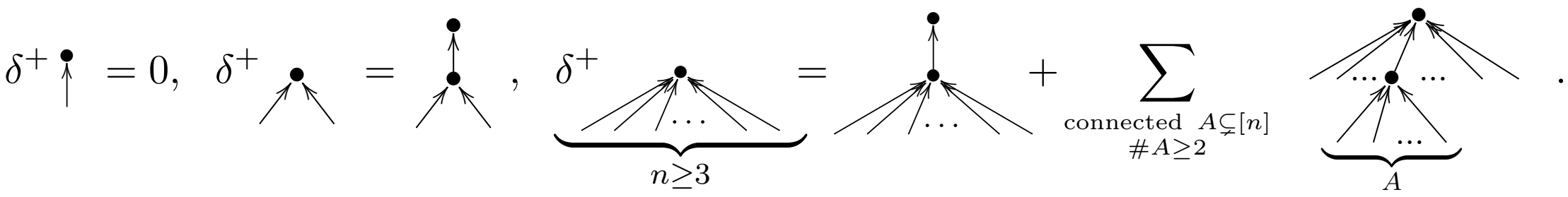
\delta^+ \hspace{-2mm}  \Ba{c}\resizebox{2.5mm}{!}{  \xy
    (0,2)*{\bu}="L";
  (0,-4)*{}="C";
\ar @{->} "C";"L" <0pt>
 \endxy}
 \Ea=0, \ \ \
 \delta^+ \hspace{-3mm}   \Ba{c}\resizebox{8mm}{!}{  \xy
(0,6)*{}="1";
    (0,0.2)*{\bu}="L";
  (-4,-5)*{}="C";
   (+4,-5)*{}="D";
\ar @{->} "D";"L" <0pt>
\ar @{->} "C";"L" <0pt>
%
 \endxy}
 \Ea
 = \hspace{-2mm} \Ba{c}\resizebox{8mm}{!}{  \xy
(0,6)*{\bu}="1";
    (0,0.2)*{\bu}="L";
  (-4,-5)*{}="C";
   (+4,-5)*{}="D";
\ar @{->} "D";"L" <0pt>
\ar @{->} "C";"L" <0pt>
\ar @{<-} "1";"L" <0pt>
 \endxy}
 \Ea, \ \ \ 
 \delta^+\hspace{-5mm}
  \underbrace{\Ba{c}\resizebox{20mm}{!}{\xy
(1,-6)*{\ldots},
(-13,-7)*{},
(-8,-7)*{},
(-3,-7)*{},
(7,-7)*{},
(13,-7)*{},
 (0,0)*{\bu}="a",
(0,7)*{}="0",
(-12,-7)*{}="b_1",
(-8,-7)*{}="b_2",
(-3,-7)*{}="b_3",
(8,-7)*{}="b_4",
(12,-7)*{}="b_5",
%
\ar @{<-} "a";"b_2" <0pt>
\ar @{<-} "a";"b_3" <0pt>
\ar @{<-} "a";"b_1" <0pt>
\ar @{<-} "a";"b_4" <0pt>
\ar @{<-} "a";"b_5" <0pt>
\endxy}\Ea}_{n\geq 3}\hspace{-2mm}
=\hspace{-3mm}
\Ba{c}\resizebox{20mm}{!}{\xy
(1,-6)*{\ldots},
(-13,-7)*{},
(-8,-7)*{},
(-3,-7)*{},
(7,-7)*{},
(13,-7)*{},
 (0,0)*{\bu}="a",
(0,7)*{\bu}="0",
(-12,-7)*{}="b_1",
(-8,-7)*{}="b_2",
(-3,-7)*{}="b_3",
(8,-7)*{}="b_4",
(12,-7)*{}="b_5",
\ar @{->} "a";"0" <0pt>
\ar @{<-} "a";"b_2" <0pt>
\ar @{<-} "a";"b_3" <0pt>
\ar @{<-} "a";"b_1" <0pt>
\ar @{<-} "a";"b_4" <0pt>
\ar @{<-} "a";"b_5" <0pt>
\endxy}\Ea\hspace{-3mm}
+
\sum_{\text{connected}\ A\subsetneq [n]\atop \# A\geq 2} 
\Ba{c}\resizebox{22mm}{!}{\xy
(1.6,-7)*{...},
(-13,-7)*{},
(-8,-7)*{},
(-3,-7)*{},
(7,-7)*{},
(13,-7)*{},
 (0,0)*{\bu}="a",
(0,7)*{}="0",
(-12,-7)*{}="b_1",
(-9,-7)*{}="b_2",
(-6,-7)*{...},
(-3,-7)*{\bu}="b_3",
(-9,-14)*{}="c1",
(-5,-14)*{}="c2",
(-1,-14)*{...},
(3,-14)*{}="c3",
(7,-7)*{}="b_4",
(11,-7)*{}="b_5",
(-3,-17)*{\underbrace{\ \ \ \ \ \ \ \ \ \ \ \ }_A},
%
\ar @{<-} "a";"b_2" <0pt>
\ar @{<-} "a";"b_3" <0pt>
\ar @{<-} "a";"b_1" <0pt>
\ar @{<-} "a";"b_4" <0pt>
\ar @{<-} "a";"b_5" <0pt>
\ar @{->} "c1";"b_3" <0pt>
\ar @{->} "c2";"b_3" <0pt>
\ar @{->} "c3";"b_3" <0pt>
\endxy}\Ea.
$$
Using a filtration of each complex $\cA ss_\infty^{+}(n)$, $n\geq 1$, by the number of non-univalent vertices, one concludes immediately from the associated graded complex that
\Beq\label{3: H(Ass_infty_wedge+plus)}
H^\bu(\cA ss_\infty^{+}(1))=\K[-1], \ \ \ \ H^\bu(\cA ss_\infty^{+}(n))=0\ \ 
\text{for 
$n\geq 2$},
\Eeq
i.e.\ the cohomology of $\cA ss_\infty^{+}$ is 1-dimensional and is spanned by \hspace{-2mm}
$ \Ba{c}\resizebox{2.5mm}{!}{  \xy
    (0,2)*{\bu}="L";
  (0,-4)*{}="C";
\ar @{->} "C";"L" <0pt>
 \endxy}
 \Ea$.

\sip

{\bf Theorem}. {\it The epimorphism of the completed dg properads $\pi: {\DPois}_\infty \rar  {\PDLie}_\infty$ is a quasi-isomorphism. In particular, the cohomology properad $H^\bu(\PDLie_\infty)$ is identical to  $\DP$.}

\begin{proof} The differentials in both complexes preserves the numbers  $m,n$ of outgoing and incoming, respectively, legs as well as  the first Betti number $\ell$ of the underlying connected graphs.
We have to show that for each  fixed triple  $m\geq 1$ and $n\geq 2$, $\ell\geq 0$ we have a quasi-isomorphism 
$$
\pi: {\DPois}^{(\ell)}_\infty(m,n) \lon \PDLie_\infty^{(\ell)}(m,n)
$$
where the superscript $(\ell)$ indicates the corresponding subcomplexes spanned by graphs with the first Betti number $\ell$. 

\sip

For a graph $\Ga$ with $v$ vertices and $e$ internal edges we have
$$
 e=v+\ell-1,\ \ \ \ 
 |\Ga|=2v-e-n=v+1-\ell-n\leq0.
$$
The inequality follows because each vertex has at least two incoming
flags. Thus $v\leq n+\ell-1$ and $e\leq n+2\ell-2$; there are only
finitely many oriented ribbon graphs in this component. We conclude that 
$$
\dim  {\DPois}^{(\ell)}_\infty(m,n) <\infty, \ \ \ \dim \PDLie_\infty^{(\ell)}(m,n) <\infty,
$$
so that the spectral sequences which we discuss next converge.

\sip

Consider the increasing filtration of both sides of this map by the number of directed paths connecting input legs with the output ones. The map $\pi$ induces a morphism of the associated graded complexes,
$$
\gr \pi:  \gr{\DPois}^{(\ell)}_\infty(m,n)\lon \gr{\PDLie}^{(\ell)}_\infty(m,n)
$$
The induced differential on $\gr{\PDLie}^{(\ell)}_\infty(m,n)$ is trivial (as splitting of the $(m,m)$ generators of the properad $\DLie_\infty$ strictly decreases the total number of paths under consideration). Thus the Theorem is proven once we show that
$$
H^\bu(\gr{\DPois}^{(\ell)}_\infty(m,n), \delta_0)\simeq \gr{\PDLie}^{(\ell)}_\infty(m,n)
$$
It is important to notice that relations defining equivalence classes $[\Ga]$ in the quotient
properad  $\gr{\PDLie}^{(\ell)}_\infty(m,n)$ take the form
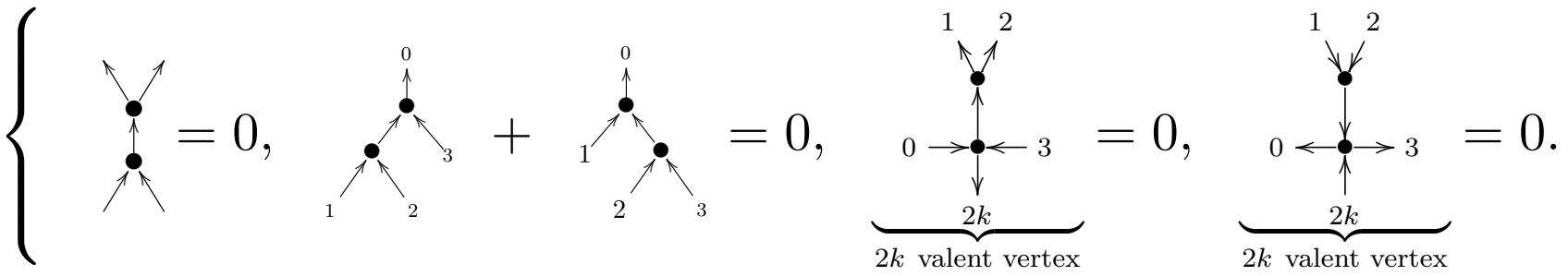
\Beq\label{A: simplified relations}
\left\{\Ba{c}
  \Ba{c}\resizebox{5.0mm}{!}{  \xy
(-4,10)*{}="1";
 (4,10)*{}="2";
    (0,3.5)*{\bbu}="A";
 (0,-3.5)*{\bbu}="B";
 (-4,-10)*{}="b1";
 (4,-10)*{}="b2";
\ar @{->} "A";"1" <0pt>
\ar @{->} "A";"2" <0pt>
\ar @{->} "B";"A" <0pt>
\ar @{<-} "B";"b1" <0pt>
\ar @{<-} "B";"b2" <0pt>
 \endxy}
 \Ea
\hspace{-2mm} =0,
\Ba{c}\resizebox{10.5mm}{!}{  \xy
(-9,10)*{^0}="1";
    (-9,+3)*{\bbu}="L";
 (-14,-3.5)*{\bbu}="B";
 (-20,-12)*+{_1}="b1";
 (-8,-12)*+{_2}="b2";
  (-3,-4)*{_3}="C";
\ar @{->} "C";"L" <0pt>
\ar @{->} "B";"L" <0pt>
\ar @{<-} "B";"b1" <0pt>
\ar @{<-} "B";"b2" <0pt>
\ar @{<-} "1";"L" <0pt>
 \endxy}
 \Ea
 +
  \Ba{c}\resizebox{10.5mm}{!}{  \xy
(9,10)*{^0}="1";
    (9,+3)*{\bbu}="L";
 (14,-3.5)*{\bbu}="B";
 (20,-12)*+{_3}="b1";
 (8,-12)*+{2}="b2";
  (3,-4)*{1}="C";
\ar @{->} "C";"L" <0pt>
\ar @{->} "B";"L" <0pt>
\ar @{<-} "B";"b1" <0pt>
\ar @{<-} "B";"b2" <0pt>
\ar @{<-} "1";"L" <0pt>
 \endxy}
 \Ea
 \hspace{-2mm}=0, 
   \Ba{c}\resizebox{16mm}{!}{  \xy
(-3,13)*+{_1}="UL";
(3,13)*+{_2}="UR";
(0,7)*{\bu}="U";
(0,-7)*+{_{2k}}="D";
(0,-10)*{\underbrace{\ \ \ \ \ \ \ \ \ \ \ \ \ \ \ \ \ }_{2k\ \text{valent vertex}}};
    (0,0)*{\bu}="C";
  (7,0)*+{_3}="R";
   (-7,0)*+{_0}="L";
\ar @{->} "U";"UL" <0pt>   
\ar @{->} "U";"UR" <0pt>  
\ar @{->} "C";"U" <0pt>
\ar @{->} "C";"D" <0pt>
\ar @{<-} "C";"L" <0pt>
\ar @{<-} "C";"R" <0pt>
 \endxy}
 \Ea
\hspace{-2mm}=0, 
   \Ba{c}\resizebox{16mm}{!}{  \xy
(-3,13)*+{_1}="UL";
(3,13)*+{_2}="UR";
(0,7)*{\bu}="U";
(0,-7)*+{_{2k}}="D";
(0,-10)*{\underbrace{\ \ \ \ \ \ \ \ \ \ \ \ \ \ \ \ \ }_{2k\ \text{valent vertex}}};
    (0,0)*{\bu}="C";
  (7,0)*+{_3}="R";
   (-7,0)*+{_0}="L";
\ar @{<-} "U";"UL" <0pt>   
\ar @{<-} "U";"UR" <0pt>  
\ar @{<-} "C";"U" <0pt>
\ar @{<-} "C";"D" <0pt>
\ar @{->} "C";"L" <0pt>
\ar @{->} "C";"R" <0pt>
 \endxy}
 \Ea\hspace{-2mm}=0.
 \Ea
 \right.
\Eeq
This relations can be easily solved so that $\gr{\PDLie}^{(\ell)}_\infty(m,n)$ has a nice basis in terms of genuine graphs rather than equivalence classes of graphs.

\sip

\sip

The induced differential $\delta_0$ on $\gr{\DPois}^{(\ell)}_\infty(m,n)$ acts non-trivially on the  $(m,n)$-generators of $\DPois_\infty$ with 
$1 \leq m< n$, $m+n\geq 4$, by creating  a new vertex of type $(1,k\geq 2)$ precisely as in the operad $\cA ss_\infty$,
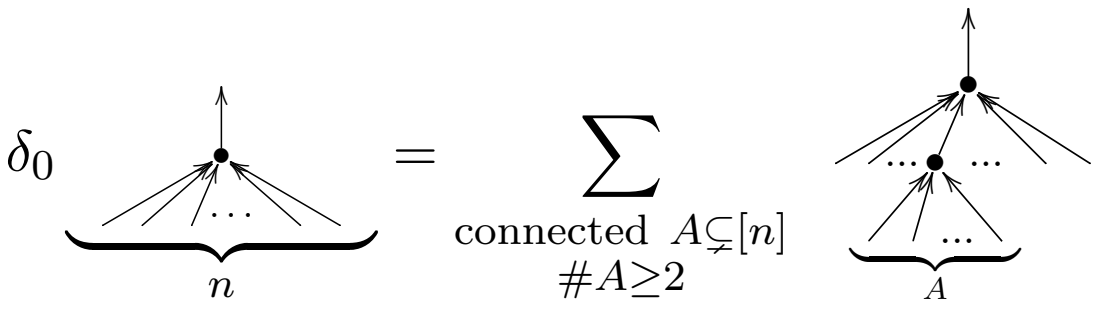
$$
\delta_0
  \underbrace{\Ba{c}\resizebox{17mm}{!}{\xy
(1,-6)*{\ldots},
(-13,-7)*{},
(-8,-7)*{},
(-3,-7)*{},
(7,-7)*{},
(13,-7)*{},
 (0,0)*{\bu}="a",
(0,7)*{}="0",
(-12,-7)*{}="b_1",
(-8,-7)*{}="b_2",
(-3,-7)*{}="b_3",
(8,-7)*{}="b_4",
(12,-7)*{}="b_5",
\ar @{->} "a";"0" <0pt>
\ar @{<-} "a";"b_2" <0pt>
\ar @{<-} "a";"b_3" <0pt>
\ar @{<-} "a";"b_1" <0pt>
\ar @{<-} "a";"b_4" <0pt>
\ar @{<-} "a";"b_5" <0pt>
\endxy}\Ea}_n
=
\sum_{\substack{\text{connected}\ A\subsetneq [n]\\ \#A\ge2}}
\Ba{c}\resizebox{19mm}{!}{\xy
(1.6,-7)*{...},
(-13,-7)*{},
(-8,-7)*{},
(-3,-7)*{},
(7,-7)*{},
(13,-7)*{},
 (0,0)*{\bu}="a",
(0,7)*{}="0",
(-12,-7)*{}="b_1",
(-9,-7)*{}="b_2",
(-6,-7)*{...},
(-3,-7)*{\bu}="b_3",
(-9,-14)*{}="c1",
(-5,-14)*{}="c2",
(-1,-14)*{...},
(3,-14)*{}="c3",
(7,-7)*{}="b_4",
(11,-7)*{}="b_5",
(-3,-17)*{\underbrace{\ \ \ \ \ \ \ \ \ \ \ \ }_A},
\ar @{->} "a";"0" <0pt>
\ar @{<-} "a";"b_2" <0pt>
\ar @{<-} "a";"b_3" <0pt>
\ar @{<-} "a";"b_1" <0pt>
\ar @{<-} "a";"b_4" <0pt>
\ar @{<-} "a";"b_5" <0pt>
\ar @{->} "c1";"b_3" <0pt>
\ar @{->} "c2";"b_3" <0pt>
\ar @{->} "c3";"b_3" <0pt>
\endxy}\Ea
$$
while in the case $m\geq 2$ the action is well-illustrated by the following picture 
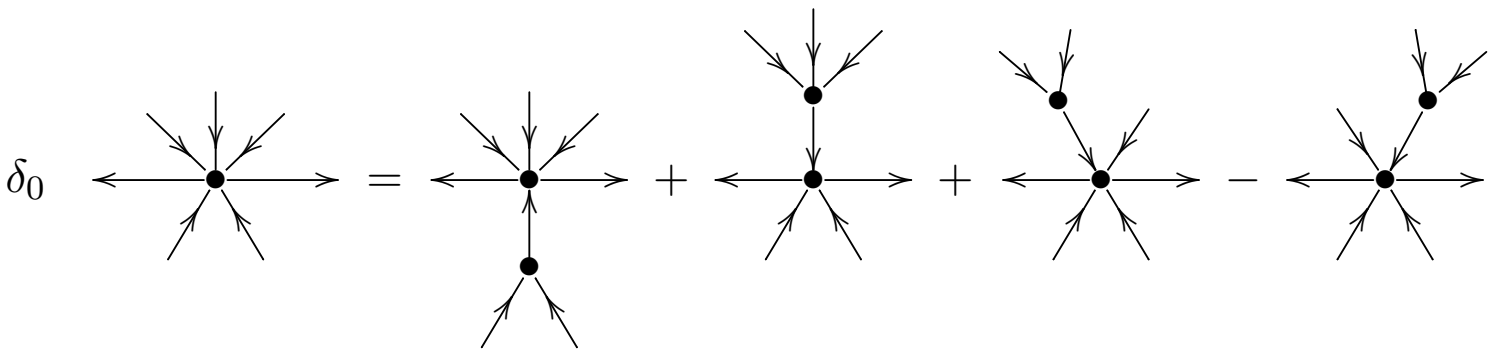
\newcommand{\CorollaNode}[2]{%
  \POS #1*{\bullet}="#2"}
\newcommand{\CorollaInput}[2]{%
  \ar@{-} "#1"+#2;"#1" |(.63)@{>}}
\newcommand{\CorollaUpper}[1]{%
  \CorollaInput{#1}{(-5.6,5.4)}%
  \CorollaInput{#1}{(0,7.2)}%
  \CorollaInput{#1}{(5.6,5.4)}}
\newcommand{\CorollaLower}[1]{%
  \CorollaInput{#1}{(-3.9,-6.5)}%
  \CorollaInput{#1}{(3.9,-6.5)}}
\newcommand{\CorollaInternal}{\ar "w";"v"}

\newcommand{\CorollaTerm}[2]{%
  \xy 0;<1mm,0mm>:%
    \CorollaNode{(0,0)}{v}%
    \ar "v";(-#1,0) \ar "v";(#1,0)%
    #2%
  \endxy}

\newcommand{\CorollaSplitting}{\resizebox{99mm}{!}{ 
  \textcolor{black}{\ensuremath{%
    \delta_0\ \ \
    \CorollaTerm{10}{\CorollaUpper{v}\CorollaLower{v}}%
    \ = \
    \CorollaTerm{8}{
      \CorollaNode{(0,-7.2)}{w}\CorollaInternal
      \CorollaUpper{v}\CorollaLower{w}}%
    \ + \
    \CorollaTerm{8}{
      \CorollaNode{(0,6.8)}{w}\CorollaInternal
      \CorollaUpper{w}\CorollaLower{v}}%
    \ + \
    \CorollaTerm{8}{
      \CorollaNode{(-3.5,6.4)}{w}\CorollaInternal
      \CorollaInput{w}{(-4.8,4.1)}\CorollaInput{w}{(1.0,5.9)}%
      \CorollaInput{v}{(3.9,5.8)}\CorollaLower{v}}%
    \ - \
    \CorollaTerm{8}{
      \CorollaNode{(3.5,6.4)}{w}\CorollaInternal
      \CorollaInput{v}{(-3.9,5.8)}%
      \CorollaInput{w}{(-1.0,5.9)}\CorollaInput{w}{(4.8,4.1)}%
      \CorollaLower{v}}%
  }}}}

$$
\CorollaSplitting 
$$
In both formulae signs are suppressed into suitable orientations of the graphs on the right hand sides.

\sip

Let us call a vertex with precisely one outgoing flag {\it operadic}, and an internal edge starting at such a vertex  also {\it operadic}. 
We  decompose  the complex $(\gr \DP_\infty, \delta_0)$ into the tensor product of complexes parameterized by so-called {\it reduced}\, ribbon graphs with hairs defined as follows: given any graph $\Ga\in \gr \DP_\infty$, let $\widetilde{\Ga}$ be the so-called {\it reduced} ribbon graph obtained from $\Ga$ by {\it contracting all its operadic internal edges}; note that this procedure  does {\it not}\, create {\it closed}\, paths of directed internal edges in $\widetilde{\Ga}$.  Denote the set of such haired ribbon graphs without operadic edges by $\widetilde{S}_{red}$.

\sip

For any $G\in \widetilde{S}_{red}$ denote by  $\gr_G(\DP_\infty^{(\ell)})$
the linear subspace of $gr(\DP_\infty^{(\ell)})$ spanned by all hairy ribbon graphs
$\Ga$ satisfying the condition $\widetilde{\Ga}=G$. As $\widetilde{(\delta_0\Ga)}=\widetilde{\Ga}$, we have a direct sum decomposition
$$
(\gr(\DP_\infty^{(\ell)}), \delta_0)=  \bigoplus_{G\in \widetilde{S}_{red}} (\gr_G(\DP_\infty^{(\ell)}), \delta_0).
$$
Similarly one  has a direct sum decomposition of the trivial complex,
$$
gr(\PDLie_\infty^{(\ell)})= \bigoplus_{G\in \widetilde{S}_{red}} gr_G(\PDLie_\infty^{(\ell)})
$$ 
Theorem is finally proven once we show that for any $G\in \widetilde{S}_{red}$ one has an isomorphism of graded vector spaces 
\Beq\label{A: gr G isomorphism}
 H^\bu(\gr_G(\DP_\infty^{(\ell)}), \delta_0) \simeq \gr_G(\PDLie_\infty^{(\ell)})
\Eeq

\sip

Let us prove the isomorphism (\ref{A: gr G isomorphism}) for arbitrary reduced graph $G\in  \widetilde{S}_{red}$. Denote by
\Bi
\item[(1)] $V_1(G)$ the vertices of $G$ with precisely one outgoing flag; 
\item[(2)] $V_2(G)$ the set of vertices $v$  with $m\geq 2$ outgoing flags. Write $v_{out}$ and $v_{in}$ for the sets of outgoing and incoming flags at $v$, respectively. The ribbon order gives the decomposition
$$
v_{in}=\coprod_{i \in _{out}} b_{v,i},
$$
into maximal consecutive blocks of incoming flags, each indexed by the outgoing flag immediately preceding it. 
 For example, for the $(2,5)$-vertex 
$$
v=\CorollaTerm{10}{\CorollaUpper{v}\CorollaLower{v}}
$$ 
we have $v_{in}= b_{v,1}\sqcup b_{v,2}$ with $\# b_{v,1}=3$ and $\#b_{v,2}=2$.  
\Ei
By Maschke's theorem, we can assume without loss of generality that vertices of $G$ are totally ordered, and the cyclic structure of flags at each vertex is lifted to some total order structure.
Then the complex $(\gr_G(\DP_\infty^{(\ell)}), \delta_0)$ gets decomposed into the tensor product of complexes parameterized by vertices $v$ of the fixed reduced ribbon graph $G$
$$
\gr_G(\DP_\infty^{(\ell)}) \simeq  \bigl( \bigotimes_{v\in V_1(G)}  \cA ss_\infty(\# v_{in})\bigr) \ot \bigotimes_{v\in V_2(G)} \bigl(  \bigotimes_{i\in v_{out}(v)}  \cA ss_\infty^{+}(\# b_i)\bigr).
$$
where the isomorphism holds true yup to the cohomological degree shift.
Since 
$$
H^\bu\bigl(\cA ss_\infty(\# v_{in})\bigr)=\cA ss(\# v_{in}), \ \text{and} \ 
 H^\bu(\cA ss_\infty^{+}(\# b_i)\bigr)=\left\{\Ba{ll} 0 & \text{if}\  \# b_i\geq 2\\  \K & \text{if}\  \# b_i    =1
   \Ea \right.
$$
the isomorphism (\ref{A: gr G isomorphism}) is proven. The proof of the Theorem is completed.
\end{proof}

\end{document}